\documentclass[11pt, a4paper, english]{smfart}

\usepackage[utf8]{inputenc}

\usepackage{amssymb,amsfonts,amsmath,amsthm,amsopn,amstext,amscd,latexsym,stmaryrd,mathtools,xcolor,enumitem}
\usepackage{caption, subcaption}
\usepackage{booktabs,tabularx, longtable}
\usepackage{arydshln}
\usepackage{array}
\usepackage{setspace}
\usepackage{url}
\usepackage{graphicx}
\usepackage{hyperref}
\hypersetup{colorlinks=true,linkcolor=blue,citecolor=blue,urlcolor=blue}

\usepackage{tikz-cd}
\tikzcdset{scale cd/.style={every label/.append style={scale=#1},
    cells={nodes={scale=#1}}}}
\usepackage{tikz}
\usetikzlibrary{patterns,shapes,arrows,calc}

\swapnumbers

\newtheoremstyle{numpar}
{\topsep}			%space above
{\topsep}			%space below
{}			%theorem body font
{}			%indent amount
{\bfseries}			%theorem head font
{ }			%punctuation after head
{5pt plus 1pt minus 1pt}			%headspace
{}			%theorem head spec

\theoremstyle{numpar}
\newtheorem{para}[subsection]{\unskip}

\newtheoremstyle{mythm}
  {\topsep}   % ABOVESPACE
  {\topsep}   % BELOWSPACE
  {\itshape}  % BODYFONT
  {0pt}       % INDENT (empty value is the same as 0pt)
  {\bfseries} % HEADFONT
  {.}         % HEADPUNCT
  {5pt plus 1pt minus 1pt} % HEADSPACE
  {}          % CUSTOM-HEAD-SPEC

\theoremstyle{mythm}

\newtheorem{theorem}[subsection]{Theorem}
\newtheorem*{introthm*}{Theorem}
\newtheorem*{introcor*}{Corollary}
\newtheorem{lemma}[subsection]{Lemma}
\newtheorem{prop}[subsection]{Proposition}
\newtheorem{conj}[subsection]{Conjecture}
\newtheorem{corollary}[subsection]{Corollary}
\newtheorem{demo*}[subsection]{Proof}

\newtheoremstyle{myrmk}
  {\topsep}   % ABOVESPACE
  {\topsep}   % BELOWSPACE
  {}  % BODYFONT
  {0pt}       % INDENT (empty value is the same as 0pt)
  {\bfseries} % HEADFONT
  {.}         % HEADPUNCT
  {5pt plus 1pt minus 1pt} % HEADSPACE
  {}          % CUSTOM-HEAD-SPEC
  
\theoremstyle{myrmk}
\newtheorem{definition}[subsection]{Definition}
\newtheorem{example}[subsection]{Example}

\theoremstyle{myrmk}
\newtheorem{remark}[subsection]{Remark}

\numberwithin{equation}{section}

\newcommand{\entryseparator}{\noalign{\vskip3pt\hbox to\linewidth{\leaders\hbox{\kern2pt\rule{3pt}{0.3pt}\kern2pt}\hfill}\nobreak\vskip3pt\nobreak}}

\DeclareMathOperator{\GL}{GL}

\DeclareMathOperator{\ord}{ord}

\DeclareMathOperator{\Sym}{Sym}

\DeclareMathOperator{\rank}{rank}

\DeclareMathOperator{\gr}{gr}

\DeclareMathOperator{\Gal}{Gal}

\DeclareMathOperator{\im}{im}

\DeclareMathOperator{\End}{End}
\DeclareMathOperator{\tr}{tr}

\DeclareMathOperator{\Ind}{Ind}

\DeclareMathOperator{\Pic}{Pic}

\DeclareMathOperator{\Spec}{Spec}
\DeclareMathOperator{\id}{id}

\DeclareMathOperator{\Jac}{Jac}
\DeclareMathOperator{\dR}{dR}
\DeclareMathOperator{\comp}{comp}
\DeclareMathOperator{\CH}{CH}
\DeclareMathOperator{\Asai}{Asai}
\DeclareMathOperator{\std}{std}
\DeclareMathOperator{\PD}{PD}
\DeclareMathOperator{\reg}{reg}

\renewcommand{\Im}{\operatorname{Im}}
\renewcommand{\Re}{\operatorname{Re}}
\renewcommand{\div}{\operatorname{div}}
\newcommand{\codim}{\operatorname{codim}}
\newcommand{\iso}{\cong}

\newcommand{\cC}{{\mathcal C}}

\newcommand{\cM}{{\mathcal M}}

\newcommand{\cO}{{\mathcal O}}

\newcommand{\cX}{{\mathcal X}}

\newcommand{\bbC}{{\mathbb C}}

\newcommand{\bbF}{{\mathbb F}}

\newcommand{\bbP}{{\mathbb P}}
\newcommand{\bbQ}{{\mathbb Q}}
\newcommand{\bbR}{{\mathbb R}}

\newcommand{\bbZ}{{\mathbb Z}}

\usepackage{bbm}
\newcommand{\one}{\mathbbm{1}}

\newcommand{\rationals}{\mathbb{Q}}

\newcommand{\complex}{\mathbb{C}}

\newcommand{\Q}{\mathbb{Q}}
\newcommand{\C}{\mathbb{C}}
\newcommand{\R}{\mathbb{R}}
\newcommand{\Z}{\mathbb{Z}}
\renewcommand{\P}{\mathbb P}

\renewcommand{\O}{\mathcal O}

\numberwithin{equation}{subsection}

\title[On a rank-two case of Beilinson's conjecture]{%
  \protect\resizebox{0.96\linewidth}{!}{On a rank-two case of Beilinson's conjecture}}

\author{L. A'Campo \and H.\ Bekki \and A.\ Horawa}
\date{\today}

\begin{document}

\begin{abstract}
    We study the rank-two Beilinson's conjecture for the $L$-function at $s = 1$ of the motive $h^2(A) \iso \wedge^2 h^1(C)$ where $A$ is the Jacobian of a genus two curve~$C$. More specifically, we construct classes in the motivic cohomology group $H^3_{\mathcal{M}}(C^2, \mathbb{Q}(2))$, give a criterion for their integrality, compute their regulators, and give an explicit form of Beilinson's conjecture. We prove our prediction in some cases when $C$ is a genus two modular curve, recovering previous results which rely on Siegel units. On the other hand, we give many new examples where the space of integral classes in motivic cohomology is at least 2-dimensional, and the explicit prediction of Beilinson's conjecture holds numerically up to 100 digits.
\end{abstract}

\maketitle 

\setcounter{tocdepth}{1}
\tableofcontents

\section{Introduction}

\subsection{Summary of results}

Let $C$ be a genus two curve with a hyperelliptic equation $y^2 = f(x)$ defined over $\Q$ and a point at infinity $\infty \in C(\Q)$. Consider its Jacobian $A$ together with the map $C \to A$ sending a point $P$ to the class of the divisor $P - \infty$. In this paper, we study the following explicit prediction of Beilinson's conjecture for the motive $\wedge^2 h^1(C) \iso h^2(A)$.

\begin{theorem}\label{thm:intro}
    Consider points $P_1 = (x_1, y_1), P_2 = (x_2, y_2) \in C(\Q)$ which
    \begin{enumerate}[label=\textnormal{(\roman*)}]
        \item have torsion images in the Jacobian of $C$,
        \item reduce to the irreducible component containing $\infty$ in each closed fibre of a regular model of $C$. 
    \end{enumerate}

    Suppose the Jacobian of $C$ has Neron--Severi rank $\varrho_\bbQ$ equal to $1$. Then Beilinson's conjecture predicts that the determinant of the matrix
    $$ \begin{pmatrix}
        \int\limits_{\C} \frac{\log |z - x_1|}{|f(z)|} dz d\overline{z} &  \int\limits_{\C} \frac{\log |z - x_2|}{|f(z)|} dz d\overline{z} & \int\limits_{\C} \frac{1}{|f(z)|} dz d\overline{z}  \\
        \int\limits_{\C} \frac{\log |z - x_1|}{|f(z)|} \Re(z) dz d\overline{z} &  \int\limits_{\C} \frac{\log |z - x_2|}{|f(z)|} \Re(z) dz d\overline{z} &  \int\limits_{\C} \frac{1}{|f(z)|} \Re(z) dz d\overline{z}   \\
        \int\limits_{\C} \frac{\log |z - x_1|}{|f(z)|} |z|^2 dz d\overline{z} &  \int\limits_{\C} \frac{\log |z - x_2|}{|f(z)|} |z|^2 dz d\overline{z} & \int\limits_{\C} \frac{1}{|f(z)|} |z|^2 dz d\overline{z} 
    \end{pmatrix} $$
    is a rational multiple of
    $$(2\pi i) \cdot c^+(C) \cdot c^-(C) \cdot L^{''}(\wedge^2 h^1(C), 1),$$
    where $L(\wedge^2 h^1(C), s)$ is the $L$-function\footnote{The $L$-function has meromorphic continuation by the potential automorphy result of~\cite{BCGP21}, combined with Kim's exterior square lift~\cite{Kim03}.} 
    of the Galois representation $\wedge^2 H_{\text{\'et}}^1(C_{\overline{\Q}},\Q_\ell)$, and $c^\pm(C) \in \R$ are $\pm$-Deligne periods\footnote{See \S\ref{para:Deligne} for a definition.} of $C$.

    If instead $\varrho_\bbQ = 2$, then the same prediction holds for the first derivative and with a single point $P$, after replacing the second column with the regulator of an extra Tate classes.
\end{theorem}

We give numerical and theoretical evidence for this prediction.

\begin{theorem}\label{thm:numerical_intro}
    For $41$ out of the $87$ genus two curves of conductor up to $1000$ with $\varrho_\bbQ = 1$, a variation of the explicit prediction of Theorem~\ref{thm:intro} holds numerically up to 100 digits, with non-zero determinant and small rational factors. The data is given in Appendix~\ref{appendix}.
\end{theorem}

\begin{theorem}\label{thm:modular_intro}
    The prediction of Theorem~\ref{thm:intro} is true in the following cases:
    \begin{center}
    {\renewcommand{\arraystretch}{1.2}
    \begin{tabular}{c|c|c|c|c}
        $C$ & $f(x)$ & $\varrho_\bbQ$ & $P$ & $Q$  \\ \hline
        $X_0(26)  $ & $x^6 - 8x^5 + 8x^4 - 18x^3 + 8x^2 -8x + 1$ & $2$ & $(0, 1)$ & $-$ \\
        $X_0(37)  $ & $x^6 + 8x^5 - 20x^4 + 28x^3 - 24x^2 + 12x - 4$ & $2$ & $(1,3)$ & $-$ \\ 
        $X_1(13)  $ & $x^6 + 4x^5 + 6x^4 + 2x^3 + x^2 + 2x + 1$ & $1$ & $(0,1)$ & $(-1,1)$  \\
        $X_1(16)  $ & $x^6-2x^5-x^4-x^2+2x+1$ & $1$ & $(0, -1)$ & $(1,0)$ \\
        $X_1(18)  $ & $x^6 - 4x^5 + 10x^4 - 10x^3 + 5x^2 - 2x + 1$ & $1$ & $(0, 1)$ & $(1, -1)$
    \end{tabular}}
    \end{center}
\end{theorem}

\subsection{Background and motivation}

The class number formula relates the regulator of the unit group of a number field to the residue of its Dedekind zeta function at $s = 1$. In the 1970s, two important generalizations emerged: Borel~\cite{Borel, Borel2} proved that leading terms at other integer values of $s$ are related to regulators of $K$-groups of the number field, while Bloch~\cite{Bloch2000} discovered that the $L$-values $L(E, 2)$ for CM elliptic curves $E$ are related to regulators of classes in $K_2(E)$. As a synthesis of these works, Beilinson~\cite{beilinson1985higher} conjectured that the special values of an $L$-function should be related to the regulator of a suitable part of a $K$-group, called the {\em motivic cohomology group}. He accompanied his conjecture with two further examples:
\begin{enumerate}
    \item for a cuspidal eigenform $f$ of weight 2 and level $N$, the $L$-value $L(f, 2)$ is explicitly related to the regulator of a class in the motivic cohomology group $H^2_{\mathcal M}(X(N), \Q(2))_\Z$ (related to $K_2(X(N))$),
    \item for a pair of cuspidal eigenforms, $f$ and $g$, of weight 2 and level $N$, the Rankin--Selberg $L$-value $L(f \times g, 2)$ is explicitly related to the regulator of a class in the motivic cohomology group $H^3_{\mathcal M}(X(N)^2, \Q(2))_\Z$ (related to $K_1(X(N)^2)$).
\end{enumerate}

Both of the proofs are based on classes coming from {\em Siegel units} on modular curves and one of the key obstacles to proving further cases of this conjecture is the difficulty of constructing other motivic cohomology classes. In their remarkable paper~\cite{DokchitserDeJeuZagier2006}, Dokchitser--de Jeu--Zagier studied the generalization\footnote{This is a generalization because for $g = 1$, $L(C, s) = L(f, s)$ for some $f$ by the modularity theorem.} of example 1 to hyperelliptic curves $C$ of genus $g \geq 1$: they constructed $g$ classes in $H^2_{\mathcal M}(C, \Q(2))_\Z$ and numerically related their regulator to the $L$-value $L(C, 2)$. 

In this paper, we study a similar generalization of the second example to hyperelliptic curves~$C$ of genus $g = 2$: we construct two linearly independent classes in $H^3_{\mathcal M}(C^2, \Q(2))_\Z$ and numerically relate their regulator to the second derivative of the $L$-function $L(\wedge^2 h^1(C), s)$ at $s = 1$. In special cases when $C$ is a modular curve, we relate our classes back to Siegel units and prove the prediction.

The appearance of $C^2$ and $\wedge^2 h^1(C)$ is perhaps more naturally seen at the level of the associated abelian surface $A = \Jac(C)$. Via the Abel map $C^2 \to A$, the construction gives classes in $H^3_{\mathcal M}(A, \Q(2))_\Z$ (c.f.~\ref{para:Collino}), and the Galois representation also appears directly in $H^2$ of the abelian surface $A$. In automorphic language, if $f$ is the Siegel modular form associated with $A$ by the paramodularity conjecture~\cite{brumer2014paramodular}, then the relevant $L$-function is the degree 5 standard $L$-function (multiplied by the zeta function). For example, since the curve \href{https://www.lmfdb.org/Genus2Curve/Q/277/a/277/1}{277.a.277.1} is known to be modular~\cite{BrumerEtAl2019}, we obtain numerical evidence for the standard $L$-function of its Siegel modular form.

The two constructions coming from modular forms led, respectively, to results toward the Birch--Swinnerton-Dyer conjecture for elliptic curves of analytic rank zero~\cite{Kato2004} and to cases of Bloch--Kato Selmer-group vanishing for Rankin--Selberg convolutions at nonvanishing critical values~\cite{KingsLoefflerZerbes2017,LoefflerZerbes2016}. Further constructions of motivic classes also led to similar results for Asai $L$-functions of Hilbert modular forms~\cite{GrossiLoefflerZerbes2024Asai}, spin $L$-functions of Siegel modular forms~\cite{LoefflerSkinnerZerbes2022}, and eventually even modular abelian surfaces~\cite{LoefflerZerbes2021AbelianSurfaces}. 

In all cases mentioned in the preceeding paragraph, Beilinson's conjecture only required constructing one class and it could be obtained by pushing forward Siegel units on modular curves. It has therefore been of considerable interest to construct motivic cohomology classes in higher-rank motivic cohomology groups that naturally live on higher-dimensional varieties. The present paper gives one such example.

\subsection{Details and summary of the proofs}

Let us explain the theorems above in more detail and give sketches of their proofs.

\subsubsection*{More on Theorem~\ref{thm:intro}.}

Beilinson's conjecture predicts that the leading term $L^{*}(\wedge^2 h^1(C), 2)$ is related to regulators of classes in the motivic cohomology group $H^3_{\mathcal M}(C^2, \Q(2))$, which are integral in the sense of Scholl~\cite{scholl2000integral}. Thus, the proof of Theorem~\ref{thm:intro} proceeds in three steps:
\begin{enumerate}
    \item Turn the abstract statement of Beilinson's conjecture into an explicit relationship between the determinant of a matrix of regulator integrals, period factors, and the $L$-value.
    \item Construct classes in $H^3_{\mathcal M}(C^2, \Q(2))$ and give formulas for their regulators.
    \item Study the integrality of the classes.
\end{enumerate}

The first step closely follows the proof of~\cite[Theorem 5.6]{horawa2025motivic} which was a similar computation for the symmetric square of an abelian surface. The initial statement of Beilinson's conjecture involves a fundamental short exact sequence for Deligne cohomology~\eqref{eqn:ses:Beilinson} and we choose natural bases of all the underlying vector spaces. We then use Poincar\'e duality to compare the rational structure coming from motivic cohomology to the one coming from Betti and de Rham cohomology. Altogether, this gives a preliminary form of Theorem~\ref{thm:intro}, without yet referring to any explicit motivic cohomology classes: Conjecture~\ref{conj:Beilinson_explicit}.

For the second step, we construct the explicit classes. We recall that elements of $H^3_{\mathcal M}(C^2, \Q(2))$ are represented by a finite collection of irreducible curves $C_i \subseteq C^2$ together with functions $\varphi_i \colon C_i \to \P^1$ such that $\sum_i \operatorname{div}(\varphi_i) = 0$. Given a point $P \in C(\Q)$ such that $P - \infty$ is torsion in the Jacobian of $C$, there exists a function $\varphi$ with divisor $NP - N\infty$ for some~$N$. Then 
$$\alpha_{P} := (\Delta C, \varphi \circ \pi_1) - (\{P\} \times C, \varphi \circ \pi_2) - (C \times \{\infty\}, \varphi \circ \pi_1),$$
where $\pi_i \colon C^2 \to C$ are the two projections, defines a class in $H^3_{\mathcal M}(C^2, \Q(2))$. Assumption (i) is crucial to this construction. 
Since the definition depends on $\varphi$, which is only well-defined up to multiplication by $K^\times$, $\alpha_P$ defines a canonical element of a quotient of 
the motivic cohomology which we denote by $H^3_{\mathcal M}(C^2, \Q(2))_{\std}$; see Definition \ref{def:motivic_cohomology_std}.

Although finding the function~$\varphi$ is possible computationally, it seems difficult to give a general formula. Nevertheless, in Proposition~\ref{prop:regulator_alpha_P}, we give a simple uniform formula for the regulator of $\alpha_P$, which gives the first two columns of the matrix in Theorem~\ref{thm:intro}. 

\begin{figure}[htbp]
    \centering
    \includegraphics[width=0.7\textwidth]{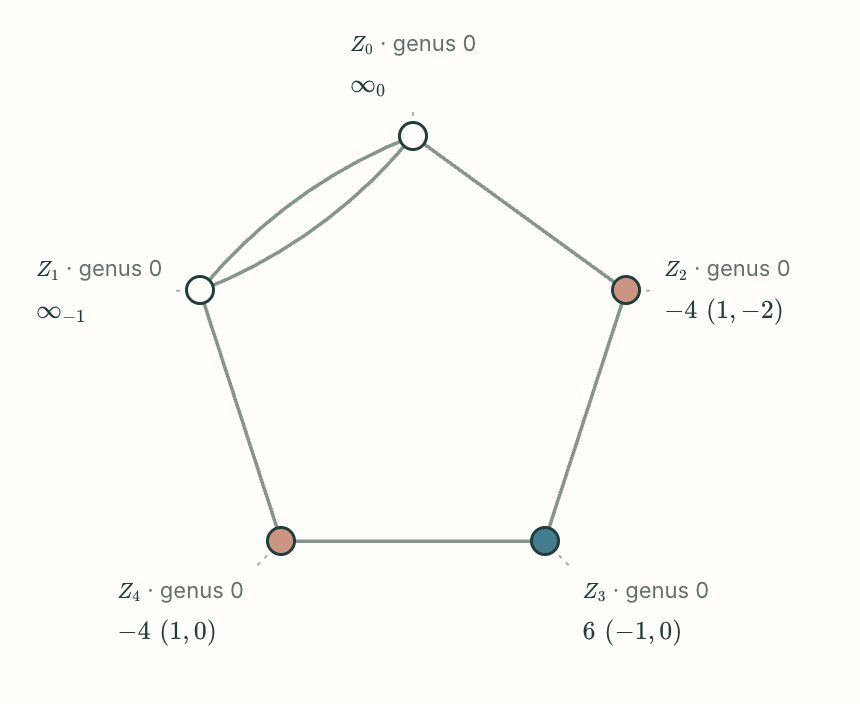}
    \caption{The dual graph for the redution of the curve \href{https://www.lmfdb.org/Genus2Curve/Q/604/a/9664/2}{\texttt{604.a.9664.2}} at $p = 2$, and the reductions of the relevant points. This is a screenshot from the associated \href{https://lac1213.github.io/hyperell-regulator/explorer/\#604.a.9664.2}{website}, where you can explore the full verification of the integrality criterion.}
    \label{fig:website_graph}
\end{figure}

A crucial condition in Beilinson's conjecture is the integrality of these classes in motivic cohomology. Indeed, even if one produces many classes, the theoretical and numerical relationships to $L$-values only seem to hold when the classes are integral. Thus, we study the integrality in \S\ref{sec:integrality} by applying a theorem of Scholl \cite{scholl2000integral}, which turns the integrality question
into a combinatorial property in terms of the reduction of the curve at bad primes. 
For each prime~$p$, let $F/\bbQ_p$ be a finite extension and $\cC$ a regular strictly semistable model of $C_F$. Let $L$ be the graph Laplacian of the dual graph $\Gamma$ of the special fibre of $\cC$. Let $Z_P$ and $Z_\cO$ be the vertices of $\Gamma$ which meet $P$ and $\cO$. See Figure~\ref{fig:website_graph} for an example of the dual graph and the reductions of a few points. Let $u = \sum_Z u_Z Z$ be a solution to the Poisson equation\footnote{Amusingly, $u$ can be interpreted as the electric potential. Therefore, the integrality of a motivic cohomology class can be computed in terms of the voltage across the vertices of the dual graph connected to a battery at the vertices $Z_P$ and $Z_\cO$.} $L u + Z_P - Z_\cO = 0$. In \S\ref{sec:integrality} we define an obstruction $\text{ob}_p(P - \cO)$ which is linear in $u$ and we prove the following criterion.

\begin{theorem}[special case of Theorem~\ref{thm:integrality_criterion}]
    The element $\alpha_P \in H^3_{\mathcal M}(C^2, \Q(2))_{\std}$ is integral if and only if $\textnormal{ob}_p(P - \cO) = 0$ for all primes $p$.
\end{theorem}

In particular, if assumption (ii) holds, then for every prime $p$, we have $Z_P = Z_\cO$ and $u = 0$ is a solution, hence $\textnormal{ob}_p(D) = 0$.

In practice, considering classes associated with points $P$ such that $P - \mathcal O$ is torsion led to two linearly independent integral classes only for 17 of the 87 genus two curves of conductor up to 1000 with $\varrho_\Q = 1$. To increase the coverage, we take linear combinations of such classes, which are defined in \S\ref{sec:classes_torsion_points}. Let $T \subset C(\overline \Q)$ be a {\em torsion packet}, i.e. a non-empty subset such that $P \in T$, if and only if $P - Q$ is torsion in the Jacobian of $C$ for all $Q \in T$. Then for any $G_\bbQ$ stable degree-zero divisor  $D$ supported on $T$, we define an element $\alpha(D) \in H^3_{\mathcal M}(C^2, \Q(2))_{\std}$ and prove an integrality criterion for $\alpha(D)$ in Theorem~\ref{thm:integrality_criterion}. By computing their regulators numerically, we find two linearly independent integral classes for 41 out of 87 curves and collect evidence for the rational relationship with the $L$-value. 

\subsubsection*{More on Theorem~\ref{thm:numerical_intro}.}

The point of Theorem~\ref{thm:numerical_intro} is to find an efficient algorithm to compute the entries of the matrix in Theorem~\ref{thm:intro} to arbitrary precision, with provable error bounds. A na\"ive implementation of the 2-dimensional regulator integrals using adaptive two-dimensional quadrature could not be improved beyond 10--15 digits of accuracy. Therefore, in Section~\ref{sec:regulator_computation}, we give an expression for the regulator integrals in terms of 1-dimensional integrals using Stokes' Theorem. 

\begin{figure}[htbp]
    \centering
    \includegraphics[width=\textwidth]{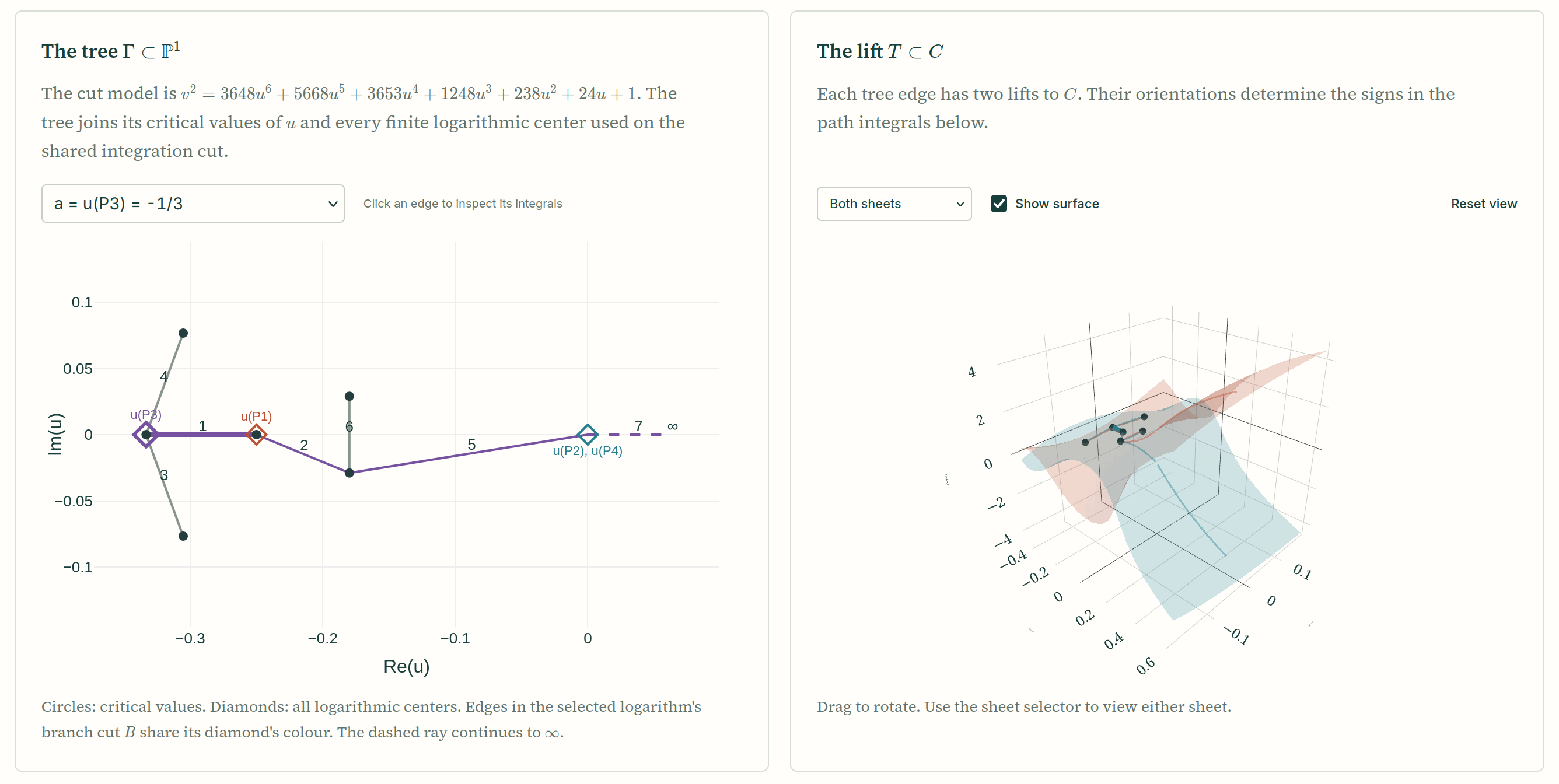}
    \caption{Screenshot from the associated \href{https://lac1213.github.io/hyperell-regulator/explorer/\#909.a.909.1}{website}, showing the cut for the genus 2 curve with LMFDB label \href{https://www.lmfdb.org/Genus2Curve/Q/909/a/909/1}{\texttt{909.a.909.1}}.}
    \label{fig:website}
\end{figure}

The basic idea is to cut up the hyperelliptic curve into 2 simply-connected sheets in order to convert the 2-dimensional integral to an integral over the cut. By choosing the cut to be the preimage of a convenient tree in the $x$-plane, we can moreover choose a path on the tree as the branch cut for the logarithmic factor of the integrand. With this choice, the integral over the cut simplifies to a bilinear expression of line integrals. An example of such a cut and the two sheets is displayed in Figure \ref{fig:website}. More similar plots can be found at \url{https://lac1213.github.io/hyperell-regulator/explorer/}.

Since our numerical computation has a certified error bound, it can be used to conclude the non-vanishing of the determinant of the matrices, yielding the following result.

\begin{theorem}
    For $41$ out of the $87$ genus two curves $C$ of conductor up to $1000$ with $\varrho_\bbQ = 1$, 
    $$\dim H^3_{\mathcal M}(C^2, \Q(2) )_\Z \geq 2.$$
    The list is given in Table~\ref{tab:torsion-integrality}.
\end{theorem}

\subsubsection*{More on Theorem~\ref{thm:modular_intro}.}

We devote Section~\ref{sec:modular_curves} to the case of modular curves. For the modular curves $X_0(26)$ and $X_0(37)$, we check that the single motivic class can be related to a class coming from quotients of the Ramanujan $\Delta$-function. For the modular curves $X_1(13)$, $X_1(16)$, and $X_1(18)$, we relate the two motivic classes to quotients of Siegel units. In both cases, this lets us relate the determinant of the regulator matrix to to Rankin--Selberg $L$-values via the Kronecker limit formula and the Rankin--Selberg method. We finally check this result agrees with the prediction of Theorem~\ref{thm:intro}. 

\subsection{Further examples}

We end the introduction by mentioning two particularly interesting examples. 
\begin{enumerate}
    \item Consider the genus 2 curve given by the equation $y^2 = 4x^5 + 1$. In this case, we can construct two integral classes, associated with the points $P = (0, 1)$ and $Q = (1, \sqrt{5})$. However, the $L$-function $L(\wedge^2 h^1(C), s)$ factors as a product of an Asai $L$-function and the Dedekind zeta function of $\Q(\sqrt{5})$. Thus, these two classes simultaneously {\em see} an Asai motivic cohomology class and the Golden ratio, the fundamental unit of $\Q(\sqrt{5})$. We work this out in detail in Example~\ref{ex:Asai}. As we explain there, the Asai factor in this example was the starting point for this paper.

    \item To see that there are infinitely many examples where our methods leads to the construction of two integral motivic cohomology classes, consider the family
    \[
      C_t \colon y^2+x(x-1)y=x(x-1)\left(x^3+tx^2-(t+1)x+1\right).
    \]
    The two points $(0,0)$ and $(1,0)$ give classes which one can check are integral whenever~$t \in \Z$. We expect them to be linearly independent for generic values of $t$, and we are planning to pursue a proof in future work which would describe the determinant of the matrix in Theorem~\ref{thm:intro} explicitly as a function of $t$.
\end{enumerate}

\subsection*{AI Methodology}

While the results, proofs, and exposition in the paper are our own,
we used AI tools to assist us with the code associated with this paper. After an initial draft of the ``{`\em na\"ive code}'' was written, we interacted with ChatGPT and Claude to improve the numerical accuracy and to debug cases that were not working. Through these interactions, we obtained an initial version of the integrality criterion, although both the final statement and the proof are our own. The numerical precision could not be improved beyond around 15 digits by the LLMs. A breakthrough came through the theoretical idea we present in Section~\ref{sec:regulator_computation}, which was subsequently implemented with substantial assistance from ChatGPT and Claude (\url{https://github.com/LAC1213/hyperell-regulator}). The figures, tables, and the associated website were also created with the help of ChatGPT.

This work was supported in part by a grant of access to OpenAI models to AH through the ChatGPT for Academic Researchers program.

\subsection*{Acknowledgements}
We thank Rob de Jeu for interesting discussions, Boris Andrews for helping us with the initial numerical evaluation of the regulator integral, and James Newton for pointing out that the meromorphic continuation of $L(\wedge^2 H^1(C), s)$ is known.

AH was partially supported by UK Research and Innovation grant MR/V021931/1. 
Part of this research was carried out during LA and HB's stay at the Max Planck Institute for Mathematics in Bonn. 
HB was supported by JSPS KAKENHI Grant Number JP25K23338 and by the Research Fellowship Promoting International Collaboration, the Mathematical Society of Japan. 

For the purpose of Open Access, the authors have applied a CC BY public copyright licence to any Author Accepted Manuscript (AAM) version arising from this submission.

\section{Preliminaries: motives and Beilinson's conjecture}

In this section, we recall briefly the statement of Beilinson's conjecture for motives, loosely following the exposition of~\cite{Prasanna_Venkatesh} and~\cite{jannsen1988withdrawn}. See also~\cite{Deninger-Scholl}, \cite{nekovar_survey}.

\subsection{Motives}

For an algebraic variety $X$ over $\Q$, we write $\CH^c(X)$ for the Chow group of irreducible codimension $c$ subvarieties of $X$ modulo rational equivalence. By a {\em motive} we always mean a Chow motive over $\Q$, i.e. a triple $M = (X, p, r)$ where $X$ is a smooth projective variety over $\Q$, $p$ is an idempotent in $\mathrm{CH}^{\dim(X)}(X \times X)$, and $r \in \Z$ is an integer indicating the Tate twist. Maps between motives are given by algebraic correspondences: the convention we use is the same as~\cite{Deligne}, i.e.\ a map $f \colon Y \to X$ induces a correspondence $[\Gamma_f] \in \CH^{\ast}(X \times Y)$ which we consider as a morphism from $X$ to $Y$. This is the more standard convention and opposite to the one in~\cite{Prasanna_Venkatesh}.

The category of motives admits a dual map $M \mapsto M^\vee$ and a symmetric monoidal structure given by
$$(X, p, r) \otimes (Y, q, s) \mapsto (X \times Y, p \times q, r + s).$$
The Tate motive is given by $\Q(-1) = (\P^1, \P^{1} \times \{0\}, 0)$, and we write
$$\Q(-n) := \begin{cases}
    \Q(-1)^{\otimes n} & n \geq 0, \\
    (\Q(-1)^\vee)^{\otimes (-n)} & n \leq -1.
\end{cases}$$
Note that $\Q(-1) = (\Spec(\Q), \id, -1)$ and hence $M(n) = M \otimes \Q(n)$ is explicitly given by $M(n) = (X, p, r+n)$ if $M = (X, p, r)$.

The category of smooth projective varieties $X$ over $\Q$ admits various cohomology functors
\begin{itemize}
    \item Betti cohomology $H^i_B(X_\C, \Q(j))$,
    \item algebraic de Rham cohomology $H^i_{\mathrm{dR}}(X, j)$, i.e.\ the usual algebraic de Rham cohomology group $H^i_{\mathrm{dR}}(X)$ with the shifted filtration $F^k H^i_{\mathrm{dR}}(X, j) = F^{k + j}H^i_{\dR}(X)$,
    \item $\ell$-adic cohomology $H^i_{\text{\'et}}(X_{\overline{\Q}}, \Q_\ell(j))$,
\end{itemize}
which factor through analogous functors on the category of motives called realizations. We denote them by replacing the variety $X$ with the motive $M$ in the obvious way. Note the distinction between the integer $r$ which records the Tate twist of the motive:
$$(X, p, r) = (X, p, 0) \otimes \Q(r)$$
and the integer $j$ which records a twist of the coefficients, e.g. $\Q(j) := (2\pi i)^j \Q$ for Betti cohomology and $\Q_\ell(j)$ is the $j$th power of the cyclotomic character for \'etale cohomology.

The $L$-function of a motive $M$ in degree $i$ is
$$L(M,i,s) := L(H^i_{\text{\'et}}(M_{\overline{\Q}}, \Q_\ell), s)$$ 
c.f.\ \cite[2.1.7]{Prasanna_Venkatesh}. When the motive is pure of weight $i$, we will omit the $i$ from notation and simply write $L(M,s)$ for $L(M, i, s)$. For example,
$$L(\Q(n), s) = L(\Q(n), -2n, s)  = \zeta(s + n).$$

We will need the de Rham theorem:
$$\comp \colon H^i_B(M_\C, \Q(j)) \otimes \C \overset\iso\to H^i_{\dR}(M, j) \otimes \C.$$
Moreover, there are natural complex conjugation maps $c_B$ and $c_{\dR}$ given on the two sides of the comparison theorem by $1 \otimes c$, where $c$ denotes the normal complex conjugation on $\C$. There is also a complex conjugation $F_\infty \colon H^i_B(M_\C, \Q) \to H^i_B(M_\C, \Q)$, induced by the involution on the $\C$-points of the underlying variety given by complex conjugation. We write $F_\infty \colon H^i_B(M_\C, \Q(j)) \to H^i_B(M_\C, \Q(j))$ for the resulting map, twisted by $(-1)^j$ to account for the coefficients. Altogether, we have the commutative diagram:
\begin{center}
    \begin{tikzcd}
        H^i_B(M_\C, \Q(j)) \otimes \C \ar[r, "\comp"] \ar[d, "F_\infty \circ c_B"] &  H^i_{\dR}(M, j)  \otimes \C \ar[d, "c_{\dR}"] \\
        H^i_B(M_\C, \Q(j)) \otimes \C \ar[r, "\comp"]  &  H^i_{\dR}(M, j) \otimes \C
    \end{tikzcd}
\end{center}
\cite[Prop.\ 1.4]{Deligne}.

We write $F^\ast$ for the filtration on the de Rham cohomology (of an algebraic variety or a motive). The Betti cohomology $H_B^i(M_\C, \Q(j))$ then becomes a Hodge structure which is pure of weight $w = i - 2j$ and we have the Hodge decomposition:
$$H_B^i(M_\C, \Q(j)) \otimes \C \iso \bigoplus\limits_{p + q = w} H^{p, q}.$$
Moreover, $F_\infty$ induces a complex-linear isomorphism between $H^{p,q}$ and $H^{q,p}$. We write $H_B^{\pm}$ for the $\pm$-eigenspaces of $F_\infty$. When $\pm = +$, we think of this as the ``Betti cohomology of $M_\R$'' and write
$$H^i_B(M_\R, \Q(j)) := H^i_B(M_\C, \Q(j))^{+}.$$
We will also use the notation $H^i_B(M_\R, \R(j)) := H^i_B(M_\R, \Q(j)) \otimes \R$ later on.

\subsection{Deligne periods and Deligne conjecture}\label{para:Deligne}

We fix an integer $i$ and consider the $L$-function $L(M, s) := L(M, i, s)$. There is a simple recipe~\cite[\S 5.3]{Deligne} which associates to the Hodge structure of a motive, a factor at infinity $L_\infty(M, s)$, which features in the conjectural functional equation for the $L$-function $L(M, s)$: one defines $\Lambda(M,s) = L(M,s) \cdot L_\infty(M, s)$ and expects the functional equation
$$\Lambda(M, s) = \epsilon(M,s) \Lambda(M, i+1-s)$$
for an explicit $\epsilon$-factor. We assume this holds when necessary. An integer $n$ is called {\em critical} if neither $L_\infty(M, s)$ nor $L_\infty(M, i+1-s)$ has a pole at $s = n$. 

Replacing $M$ with $M(n)$, we might as well assume that $n = 0$. Under the assumption that $M$ is critical at $s = 0$, when $w$ is even, one can check that $F_\infty$ acts on $H^{\frac{w}{2}, \frac{w}{2}}$ by a scalar $\epsilon = \pm 1$; we let $\epsilon = 0$ if $w$ is odd. Set $p^\pm := \frac{w - 1 \mp \epsilon}{2}$, $F^\pm := F^{p^{\pm}} H_{\dR}$, and $H^{\pm}_{\dR} := H_{\dR}/F^{\mp}$. When $n = 0$ is critical, one can check that the comparison theorem induces an isomorphism
\begin{center}
    \begin{tikzcd}
        H_{B}^{\pm} \otimes \C \ar[r, "\iso"] \ar[d, hook] \ar[r, swap, "I^\pm"] & H_{\dR}^\pm \otimes \C \\
        H_B \otimes \C \ar[r, "\mathrm{comp}"] & H_{\dR} \otimes \C \ar[u, two heads]
    \end{tikzcd}
\end{center}
The Deligne period $c^\pm(M) \in \C^\times/\Q^\times$ is then defined as the determinant of $I^\pm$ with respect to the natural Betti and de Rham $\Q$-structures. Note that under the assumptions that $n$ is critical and $F_\infty$ acts on $H^{\frac{w}{2}, \frac{w}{2}}$ as a scalar when $w$ is even, one can see that the maps $I^\pm$ are isomorphisms by computing dimensions.

Write $d^\pm := \dim(H_B^\pm)$. Since the entries of the matrix $I^+$, resp.\ $I^-$, are real, resp.\ purely imaginary, we see that $c^+(M)$ and $i^{d^-} c^-(M)$ are real numbers.

Deligne then conjectures that when $n$ is critical, $L(M, n)$ is a rational multiple of $c^+(M(n))$. All the periods $c^+(M(n))$ may be expressed in terms of $c^\pm(M)$ using the formula
$$c^\pm(M) = (2 \pi i)^{-d^\pm \cdot n} c^{\pm (-1)^n}(M(n))$$
\cite[(5.1.8)]{Deligne}. Therefore, the two periods $c^+(M)$ and $c^-(M)$ together with appropriate powers of $2 \pi i$ are enough to account for all critical values of $L(M, s)$. 

At points $s = n$ which are not critical, the transcendental part of the $L$-value is conjecturally not given by the {\em periods} above, but rather by {\em regulators} of classes in motivic cohomology. We discuss this next.

\subsection{Motivic cohomology via higher Chow groups}

In this section, we define motivic cohomology via a cubical variant of the higher Chow groups introduced by Bloch \cite{bloch86}. Let $X$ be an equidimensional scheme. Let $\square = \bbP^1 \setminus \{1\}$. We let $\partial \square^n \subset \square^n$ denote the union of the $2n$ faces $F_i^0 = \{ x_i = 0 \}$ and $F_i^\infty = \{x_i = \infty\}$ for $i = 1, \dots, n$ with $x_i$ being the coordinate on the $i$th factor of $\square^n$. More generally, a face of $\square^n$ is an intersection of some of the $F_i^\epsilon$. We let $Z^q(X, n)$ be the free abelian group generated by irreducible codimension $q$ subschemes $Y \subset X \times \square^n$, whose intersection with any face $F \subset X \times \square^n$ has codimension at least $q + \codim F$. We define a differential $d \colon Z^q(X, n) \to Z^q(X, n - 1)$ by
\[
    d (Y) = \sum_{j = 1}^n (-1)^j ( i^*_{F_j^\infty} (Y) - i^*_{F_j^0} (Y)),
\]
where 
\[
i_F^* (Y) = \sum_{\substack{Z \subset F \cap Y \\ \text{irreducible}}} \text{length}_{\mathcal{O}_{Y, Z}}(\mathcal{O}_{Y,Z}/(x)) (Z)\]
and $x$ is a meromorphic function on $X \times \square^n$ vanishing to order $1$ at $F$. 

It is straightforward to verify that $d^2 = 0$. We let $D^q(X,n) \subset Z^q(X,n)$ be the subgroup generated by degenerate cycles, i.e. those which are pull-backs of cycles via one of the projections $(x_1, \dots, x_n) \mapsto (x_1, \dots, \widehat{x_i}, \dots, x_n)$. 
The (cubical) higher Chow groups $\CH^q(X, n)$ are defined as the $n$th homology of $Z^q(X,\bullet)/D^q(X,\bullet)$ with respect to $d$. 
We define motivic cohomology as a renumbering of these higher Chow groups.

\para \label{def:motivic_cohomology} 
Let $X$ be a smooth projective scheme over $\bbQ$. An integral model of $X$ is a flat projective $\bbZ$-scheme $\cX$ together with an isomorphism $\cX_{\mathbb Q} \cong X$.  We define the \textit{motivic cohomology groups} of $X$ as
    $$H_{\mathcal M}^p(X, \Q(q)) := \CH^q(X, 2q - p) \otimes_\Z \Q.$$
When the variety $X$ has a regular integral model $\mathcal X$, we define the subspace of {\em integral classes} as
$$H_{\mathcal M}^p(X, \Q(q))_\Z := \mathrm{im}\left( \CH^q(\mathcal X, 2q - p) \otimes_\Z \Q \to \CH^q(X, 2q - p) \otimes_\Z \Q \right).$$ 
Both of these definitions extend to Chow motives $M$ realized within the algebraic variety $X$. 

In fact, Beilinson~\cite{beilinson1985higher} originally defined motivic cohomology in terms of $K$-theory groups and Bloch~\cite{bloch86, Bloch1994Moving} proved that these two definitions agree. See also~\cite{Levine1994HigherChow}. Scholl~\cite{scholl2000integral} gave a more general way to define a subspace of integral classes, without relying on the existence of a regular model, and hence also proved the independence of this definition of the regular model. 

\para
In the present work, we will be interested in the motivic cohomology group
$$H^3_{\mathcal M}(X, \Q(2)) = \CH^{2}(X, 1) \otimes_\bbZ \bbQ$$
and its subspace of integral elements for a surface $X/\bbQ$. In this case, consider a collection of irreducible curves $C_i \subset X$ together with functions $\varphi_i \colon C_i \to \P^1$ such that $\sum_i \div_{i}(\varphi_i) = 0$ (where for $C_i$ singular, the divisor $\div$ is taken on its normalization).
One can easily check that intersecting the graph $\Gamma_{\varphi_i} \subset C_i \times \P^1 \subset X \times \P^1$ with $X \times \square^1$ gives 
$$\sum_i \Gamma_{\varphi_i} \cap (X \times \square^1) \in Z^2(X, 1)$$
whose boundary is 0, and hence defines a class in $\CH^2(X,1)$, which we 
denote by $\sum_i (C_i, \varphi_i)$.
In fact, one can check that this defines an isomorphism
\begin{equation}\label{eqn:CH^2(X,1)_explicit}
    \frac{
    \ker\!\left(
    \displaystyle\bigoplus_{C\subset X} k(C)^\times
    \xrightarrow{\sum\operatorname{div}_C}
    \displaystyle\bigoplus_{x\in X^{(2)}} \mathbb Z
    \right)
    }{
    \operatorname{im}\!\left(
    K_2(k(X))
    \xrightarrow{\oplus_C\partial_C}
    \displaystyle\bigoplus_{C\subset X} k(C)^\times
    \right)
    }
    \overset\iso\to \CH^2(X, 1)
\end{equation}
\cite[Proposition~2.5.8]{LLZ2014}. 

\subsection{Regulator maps}

Bloch \cite{bloch86_conference} has constructed a regulator map 
\[
    H^p_{\mathcal M}(M, \Q(q)) \to H_{\mathcal{D}}^{p}(M_{\mathbb{C}}, \mathbb{Z}(q))
\]
where the latter is the Deligne cohomology group with integer coefficients (see~\cite{esnault_viehweg} for a definition of Deligne cohomology). It can be computed in terms of explicit integrals described in \cite{KLM}. For the sake of Beilinson's conjecture, we will be interested in the resulting map with real coefficients:
\[
    \reg \colon H^p_{\mathcal M}(M, \Q(q)) \to H_{\mathcal{D}}^{p}(M_{\mathbb{C}}, \mathbb{R}(q)).
\]
For $n \geq \frac{i}{2} + 1$, the latter Deligne cohomology group naturally sits inside the short exact sequence
\begin{equation}\label{eqn:ses:Beilinson}
    0 \to F^n H^i_{\dR}(M_\R) \to H^i_B(M_\R, \R(n-1)) \to H^{i+1}_{\mathcal D}(M_\R, \R(n))) \to 0,
\end{equation}
where the first map is induced by the comparison isomorphism together with the projection $\C \iso \R(n) \oplus \R(n-1) \twoheadrightarrow \R(n-1)$. Using the rational structures $F^n H^i_{\dR}(M) \subseteq F^n H^i_{\dR}(M_\R)$ and $H^i_B(M_\R, \Q(n-1)) \subseteq H^i_B(M_\R, \R(n-1))$ the short exact sequence~\eqref{eqn:ses:Beilinson} gives a rational structure
$$\mathcal R(M, i, n) \subseteq \det H^{i+1}_{\mathcal D}(M_\R, \R(n)).$$
Here and elsewhere, for a finite-dimensional vector space $V$, we write $\det V$ for top exterior power $\wedge^{\dim(V)} V$, which is a 1-dimensional vector space.

\subsection{Beilinson's conjecture at near-central points}

We review the statement of Beilinson's conjecture for the near-central values $n = \frac{i}{2} + 1$. The $L$-function $L(M, i, s)$ can have a pole at $n = \frac{i}{2} + 1$ and the order of the pole is predicted by the Tate conjecture~\cite{Tate1994}:
$$- \ord_{s = n} L(M, 2n-2, s) = \dim_\Q N^{n-1}(M),$$
where
$$N^{n-1}(M) := \frac{\CH^{n-1}(M)}{\CH^{n-1}(M)_{\mathrm{hom}}} \otimes \Q,$$
where $\CH^{n-1}(M)_{\mathrm{hom}}$ is the group of codimension $n-1$ algebraic cycles modulo {\em homological} equivalence.

This space comes equipped with an Abel--Jacobi map\footnote{See, for example, Nekovar's survey~\cite[(6.2)]{nekovar_survey} for a definition.}
$$N^{n-1}(M) \to H^{2n-1}_{\mathcal D}(M_\R, \R(n)),$$ 
and together with the regulator map above, we have a map
$$\reg \colon H^{2n-1}_{\mathcal M}(M, \Q(n)) \oplus N^{n-1}(M) \to H^{2n-1}_{\mathcal D}(M_\R, \R(n)),$$
which we still denote by $\reg$. 

\begin{conj}[Beilinson]\label{conj:Beilinson}
    \leavevmode
    \begin{enumerate}
        \item The map
        $$\reg \colon (H^{2n-1}_{\mathcal M}(M, \Q(n))_\Z \oplus N^{n-1}(M)) \otimes \R \to H^{2n-1}_{\mathcal D}(M_\R, \R(n))$$
        is an isomorphism.
        \item We have
        $$\det \reg (H^{2n-1}_{\mathcal M}(M, \Q(n))_\Z \oplus N^{n-1}(M)) = L^\ast(M, 2n-2, n-1) \cdot \mathcal R(M, 2n-2, n)$$
        as subspaces of $\det H^{2n-1}_{\mathcal D}(M_\R, \R(n))$, where $L^\ast(M, 2n-2, n-1)$ denotes the leading coefficient of $L(M, 2n-2, s)$ at $s=n-1$.
    \end{enumerate}
\end{conj}

In particular, part (1) of the conjecture leads to the prediction
\begin{equation}\label{eqn:Beilinson_rank}
    \dim H^{2n-1}_{\mathcal D}(M_\R, \R(n)) - \dim N^{n-1}(M) = \dim H^{2n-1}_{\mathcal M}(M,\Q(n))_\Z,
\end{equation}
and $\dim H^{2n-1}_{\mathcal D}(M_\R, \R(n))$ may easily be computed purely in terms of the Hodge structure of $M$. Together with the Tate conjecture and the functional equation, this means that
\begin{equation}\label{eqn:motivic_rank}
    \ord_{s=n-1}L(M,s) = \dim H^{2n-1}_{\mathcal M}(M,\Q(n))_\Z.
\end{equation}

In practice, we almost never know how to give upper bounds on the size of the motivic cohomology groups. We hence consider the {\em weak Beilinson conjecture}: the map in 1 is surjective and 2 is true for a subspace of the motivic cohomology group.

\begin{remark}
    When the motive $M$ is critical at $s = n$ in the sense of~\ref{para:Deligne}, the relevant motivic cohomology group is expected to be trivial, and this conjecture recovers Deligne's conjecture.
\end{remark}

\begin{remark}
    When $n > \tfrac{i}{2} + 1$, the conjecture does not involve the {\em correction term} $N^{n-1}(M)$~\cite[(6.1)]{nekovar_survey}. On the other hand, for $n = \frac{i+1}{2}$, this central $L$-value is always critical and hence there is no motivic cohomology groups involved, but the conjecture involves $\CH^n(M)_{\mathrm{hom}}$ and the Beilinson--Bloch height pairing on it~\cite[(6.5)]{nekovar_survey}.
\end{remark}

\section{Genus 2 curves and Beilinson's conjecture}

\begin{para}
    Let $C$ be a smooth projective curve of genus 2 over $\Q$. Let $\omega_C$ be the canonical bundle of $C$. Since $h^0(\omega_C) = g = 2$ and $\deg(\omega_C) = 2g - 2 = 2$, we see that the map $x \colon C \to \bbP^1$ corresponding to $\omega_C$ is of degree $2$.
    In this way, one can represent the curve $C$ by a hyperelliptic equation
    $$C \colon y^2 = f(x),$$
    where $f(x) \in \Z[x]$ is a separable polynomial of degree $5$ or $6$.
    
    When $\deg f = 5$, $C$ has a one (rational) point at infinity $\infty = [0:1:0] \in C(\Q)$. When $\deg f = 6$, $C$ has two points at infinity, but they might not be rational. We then write $\infty_a$ for the point at infinity with $y/x^3 \to a$. 

    Associated with $C$ is the Chow motive $h(C) := (C, \Delta_C, 0)$. In order to consider the part of the motive whose cohomology is supported $H^1$, we assume~$C$ has a rational point $P$, and define the following Chow projectors:
    $$p_0 := [P \times C],\ p_2 := [C \times P],\ p_1 := [\Delta_C] - p_0 - p_2.$$
    They lead to the decomposition into cohomological degrees in the category of Chow motives
    $$h(C) \iso \one \oplus h^{1}(C) \oplus \Q(-1).$$
    The associated motive $h^1(C)$ over $\Q$ has rank 4 and weight 1. Recall that $h^1(C) = h^1(\Jac(C))$, so we may identify it with a motive of an abelian surface.
\end{para}

\begin{para}
    The Betti realization $H_B(h^1(C)) = H^1_B(C(\C), \Q)$ is a 4-dimensional $\Q$-vector space together with the Hodge decomposition
    $$H_B^1(C(\C), \Q) \otimes \C = \underbrace{H^{1,0}}_{\dim = 2} \oplus \underbrace{H^{0,1}}_{\dim = 2}.$$
    The de Rham realization $H_{\dR}(h^1(C)) = H^1_{\dR}(C)$ is a 4-dimensional $\Q$-vector space together with the filtration
    $$0 \subseteq \underbrace{F^1 H_{\dR}(C)}_{\dim = 2} \subseteq H^1_{\dR}(C).$$
    A convenient basis for $F^1 H_{\dR}(h^1(C))$ is given by the holomorphic differentials
    $$\omega_1 := \frac{dx}{y}, \qquad \omega_2 := \frac{xdx}{y}.$$
    The de Rham Theorem gives an isomorphism
    $$\comp \colon H^1_B(C(\C), \Q) \otimes \C \xrightarrow{\sim} H^1_{\dR}(C) \otimes \C$$
    under which $H^{1,0}$ maps to $F^1 H_{\dR}(h^1(C)) \otimes \C$. 

    The action of $F_\infty$ breaks up the homology $H^1(C(\C), \Q)$ into two 2-dimensional eigenspaces $H^1(C(\C), \Q)^{\pm}$. To give an explicit version of Deligne's conjecture, we work with an explicit basis of homology via the natural duality between homology and cohomology. There are 2-dimensional eigenspaces $H_1(C(\C), \Q)^{\pm}$ for $F_\infty$ which are Lagrangian for the intersection pairing. We fix a basis $\gamma_1^+, \gamma_2^+$ of $H_1(C(\C), \Q)^{+}$ and let $\gamma_1^-, \gamma_2^-$ be the dual basis of $H_1(C(\C), \Q)^{-}$, i.e.\ the intersection pairing of $\gamma_i^+$ with $\gamma_j^-$ is $\delta_{ij}$. This is always possible over $\Q$, but not over $\Z$.
\end{para}

\begin{para}
    We consider
    $$c_{ij}^\pm := \int_{\gamma_j^{\pm}} \omega_i.$$
    Then the periods of $C$ are defined as
    $$c^\pm(C) := \det(c_{ij}^\pm).$$
    They may be interpreted entirely in terms of cohomology as follows: there is the tautological pairing
    $$\langle -, - \rangle \colon H^1(C(\C), \Q) \times H_1(C(\C), \Q) \to \Q,$$
    and 
    $$c_{ij}^\pm = \langle \omega_i, \gamma_j^\pm \rangle.$$
    We can use the pairing to get a dual basis
    $$H^1(C(\C), \Q)^\pm = \Q \widetilde \gamma_1^\pm \oplus \Q \widetilde \gamma_2^\pm,$$
    satisfying
    $$\langle \widetilde \gamma_i^\pm, \gamma_j^\pm \rangle = \delta_{ij} \delta_{\pm \pm}.$$
    On the other hand, there is the Poincar\'e duality
    $$\langle -, - \rangle_{\mathrm{PD}} \colon H^1(C(\C), \Z(1)) \times H^1(C(\C), \Z) \to \Z,$$
    which can be expressed using the comparison isomorphism as
    $$\langle \eta_1, \eta_2 \rangle_{\mathrm{PD}} := \frac{1}{2 \pi i} \int_{C(\C)} \comp(\eta_1) \wedge \comp(\eta_2).$$
    Then we note that
    $$\langle -, \widetilde \gamma_j^\pm \rangle_{\mathrm{PD}} = (2\pi i)^{-1} \langle -, \gamma_j^{\mp} \rangle.$$
    
    The dual of the comparison map $I^+$ gives the map $\comp_+$
    \begin{center}
    \begin{tikzcd}
        F^1 H^1_{\dR}(C) \otimes \R \ar[d, hook] \ar[r, "\comp_+"] & H^1_B(C(\C), \Q) \otimes \R \ar[d, hook] \\
        \ar[r] F^1 H^1_{\dR}(C) \otimes \C \ar[r, "\comp"] & H^1_B(C(\C), \Q) \otimes \C
    \end{tikzcd}
    \end{center}
    under which
    $$\omega_i \mapsto \sum_j c_{ij}^+ \widetilde \gamma_{j}^+.$$
    Therefore, we have the following relationship to Deligne's periods above:
    $$c^+(C) = c^+(h^1(C)(1)).$$
    For example, we expect that
    $$\frac{L(C,1)}{c^+(C)} \in \Q,$$
    where the $L$-function is associated with the $\ell$-adic realization $H_{\ell}(h^1(C)) \iso H^1_{\text{\'et}}(\Jac(C), \Q_\ell)$, the dual of the Tate module of $\Jac(C)$.
    Similarly:
    $$c^-(C) = c^-(h^1(C)(1)).$$
    For example, if $\chi$ is an odd quadratic character, then we expect that
    $$\frac{L(C, \chi, 1)}{c^-(C)} \in \Q$$
    (since $g(\chi)^2 \in \Q^\times$ in this case).
\end{para}

\begin{para} \label{para:chow}
In this paper, we will be interested in the motive $\wedge^2 h^1(C)$,
whose cohomological realizations are $\wedge^2 H^1(C)$. We define it
as a Chow motive as follows. Consider
\[
p := p_1\otimes p_1
=\operatorname{pr}_{13}^*p_1\cdot\operatorname{pr}_{24}^*p_1
\in \mathrm{CH}^2(C^2\times C^2)_{\Q},
\]
where the factors of $C^2\times C^2=C^4$ are ordered with the source
first and the target second. Since $p_1$ is idempotent, so is $p$,
and we can use it to define a Chow motive
\[
h^1(C)\otimes h^1(C):=(C\times C,p,0),
\]
whose realizations are $H^1(C)\otimes H^1(C)$.
Write $s:C^2\to C^2$ for the involution exchanging the two factors,
and put
\[
p' := \frac12(\Delta_{C^2}+\Gamma_s)\circ p.
\]
Since $\Gamma_s\circ\Gamma_s=\Delta_{C^2}$ and
$\Gamma_s\circ p=p\circ\Gamma_s$, we see that
\[
p'\circ p'
=\frac14(\Delta_{C^2}+\Gamma_s)^2\circ p^2
=\frac12(\Delta_{C^2}+\Gamma_s)\circ p
=p'
\]
modulo rational equivalence. We may therefore define
\[
\wedge^2 h^1(C):=(C^2,p',0).
\]
We check that its cohomological realizations are $\wedge^2 H^1(C)$.
Under the K\"unneth identification, the tensor $a\otimes b$,
for $a,b\in H^1(C)$, corresponds to
$\operatorname{pr}_1^*a\smile\operatorname{pr}_2^*b$,
and graded commutativity gives
\[
s^*(\operatorname{pr}_1^*a\smile\operatorname{pr}_2^*b)
=\operatorname{pr}_2^*a\smile\operatorname{pr}_1^*b
=-\operatorname{pr}_1^*b\smile\operatorname{pr}_2^*a.
\]
Thus $p'$ acts on $H^1(C)\otimes H^1(C)$ as
\[
a\otimes b\longmapsto
\frac12(a\otimes b-b\otimes a).
\]
Its image is $\wedge^2 H^1(C)$, as required.\footnote{
With the usual geometric commutativity constraint on Chow motives,
this construction is the categorical symmetric square of $h^1(C)$.
We use notation reflecting its cohomological realizations.}
This motive has rank $\binom42=6$ and is pure of weight $2$.
\end{para}

\begin{para}
The cup product induces a morphism of Chow motives
\[
\smile:\wedge^2 h^1(C)\longrightarrow h^2(C)\simeq\Q(-1);
\]
explicitly, it is induced by pullback along the diagonal
$C\to C\times C$, followed by projection onto $h^2(C)$.
We construct its kernel by splitting off a Tate summand.
Recall that $p_1$ is a divisor class on $C\times C$, and put
\[
p_1\times p_1
=\operatorname{pr}_{12}^*p_1\cdot\operatorname{pr}_{34}^*p_1
\in\mathrm{CH}^2(C^4)_{\Q}.
\]
(Note that $p_1\times p_1$ is different from the projector
$p=p_1\otimes p_1$.)
Since $p_1$ is self-transpose and idempotent, the divisor $p_1$
is fixed by $s$ and by $p$, so $(p')_*p_1=p_1$.
Moreover, $p'$ is self-transpose. This gives
\[
p'\circ(p_1\times p_1)
=(p_1\times p_1)\circ p'
=p_1\times p_1.
\]
The self-intersection of the diagonal has degree
$\deg(\Delta_C^2)=2-2g=-2$. Using $\deg(P)=1$, we obtain
\[
\deg(p_1^2)
=(2-2g)-2-2+2
=-2g=-4.
\]
Composition of product correspondences therefore gives
\[
(p_1\times p_1)\circ(p_1\times p_1)
=\deg(p_1^2)(p_1\times p_1)
=-4(p_1\times p_1).
\]
It follows that
\[
q:=p'+\frac14(p_1\times p_1)
\]
is an idempotent modulo rational equivalence, since
\[
q^2
=p'+\frac12(p_1\times p_1)
+\frac1{16}(-4)(p_1\times p_1)
=p'+\frac14(p_1\times p_1)
=q.
\]
Define
\[
M_{\mathrm{std}}(C):=(C^2,q,0).
\]
To identify the complementary summand, we give a section of
the cup product morphism $\smile$. The divisor $p_1$ defines
a morphism
\[
\sigma:\Q(-1)\longrightarrow\wedge^2 h^1(C).
\]
After identifying $h^2(C)$ with $\Q(-1)$, the cup product
morphism is represented by intersection with $p_1$: indeed,
cup product followed by the trace is represented by $\Delta_C$,
whose projection under $p$ is $p_1$. Consequently,
\[
\smile\circ\sigma
=\deg(p_1^2)\,\mathrm{id}_{\Q(-1)}
=-4\,\mathrm{id}_{\Q(-1)},
\qquad
\sigma\circ\smile=p_1\times p_1.
\]
Thus $-\frac14\sigma$ is a section of $\smile$, and
\[
q=p'+\frac14\sigma\circ\smile.
\]
In particular, $\smile\circ q=0$, and $q$ acts as the identity
on every morphism into $\wedge^2 h^1(C)$ annihilated by $\smile$.
Hence $M_{\mathrm{std}}(C)$ is the categorical kernel of $\smile$,
and
\begin{equation}
\label{eqn:wedge^2}
\wedge^2 h^1(C)
\simeq M_{\mathrm{std}}(C)\oplus\Q(-1).
\end{equation}
Thus $M_{\mathrm{std}}(C)$ has rank $5$ and weight $2$. 
We use the untwisted normalization; the weight-zero standard
normalization is $M_{\mathrm{std}}(C)(1)$.
\end{para}

\begin{para}
    The name \emph{standard motive} comes from the language of automorphic representation. Consider the abelian surface $A = \Jac(C)$ and suppose that $\End_\Q(A) = \Z$. The Paramodularity Conjecture~\cite{brumer2014paramodular} predicts that associated with $A$ is a cuspidal automorphic representation $\pi$ of $\mathrm{GSp}_4(\mathbb{A}_{\mathbb{Q}})$, with trivial central character, such that 
    $$L(A, s) = L(s - \tfrac{1}{2}, \pi, \mathrm{spin}).$$
    Here, $L(A, s) = L(C,s)$ is the $L$-function of the motive $h^1(A) \iso h^1(C)$ (normalized motivically), and $L(s, \pi, \mathrm{spin})$ is the degree-four spin $L$-function (normalized unitarily), associated with the {\em spin representation}
    $$\mathrm{spin} \colon \widehat{\mathrm{GSp}}_4 = \mathrm{GSpin}_5(\mathbb{C})
    \to \GL_4(\C).$$
    Instead, we can consider the {\em standard representation}
    $$
    \mathrm{std} \colon \widehat{\mathrm{GSp}}_4 = \mathrm{GSpin}_5(\mathbb{C}) \twoheadrightarrow \mathrm{SO}_5(\mathbb{C})
    \hookrightarrow \mathrm{GL}_5(\mathbb{C}),
    $$
    then we have the identity
    \[
    L(M_{\std}(C),s)=L(s-1,\pi,\std).
    \]
    (Again, the LHS is normalized motivically and the RHS is normalized unitarily.)
\end{para}

\begin{para}
    Note that both $M_{\std}$ and $\wedge^2 h^1(C)$ are realized within $C^2$, and hence we can identify their realizations with subspaces of $H^1(C) \otimes H^1(C) \subseteq H^2(C^2)$ via Künneth. More specifically, given $\omega, \eta \in H^1(C)$, we write 
    \begin{align}
        \omega \otimes \eta & := \pi_1^\ast \omega \otimes \pi_2^\ast \eta \in H^2(C^2) \label{eqn:otimes_def} \\
        \omega \wedge \eta & := \omega \otimes \eta - \eta \otimes \omega \in H^2(C^2). \label{eqn:wedge_def}
    \end{align}
    While the latter is a cohomology class in $H^2(C^2)$, the idempotent defining the motive $\wedge^2 h^1(C)$ fixes it, and hence we think of it as a class in $H^2(\wedge^2 h^1(C))$.
\end{para}

\begin{para}
    We can figure out the Hodge structure of $M_{\std} := M_{\std}(C)$ using equation~\eqref{eqn:wedge^2}. First, for $\wedge^2 h^1(C)$, we have: 
    \begin{align*} 
        \omega_1 \wedge \omega_2 & \in H^{2,0}(\wedge^2 h^1(C)), \\
        \omega_1 \wedge \overline{\omega_1}, \omega_2 \wedge \overline{\omega_2}, 
        \omega_1 \wedge \overline{\omega_2}, \omega_2 \wedge \overline{\omega_1} & \in H^{1,1}(\wedge^2 H^1(C)), \\
        \overline{\omega_1} \wedge \overline{\omega_2} & \in H^{0,2}(\wedge^2 H^1(C)).
    \end{align*}
    In particular, we have
    \begin{align*}
        \dim (H^{2,0}) & = 1, \\
        \dim ((H^{1,1})^{F_\infty = +1}) & = 1, \\
        \dim ((H^{1,1})^{F_\infty = -1}) & = 3,
    \end{align*}
    and recalling that $\Q(-1)$ has the Hodge structure $H^{1,1} = \C$ with $F_\infty = -1$ gives:
    \begin{align*}
        \dim (H^{2,0}(M_{\std})) & = 1, \\
        \dim (H^{1,1}(M_{\std})^{F_\infty = +1}) & = 1, \\
        \dim (H^{1,1}(M_{\std})^{F_\infty = -1}) & = 2,
    \end{align*}
    giving the $\Gamma$-factors \cite[\S 5.3]{Deligne}
    $$L_\infty(M_{\std}) = \Gamma_\C(s) \cdot \Gamma_\R(s) \cdot \Gamma_\R(s-1)^2.$$
    Therefore, $L_\infty(M_{\std})$ has a double pole at $s = 1$. 

    According to the rank part of Beilinson's Conjecture~\ref{conj:Beilinson}, we expect that 
    $$\dim(H^3_{\mathcal M}(M_{\std}(C), \Q(2))_\Z) = 2 + \mathrm{ord}_{s=2} L(M_{\std}(C), s),$$
    where $H^3_{\mathcal M}(M_{\std}(C), \Q(2))_\Z$ denotes the space of integral classes in motivic cohomology.
\end{para}

\begin{para}\label{para:simple_or_not}
    We discuss briefly when $L(M_{\std}, s)$ is conjectured to have a pole. Recall that $h^1(C) \iso h^1(A)$ where $A := \Jac(C)$ is the Jacobian of $C$. Write $\mathrm{NS}(A) := \Pic(A)/\Pic^0(A)$ for the N\'eron–-Severi group, let $\varrho_\bbQ(A)$ be the \textit{Picard number} of $A$
    \begin{equation}
        \varrho_\bbQ(A) := \rank_\Z \mathrm{NS}(A) = \End^0(A)^{\dagger = 1},
    \end{equation}
    where $\dagger$ denotes the Rosati involution. Using the Tate conjecture for abelian surfaces, this leads to the following prediction based on~\eqref{eqn:motivic_rank}.
    
    \begin{conj}\label{conj:Beilinson_rank}
        The space of integral motivic classes $H^3_{\mathcal M}(M_{\std}(C), \Q(2))_\Z$ and $H^3_{\mathcal M}(\wedge^2 h^1(C), \Q(2))_\Z$ both have dimension $3 - \varrho_\bbQ$. The different possibilities are listed in Table~\ref{tab:abelian-surface-ns-over-q}. 
    \end{conj}

    \begin{table}[htbp]
    \centering
    \makebox[\textwidth][c]{
    \begin{tabular}{@{}ccccc@{}}
    \toprule
    $\operatorname{End}^0(A)$
      & $\dim_{\mathbb Q} \End^0(A)$ & $\varrho_{\mathbb Q}(A)$ & $\dim H^3_{\mathcal M}(M, \Q(2))_\Z$ & $\dim N^{1}(M)$ \\
    \midrule
    $\mathbb Q$              & 1 & 1 &  2? & 0 \\
    Imaginary quadratic & 2 & 1& 2? & 0  \\
    Real quadratic    & 2 & 2 & 1? & 1 \\
    $\mathbb Q\times\mathbb Q$ & 2 & 2 & 1? & 1 \\
    $M_2(\mathbb Q)$          & 4 & 3 & 0? & 2\\
    \bottomrule
    \end{tabular}
    }
    \caption{Endomorphism algebras and Néron--Severi ranks over
    $\mathbb Q$ for abelian surfaces. The motive $M$ in the last two columns is $M = M_{\std}(C)$, where $A = \Jac(C)$. The penultimate column is the prediction of the rank part of Beilinson's Conjecture~\ref{conj:Beilinson_rank}. }
    \label{tab:abelian-surface-ns-over-q}
    
    \end{table}
    
    For example, suppose that $A$ is isogenous to a product of elliptic curves $E_1$ and $E_2$. Then
    $$L(M_{\std}(C),s) = L(E_1 \times E_2, s) \cdot \zeta(s-1),$$
    because
    $$\wedge^2 h^1(C) \iso h^1(E_1) \otimes h^1(E_2) \oplus \wedge^2 h^1(E_1) \oplus \wedge^2 h^1(E_2)$$
    and $\wedge^2 h^1(E_1) = \Q(-1) = \wedge^2 h^1(E_2)$.
\end{para}

\begin{para}\label{para:explicit_Beilinson}
    The next goal is to discuss the relationship between the conjectural classes in $H^3_{\mathcal M}(M_{\std}(C), \Q(2))_\Z$ and $L$-values. 

    First, we will discuss some natural generators of the relevant Deligne cohomology group. We work explicitly with $H^{1,1}(\wedge^2 h^1(C))$. A basis of $H^{1,1}(\wedge^2 h^1(C))^{F_\infty = -1}$ is given by
    \begin{align*}
        \delta_{1,1} & := \omega_1 \wedge \overline{\omega_1}  \\
        \delta_{2,2} & := \omega_2 \wedge \overline{\omega_2} \\
        \delta_{1,2} & := \omega_1 \wedge \overline{\omega_2} + \omega_2 \wedge \overline{\omega_1}
    \end{align*}
    Writing these in terms of $\omega_1 = \frac{dx}{y}, \omega_2 = \frac{xdx}{y}$, unwinding the notations~\eqref{eqn:otimes_def} and \eqref{eqn:wedge_def}, we get
    \begin{align*}
        \delta_{1,1} & = \frac{dx_1}{y_1} \wedge \frac{d\overline{x_2}}{\overline{y_2}} - \frac{d\overline{x_1}}{\overline{y_1}} \wedge \frac{dx_2}{y_2},  \\
        \delta_{2,2} & = x_1 \overline{x_2} \frac{dx_1}{y_1} \wedge \frac{d\overline{x_2}}{\overline{y_2}} - \overline{x_1} x_2 \frac{d\overline{x_1}}{\overline{y_1}} \wedge \frac{dx_2}{y_2}, \\
        \delta_{1,2} & = \frac{dx_1}{y_1} \wedge \frac{\overline{x_2} d \overline{x_2}}{\overline{y_2}} - 
        \frac{\overline{x_1}d \overline{x_1}}{\overline{y_1}} \wedge \frac{d x_2}{y_2} 
        + \frac{x_1 dx_1}{y_1} \wedge \frac{d \overline{x_2}}{\overline{y_2}} 
        - \frac{d\overline{x_1}}{\overline{y_1}} \wedge \frac{x_2 dx_2}{y_2}  \\
         & = (\overline{x_2} + x_1)\frac{dx_1}{y_1} \wedge \frac{d\overline{x_2}}{\overline{y_2}} - ( \overline{x_1} + x_2 )\frac{d\overline{x_1}}{\overline{y_1}} \wedge \frac{dx_2}{y_2}.
    \end{align*}
    Finally, we record the restrictions of $\delta_{i,j}$ we will be interested in. We consider the diagonal embeddings $\Delta \colon C \to C \times C$
    \begin{align}
        \Delta^\ast(\delta_{1,1}) = 2 \frac{dx d\overline{x}}{y \overline{y}}, \quad \Delta^\ast(\delta_{2,2}) = 2 |x|^2 \frac{dx d\overline{x}}{y \overline{y}}, \quad \Delta^\ast(\delta_{1,2}) = 4 \Re(x) \frac{dx d\overline{x}}{y \overline{y}},\label{eqn:Delta*alpha} 
    \end{align}
    Finally, recall that the motive $M_{\text{std}}$ is defined as the kernel of the cup product map
    \[
    \wedge^2 h^1(C) \to h^2(C) \cong \rationals(-1),
    \]
    which factors through the map 
    \[
    \Delta^* : h^2(C \times C) \to h^2(C) \cong \rationals(-1).
    \]
\end{para}

\para
    In this paragraph, we compute the prediction of Beilinson's conjecture for $\wedge^2 := \wedge^2 h^1(C)$. The computation loosely follows the proof of~\cite[Theorem 5.6]{horawa2025motivic}. The short exact sequence underlying Beilinson's conjecture for the leading term $L^*(\wedge^2 h^1(C), 1)$ is
    \begin{center}
        \begin{tikzcd}[row sep = small, column sep = tiny]
            0 \ar[r] & F^2 H^2_{\dR}(\wedge^2_\R) \ar[r] & H^2_B(\wedge^2_\R, \R(1)) \ar[r] & H^3_{\mathcal D}(\wedge^2_\R, \R(2)) \ar[r] & 0, \\
            & \omega_1 \wedge \omega_2 & u_{ij} := \widetilde \gamma_i^+ \wedge \widetilde \gamma_j^-(1),\ i, j = 1,2 & \reg(\alpha_i),\ i = 1, 2, 3.
        \end{tikzcd}
    \end{center}
    
    To compute the image of $\omega_1 \wedge \omega_2$ under the comparison isomorphisms, it is enough to pair it with $\gamma_i^+ \wedge \gamma_j^-$ under the tautological pairing:
    \begin{align*}
        \langle \omega_1 \wedge \omega_2, \gamma_i^+ \wedge \gamma_j^- \rangle & = \langle \omega_1, \gamma_i^+ \rangle \langle \omega_2, \gamma_j^- \rangle - \langle \omega_1, \gamma_j^- \rangle \langle \omega_2, \gamma_i^+ \rangle \\
        & = c_{1i}^+c_{2j}^- - c_{1j}^-c_{2i}^+.
    \end{align*}
    Then we note that
    $$\langle \widetilde \gamma_i^+ \wedge \widetilde \gamma_j^-, \gamma_k^+ \wedge \gamma_\ell^- \rangle = \delta_{ik} \delta_{j\ell},$$
    and conclude that
    $$\omega_1 \wedge \omega_2 \mapsto \sum_{i,j} (2\pi i)^{-1} (c_{1i}^+c_{2j}^- - c_{1j}^-c_{2i}^+) u_{ij} .$$

    Next, we define $v_4$ as this image of $\omega_1 \wedge \omega_2$ in $H^2_B(\wedge^2_\R, \R(1))$ and complete it to a basis of $H^2_B(\wedge^2_\R, \Q(1))$ by taking $v_1 := u_{11}/c$, $v_2 = u_{12}$, $v_3 = u_{22}$ where $c$ is chosen so that
    $$v_1 \wedge v_2 \wedge v_3 \wedge v_4 = u_{11} \wedge u_{12} \wedge u_{21} \wedge u_{22},$$
    i.e.\
    $$c = -(2\pi i)^{-1}(c_{12}^+ c_{21}^- - c_{11}^- c_{22}^+).$$
    Next, we consider a basis $\alpha_1, \alpha_2, \alpha_3$ of $N^1(\wedge^2) \oplus H^3_{\mathcal M}(\wedge^2, \Q(2))_\Z$, and the associated regulators 
    $$\reg(\alpha_i) \in H^3_{\mathcal D}(\wedge^2_\R, \R(2)).$$
    Lifting them to $H^2_B(\wedge^2_\R, \R(1))$ gives 
    $$\reg(\alpha_i) = \sum_j a_{ij} v_j$$
    and the conjecture predicts that
    $$L^\ast(\wedge^2 h^1(C), 1) \sim_{\Q^\times} \det(a_{ij})_{1 \leq i,j \leq 3}.$$

\para \label{para:PD} Let $X$ be any smooth proper complex algebraic surface (e.g. $X = C^2_\C$). Poincar\'e duality on Betti cohomology of $X$ is the following pairing:
$$\langle -, - \rangle_{\mathrm{PD}} \colon H^2_B(X(\C), \R(1))  \times H^2_B(X(\C), \R(1)) \overset{\cup}\to H^4_B(X(\C), \R(2))\overset{\mathrm{Tr}}{\to} \R,$$
$$\langle \eta_1, \eta_2 \rangle_{\mathrm{PD}} = \frac{1}{(2\pi i)^2} \int_{X(\C)} \eta_1 \wedge \eta_2.$$
It is compatible with the Hodge structure on $H^2_B(X(\bbC), \bbC)$ and induces a pairing
$$\langle -, - \rangle_{\PD} \colon H^3_{\mathcal D}(\wedge^2_\R, \R(2)) \times H^{1,1}(\wedge^2)^{F_\infty = -1} \to \R.$$
Indeed, we choose a lift of a class in $H^3_{\mathcal D}(\wedge^2_\R, \R(2))$ to $H^2_B(\wedge^2_\R, \R(1))$ and use Poincar\'e duality to pair with $H^{1,1}(\wedge^2)^{F_\infty = -1} \subseteq H^2_B(\wedge^2_\R, \R(1))$. This is independent of the choice of lift since $H^{2,0}$ pairs trivially with $H^{1,1}$. 

\para    We use Poincar\'e duality to give an explicit description of $\det(a_{ij})_{i,j}$. We have 
    \begin{align*}
        \langle \reg(\alpha_i), \delta_{k\ell} \rangle_{\mathrm{PD}} & = \sum_{j} a_{ij} \langle v_j, \delta_{k\ell} \rangle_{\mathrm{PD}},
    \end{align*}
    which shows that
    $$\det \left(\langle \reg(\alpha_i), \delta_{k\ell} \rangle_{\mathrm{PD}}\right)_{\substack{1\leq i\leq 3\\ kl \in\{11,12,22\}}} = \det(a_{ij})_{1 \leq i,j \leq 3} \cdot \det (\langle u_{ij}, \delta_{k \ell} \rangle_{\mathrm{PD}})_{\substack{ij\in\{11,12,22\} \\ kl \in\{11,12,22\}}} / c.$$
    At this point, it is easiest to recall that
    $$\langle -, \widetilde \gamma_i^\pm \rangle_{\mathrm{PD}} = (2\pi i)^{-1} \langle -, \gamma_i^{\mp} \rangle,$$
    and hence on $\wedge^2$,
    $$\langle \eta_1 \wedge \eta_2, \widetilde \gamma_i^+ \wedge \widetilde \gamma_j^- \rangle_{\mathrm{PD}} = (2\pi i)^{-2} (\langle \eta_1, \gamma_i^- \rangle \langle \eta_2, \gamma_j^{+} \rangle - \langle \eta_1, \gamma_j^+ \rangle \langle \eta_2, \gamma_i^{-} \rangle  ).$$
    Moreover, note that
    $$\langle \overline{\omega_i}, \gamma_j^\pm \rangle = \langle \omega_i, F_\infty(\gamma_j^\pm) \rangle = \pm c_{ij}^\pm.$$
    We get
    $$\langle \omega_k \wedge \overline{\omega_\ell}, u_{ij} \rangle_{\mathrm{PD}} = (2\pi i)^{-1}(c_{ki}^- c_{\ell j}^+ - c_{kj}^+ (-c_{\ell i}^-)) = (2 \pi i)^{-1} (c_{ki}^- c_{\ell j}^+ + c_{kj}^+ c_{\ell i}^-).$$
    Recalling that $\delta_{kk} = \omega_k \wedge \overline{\omega_k}$ and $\delta_{12} = \omega_{1} \wedge \overline{\omega_2} + \omega_2 \wedge \overline{\omega_1}$, this gives
    \begin{align*}
        (2\pi i)\langle \delta_{kk}, u_{ij} \rangle_{\mathrm{PD}} & = c_{ki}^- c_{k j}^+ + c_{kj}^+ c_{k i}^-, \\
        (2\pi i)\langle \delta_{12}, u_{ij} \rangle_{\mathrm{PD}} & = (c_{1i}^- c_{2 j}^+ + c_{1j}^+ c_{2 i}^-) + (c_{2i}^- c_{1 j}^+ + c_{2j}^+ c_{1 i}^-) = 2(c_{1i}^- c_{2 j}^+ + c_{1j}^+ c_{2 i}^-).
    \end{align*}
    
    We compute the determinant
    $$\det (c_{ki}^- c_{\ell j}^+ + c_{kj}^+ c_{\ell i}^-)_{\substack{k\ell \in \{11, 12, 22\} \\ ij \in \{11, 12, 22\}}} = - 4 c^+(C) c^-(C) (c_{12}^+ c_{21}^- - c_{22}^+ c_{11}^-).$$
    Altogether, we see that
    \begin{align*}
        (2\pi i)^3 \det \langle \reg(\alpha_i), \delta_{k\ell} \rangle_{\mathrm{PD}} & =( \det a_{ij} ) \cdot ( \det ((2 \pi i) \langle u_{ij}, \delta_{k \ell} \rangle_{\mathrm{PD}}) ) / c \\
        & = 8 (2\pi i) (\det a_{ij}) c^+(C) c^-(C).
    \end{align*}
    Therefore, Beilinson's conjecture leads to the following prediction.

    \begin{conj}\label{conj:Beilinson_explicit}
        Let $C$ be a genus 2 curve and let $\alpha_1, \alpha_2, \alpha_3$ be a basis of $N^1(\wedge^2) \oplus H^3_{\mathcal M}(\wedge^2, \Q(2))_\Z$. Then
        $$L^\ast(\wedge^2 h^1(C), 1) \sim_{\Q^\times} (2\pi i)^2 \frac{ \det \langle \reg(\alpha_i), \delta_{k\ell} \rangle_{\mathrm{PD}} }{c^+(C) c^-(C)}.$$ 
    \end{conj}

\begin{para} 
    Next, we observe that there is always a Tate class $\alpha_3 := \Delta C \subseteq C \times C$ which projects non-trivially to $\wedge^2 H^1(C)$.
    
    For a divisor $Z$ on $X$, its contribution to Deligne cohomology is the image of its twisted Betti cycle class, projected to $\wedge^2$. The twisted class is $(2\pi i)$ times the ordinary topological Poincar\'e dual of $Z(\C)$. (See, for example, ~\cite[1.1.4]{Voisin2014} for details.)

    Therefore, the lift of $\reg(\alpha_3)$ to Betti cohomology is $(2 \pi i) \eta_C$, where $\eta_C$ is the class in cohomology Poincar\'e dual to the diagonal. 
    
    Altogether, the $3 \times 3$ matrix $\langle \reg(\alpha_i) ,\delta_{k\ell} \rangle_{\PD}$ takes the shape
    $$ 
    \begin{pmatrix}
        \langle \reg(\alpha_1) ,\delta_{11} \rangle_{\PD} & \langle \reg(\alpha_2) ,\delta_{11} \rangle_{\PD} & a_{11} \\
        \langle \reg(\alpha_1) ,\delta_{12} \rangle_{\PD} & \langle \reg(\alpha_2) ,\delta_{12} \rangle_{\PD} & a_{12} \\
        \langle \reg(\alpha_1) ,\delta_{22} \rangle_{\PD} & \langle \reg(\alpha_2) ,\delta_{22} \rangle_{\PD} & a_{22}
    \end{pmatrix}
    $$
    with
    \begin{align}
        a_{ij} & = \frac{1}{2 \pi i} \int\limits_{\Delta C(\C)} \Delta^\ast \delta_{ij} = \frac{1}{2 \pi i} \int\limits_{C(\C)} d_{ij}(x) \frac{dx d\overline{x}}{y \overline{y}} \label{eqn:aij} \\
        d_{ij}(x) & = 
        \begin{cases}
            2 & (i,i) = (1,1), \\
            2|x|^2 & (i,i) = (2,2), \\
            4\Re(x) & (i,j) = (1,2).
        \end{cases} \label{eqn:dij}
    \end{align}
\end{para}

\begin{para}\label{para:regulators_CH^2(X,1)}
 Finally, we give an explicit expression for $\langle \reg(\alpha), \delta \rangle_{\PD}$. Recall that when $X$ is a surface, elements $\alpha \in H^3_{\mathcal M}(X, \Q(2))$ are represented via equation~\eqref{eqn:CH^2(X,1)_explicit} by $\sum_i (C_i ,\varphi_i)$ where $C_i$ are irreducible curves in $X$, $\widetilde{C_i}$ are their normalizations, and $\varphi_i \colon \widetilde{C_i} \to \P^1$ are rational functions. Then:
 $$\langle \reg(\alpha), \delta \rangle_{\PD} = \frac{1}{2\pi i} \sum_i  \int_{\widetilde{C_i}(\C)} \log|\varphi_i| \cdot \delta|_{\widetilde{C_i}(\C)}.$$ 
 See, for example, \cite{KLM}.
\end{para}   

\section{Classes in \texorpdfstring{$H^3_{\mathcal M}(C^2, \Q(2))_\Z$}{H3M(C2, Q(2))Z} from torsion packets} \label{sec:classes_torsion_points}

\para
Let $C$ be a smooth proper curve of genus 2 over a number field $K$. Let $P, Q \in C(K)$ be two points such that $P - Q$ is torsion of order $N$ in the Jacobian of $C$. Let $\varphi$ be a function on $C$ with divisor $NP - NQ$, witnessing the torsion of $P - Q$. The expression
\begin{equation}\label{eqn:alpha_{P,Q}}
    (\Delta C, \varphi \circ \pi_1) - (\{P\} \times C, \varphi \circ \pi_2) - (C \times \{Q\}, \varphi \circ \pi_1)
\end{equation}
defines a motivic cohomology class $$\alpha_{\varphi} \in H^3_{\mathcal M}(C^2, \Q(2))$$
 via~\eqref{eqn:CH^2(X,1)_explicit}. Indeed, writing $\alpha_\varphi = \sum (C_i, \varphi_i)$, we just need to check that $\sum_i \div \varphi_i = 0$. This holds since the sum of divisors is given by
\begin{align*}
    N \left( (P, P) - (Q, Q) - ((P, P) - (P, Q)) - ((P,Q) - (Q, Q)) \right) = 0.
\end{align*}
Note that the class itself depends on the chosen function $\varphi$ and not just the points $P$ and $Q$. However, if $\varphi_1,\varphi_2$ both have divisor $N P - NQ$, then $\varphi_1 / \varphi_2 = c \in K^\times$ and $\alpha_{\varphi_1} - \alpha_{\varphi_2} = \alpha_c$ is \emph{decomposable} in the following sense.

\begin{definition}
We let $H^3_{\mathcal M}(C^2, \Q(2))_{\text{dec}}$ denote the image of 
\begin{align*}
    (\CH^1(C^2) \otimes_\Z K^\times) \otimes_\Z \Q  & \to \CH^2(C^2, 1) \otimes_\Z \Q.
\end{align*}
\end{definition}

\begin{example}
For any $c \in K^\times$, seen as the constant function on $C$, the class $\alpha_c$ is decomposable, since it is the image of $\Delta C \otimes c - (\{P\} \times C) \otimes c - (C \times \{Q\}) \otimes c$. 
\end{example}

\para \label{def:motivic_cohomology_std}
The quotient of $H^3_{\mathcal M}(C^2, \Q(2))$ by the vector space generated by classes of the form $\alpha_c$ for $c \in K^\times$ is denoted by $H^3_{\mathcal M}(C^2, \Q(2))_{\text{std}}$.
The projection $H^3_{\mathcal{M}}(C^2, \Q(2)) \to H^3_{\mathcal{M}}(M_{\std}(C), \Q(2))$ factors through $H^3_{\mathcal M}(C^2, \Q(2))_{\text{std}}$, which motivates the notation.

\begin{para}
    A non-empty subset $T \subset C(\overline{K})$ is called a\textit{ torsion packet} if $P \in T$ if and only if, for every $Q \in T$ the difference $P - Q$ is torsion in the Jacobian of $C$ \cite{baker_poonen}. Given a torsion packet~$T$, let $\bbQ\langle T \rangle_0$ be the $\bbQ$-vector space of degree-zero of formal sums $\sum_{P \in T} a_P P$ such that $\sum_P a_P = 0$. It carries a natural action by $G_K$, the absolute Galois group of $K$.
\end{para}

\begin{lemma}
    Assume that $T \subset C(K)$. There is a unique linear map
    \[
        \alpha \colon \bbQ \langle T \rangle_0 \to H^3_{\mathcal M}(C^2, \Q(2))_{\textnormal{std}}
    \]
    such that for $P, Q \in T$ and a function $\varphi$ with divisor $N P - N Q$, we have $\alpha(P - Q) = \tfrac1N \alpha_\varphi$.
\end{lemma}

\begin{proof}
    Fix $P_0 \in T$. A basis of the vector space $\bbQ\langle T \rangle_0$ is given by the elements $P - P_0$ for $P \in T \setminus \{P_0\}$. 
    If $\varphi_1, \varphi_2$ are function with divisors $N_1 P - N_1 P_0$ and $N_2 P - N_2 P_0$, then we have $\varphi_1^{N_2} = c \varphi_2^{N_1}$ for some constant $c \in K^\times$. Hence, $N_2 \alpha_{\varphi_1} - N_1 \alpha_{\varphi_2}$ is decomposable. This shows that the map 
    \[
    \alpha \colon P - P_0 \mapsto \frac{1}{N_1}\alpha_{\varphi_1}
    \]
    is unique and well-defined.
\end{proof}

\begin{corollary}
    There is a unique linear map
    \[
        \alpha \colon \bbQ \langle T \rangle_0^{G_K} \to H^3_{\mathcal M}(C^2, \Q(2))_{\textnormal{std}}
    \]
    such that for $D \in \bbQ \langle T \rangle_0$ whose support is defined over a finite Galois extension $K'/K$, we have $\alpha( \sum_{\sigma \in \Gal(K'/K)} \sigma^*(D)) = \sum_{\sigma \in \Gal(K'/K)} \sigma^* \alpha(D)$.
\end{corollary}

\begin{prop}\label{prop:P+P-_decomposable}
    Let $T$ be a torsion packet stable under $\iota$ and
    $D \in \bbQ \langle T \rangle_0^{G_K}$. Then we have $\iota^* \alpha(D) = \alpha(D)$. In particular, if $P \in C(K)$ is such that $P - \iota(P)$ is torsion, then $\alpha(P - \iota(P)) = 0$.
\end{prop}
\begin{proof}
    It suffices to show that $\alpha( P - \iota(P)) = 0$ for all $P \in T$. 
    Let $\varphi \colon C \to \P^1$ be a function such that $\operatorname{div}(\varphi) = N(P - \iota(P))$. Then $\varphi \circ \iota$ has divisor $N(\iota(P) - P)$, and hence
    $$\varphi \cdot (\varphi \circ \iota) \equiv c \in K^\times.$$
    Writing $\tau$ for the swap map $C \times C \to C \times C$, we have
    \begin{align*}
       \partial ( \{\varphi \circ \pi_1, \varphi \circ \pi_2\}) & = N(C \times \{P\}, \varphi) - N(C \times \{\iota(P)\}, \varphi) \\
       & \quad - N(\{P\}\times C, \varphi) + N(\{\iota(P)\} \times C, \varphi)  \\
       & = N(\alpha_{\varphi} - \tau^\ast \alpha_{\varphi}).
    \end{align*}
    Hence, $\alpha_\varphi = \tau^* \alpha_\varphi$ and 
    $$
    \iota^* \tau^* \alpha_{\varphi} = (\Delta C, \varphi \circ \iota) - ( \{P\} \times C, \varphi \circ \iota) - (C \times \{\iota(P)\}, \varphi \circ \iota) = \alpha_{c \varphi^{-1}}.
    $$
    Thus, it suffices to show that $\iota^* \alpha_\varphi = \alpha_\varphi$. One can check explicitly that $p\alpha_\varphi = \alpha_\varphi$, where $p$ is the idempotent defined in \S\ref{para:chow} cutting out the motive $h^1(C) \otimes h^1(C)$. Therefore, it remains to prove that $\iota$ acts as $-1$ on $h^1(C)$. For this last claim consider the graph $\Gamma_\iota \in \CH^1(C \times C)$ and observe that
    \[
        \Gamma_\iota + \Delta C = \tau(\Gamma_x) \circ \Gamma_x.
    \]
    In $\CH^1(\mathbb{P}^1 \times \mathbb{P}^1)$ we have $\Delta \mathbb{P}^1 = p_0 + p_2 = \{0\} \times \mathbb{P}^1 + \mathbb{P}^1 \times \{0\}$. Hence,
    \[
     \Gamma_\iota + \Delta C = \tau(\Gamma_x) \circ (p_0 + p_2) \circ  \Gamma_x = (x \times x)^* (p_0 + p_2) = p_0 + p_2 + \iota(p_0) + \iota(p_2) 
    \]
    is killed by $\Delta C - \frac{1}{2} ( p_0 + p_2 + \iota(p_0) + \iota(p_2) )$, which is a projector for $h^1(C)$.
\end{proof}

\subsection{Integrality} \label{sec:integrality}
    We say that $\alpha(D)$ is integral if it is equal to an integral class modulo the group generated by the $\alpha_c$ for $c \in K^\times$. We can use the results of \cite{scholl2000integral} to give a complete characterisation of the integrality of $\alpha(D)$.
    Let $\mathfrak{p}$ be a prime of bad reduction for $C$ and $F/K_{\mathfrak{p}}$ be a finite extension with residue field $k$ such that $C_{F}$ has semistable reduction. Let $\mathcal{C}/ \cO_{F}$ be a regular strictly semistable model of $C_F$, i.e. a regular model with geometrically reduced special fibre with strict normal crossings. 

    \para Let $s \colon \mathcal{X} \to \mathcal{C} \times_{\mathcal{O}_F} \mathcal{C}$ be the regular model of $C \times_F C$ obtained by blowing up the points $(P,Q)$ for all pairs of nodes $P,Q$ in the special fibre of~$\mathcal{C}$.
    Let $Y$ be the special fibre of $\mathcal{X}$. In \cite[Part II]{scholl2000integral} it is shown that an element $\alpha \in \CH^2(C \times C, 1)$ is integral if and only if for every $\mathfrak{p}$, it lies in the kernel of the composition
    \begin{equation} \label{eqn:scholl_map}
        \CH^2(C_F \times_F C_F, 1) \otimes \bbQ_\ell \xrightarrow{\partial_{\mathfrak{p}}} \CH^1(Y) \otimes \bbQ_\ell \to H^2(Y_{\overline{k}}, \bbQ_\ell(1))^\vee.
    \end{equation}
    The right-hand map sends a smooth proper curve $B \subset Y_{\overline{k}}$ to the functional $\xi \mapsto \tr_B(\xi|_B)$ on $H^2(Y_{\overline{k}}, \bbQ_\ell(1))$, and is extended linearly to $1$-cycles, where $\tr_B \colon H^2(B, \bbQ_\ell(1)) \to \bbQ_\ell$ is the natural isomorphism. We write $\langle B, \xi \rangle := \tr_B(\xi|_B)$. 
    The map $s$ is an isomorphism away from the points $(e,e')$, where $e, e'$ are nodes of $\cC_{\overline{k}}$, and the fibre of $Y_{\overline{k}}$ over $(e,e')$ is a quadric $S_{e,e'} \cong \bbP^1 \times \bbP^1$. This gives an exact sequence
    \begin{equation}\label{eqn:H^2(Y_kbar)_ses}
        0 \to H^2(\cC_{\overline{k}} \times \cC_{\overline{k}}, \bbQ_\ell(1)) \xrightarrow{s^*} H^2(Y_{\overline{k}}, \bbQ_\ell(1)) \xrightarrow{r} \bigoplus_{e,e'} H^2(S_{e,e'}, \bbQ_\ell(1)).
    \end{equation}

    For irreducible components $Z, W$ of $\cC_{\overline{k}}$ we write $\widetilde{Z \times W}$ for the strict transform of $Z \times W$. It is the blow-up of $Z \times W$ at the points $(e,e')$ with $e \in Z$ and $e' \in W$, and it meets $S_{e,e'}$ in the exceptional curve $X^{Z,W}_{e,e'}$ above $(e,e')$, which is a line on $S_{e,e'}$. The irreducible components of $Y_{\overline{k}}$ are the $\widetilde{Z \times W}$ and the $S_{e,e'}$. The reduced surface $Y_{\overline{k},\mathrm{red}}$ has simple normal crossings, while each $S_{e,e'}$ occurs with multiplicity $2$ in the special fibre of $\mathcal{X}$. Similarly, $\widetilde{\Delta \cC}$ and $\widetilde{\Delta Z}$ denote the strict transforms of the diagonals of $\cC$ and of $Z$.

    \para Let $\Gamma$ be the dual graph of $\cC_{\overline{k}}$: its vertices are the irreducible components of $\cC_{\overline{k}}$, and its edges are the nodes, each node joining the two components passing through it. It is connected, and it has no loops since $\mathcal{C}$ is strictly semistable. Let $C_0(\Gamma)$ be the $\bbQ$-vector space spanned by the vertices of $\Gamma$ and $C_1(\Gamma)$ the $\bbQ$-vector space spanned by the edges. Let
    $L \colon C_0(\Gamma) \to C_0(\Gamma)$ be the graph Laplacian defined by $L (\sum_{Z} u_Z Z) = - \sum_{Z, W} u_Z (Z \cdot W) W$, where $Z \cdot W$ is the intersection number on $\mathcal{C}$. For each edge $e$ of $\Gamma$ choose an orientation $e \colon Z_1 \to Z_2$ such that there are no directed cycles in $\Gamma$ and define $\partial \colon C_1(\Gamma) \to C_0(\Gamma)$ by $\partial e = Z_2 - Z_1$. We define $H_1(\Gamma) = \ker(\partial)$. It is the first homology of $\Gamma$, and its dual $H^1(\Gamma) = H_1(\Gamma)^\vee$ is the cohomology of $\Gamma$. Let $d \colon C_0(\Gamma) \to C_1(\Gamma)$ be the transpose of $\partial$ with respect to the bases of vertices and edges. Then $C_1(\Gamma) = H_1(\Gamma) \oplus \im(d)$ is an orthogonal decomposition for the inner product in which the edges are orthonormal, and $\partial$ is injective on $\im(d)$ and $L = \partial \circ d$.

    \para We now describe where curves in the exceptional locus of $s$ are sent by the cycle class map. 
    By the projection formula, the cycle class of a curve contained in some $S_{e,e'}$ vanishes on the image of $s^*$, so it is determined by its pairing with the image of the restriction map $r$. To describe this image, let $e \colon Z_1 \to Z_2$ and $e' \colon W_1 \to W_2$ be oriented as above, and let $h_1(e,e'), h_2(e,e') \in H^2(S_{e,e'}, \bbQ_\ell(1))$ be the classes of the lines $X^{Z_1,W_1}_{e,e'}$ and $X^{Z_1,W_2}_{e,e'}$. These lie in different rulings of $S_{e,e'}$, so $h_1^2 = h_2^2 = 0$ and $h_1 h_2 = 1$. More generally, $X^{Z_i,W_j}_{e,e'}$ has class $h_1(e,e')$ if $(\partial e)_{Z_i}(\partial e')_{W_j} = 1$ and class $h_2(e,e')$ if $(\partial e)_{Z_i}(\partial e')_{W_j} = -1$. We define the map
    \begin{align*}
        \eta \colon C_1(\Gamma) \otimes C_1(\Gamma) &\to \bigoplus_{e,e'} H^2(S_{e,e'}, \bbQ_\ell(1)) \\
        \quad e \otimes e' &\mapsto h_1(e,e') - h_2(e,e').
    \end{align*}
    For a curve $B \subset S_{e,e'}$ with $(B \cdot h_1, B \cdot h_2) = (d_1, d_2)$,
    we have $\tr_B(\eta(x)\rvert_{B}) = x_{e,e'} (d_1 - d_2)$ for $x = \sum_{e,e'} x_{e,e'}\, e \otimes e' \in C_1(\Gamma) \otimes C_1(\Gamma)$.
    For an edge $e \colon Z_1 \to Z_2$, let $E_e = \widetilde{\Delta \cC} \cap S_{e,e}$. Since $\widetilde{\Delta \cC}$ is the blow-up of $\cC$ at the nodes, $E_e$ is an exceptional curve above $e$, which lies on $S_{e,e}$. It meets the disjoint lines $X^{Z_1,Z_1}_{e,e}$ and $X^{Z_2,Z_2}_{e,e}$ of class $h_1(e,e)$, hence
    \[
        \tr_{E_e}(\eta(x)\rvert_{E_e}) = x_{e,e}.
    \]

    In the first part of the following lemma, we show that this map lifts to a map from graph homology to $H^2(Y_{\overline k}, \Q_\ell)$ via the exact sequence~\eqref{eqn:H^2(Y_kbar)_ses}:
    \begin{center}
        \begin{tikzcd}
            & & H_1(\Gamma)^{\otimes 2} \otimes \Q_\ell \ar[r] \ar[d, "\widetilde \eta"] & C_1(\Gamma)^{\otimes 2} \otimes \Q_\ell \ar[d, "\eta"] \\
            0 \ar[r] &  H^2(\cC_{\overline{k}} \times \cC_{\overline{k}}, \bbQ_\ell(1)) \ar[r, "s^*"] & H^2(Y_{\overline{k}}, \bbQ_\ell(1)) \ar[r, "r"] & \bigoplus\limits_{e,e'} H^2(S_{e,e'}, \bbQ_\ell(1)) 
        \end{tikzcd}
    \end{center}
    In the second part, we show that this, together with Chern classes of vertical divisors, is enough to generate the cohomology group $H^2(Y_{\overline{k}}, \bbQ_\ell(1))$.

\begin{lemma} \label{lem:eta} 
    \leavevmode
    \begin{enumerate}
        \item For $x \in H_1(\Gamma) \otimes H_1(\Gamma) \otimes \bbQ_\ell$ there is a class $\tilde\eta(x) \in H^2(Y_{\overline{k}}, \bbQ_\ell(1))$ such that $r(\tilde\eta(x)) = \eta(x)$ and, for all components $Z, W$ of $\cC_{\overline{k}}$,
        \[
            \tilde\eta(x)\rvert_{\widetilde{Z \times W}} = \sum_{e \in Z,\ e' \in W} (\partial e)_Z (\partial e')_W\, x_{e,e'}\, X^{Z,W}_{e,e'}.
        \]
        Moreover, $\langle B, \tilde\eta(x) \rangle$ is independent of the choice of $\tilde{\eta}$ for every curve $B \subset Y_{\overline{k}}$.
        \item $H^2(Y_{\overline{k}}, \bbQ_\ell(1))$ is spanned by $s^* H^2(\cC_{\overline{k}} \times \cC_{\overline{k}}, \bbQ_\ell(1))$, the classes $\tilde\eta(x)$ for $x \in H_1(\Gamma) \otimes H_1(\Gamma) \otimes \bbQ_\ell$, and the classes $c_1(\mathcal{O}_{\mathcal{X}}(\mathcal{V}))\rvert_{Y_{\overline{k}}}$ of the vertical divisors $\mathcal{V} = S_{e,e'}$ and $\mathcal{V} = \widetilde{Z \times W}$ of $\mathcal{X}$.
\end{enumerate}
\end{lemma}
\begin{proof}
        Let $Y_i$ be the irreducible components of $Y_{\overline{k},\mathrm{red}}$ and let $Y_{ij} = Y_i \cap Y_j$ and $Y_{ijk} = Y_i \cap Y_j \cap Y_k$.
        Put
        \[
            Y^{(0)} := \bigsqcup_{i} Y_i, \qquad  Y^{(1)} := \bigsqcup_{i < j} Y_{ij}, \qquad Y^{(2)} := \bigsqcup_{i < j < k} Y_{ijk}
        \]
        and let $i^{(k)} \colon Y^{(k)} \to Y$ be the natural map. Since $Y_{\overline{k},\mathrm{red}}$ has simple normal crossings, we have the resolution of \'etale sheaves
        \[
            0 \to \bbQ_\ell(1) \to i^{(0)}_* \bbQ_\ell(1) \to i^{(1)}_* \bbQ_\ell(1)  \to i^{(2)}_* \bbQ_\ell(1)  \to 0,
        \]
        with differentials the alternating sums of the restriction maps. Filtering it by degree induces a spectral sequence
        \[
            E_{1}^{p,q} = H^q(Y^{(p)}, \bbQ_\ell(1)) \implies H^{p + q}(Y_{\overline{k}}, \bbQ_\ell(1)).
        \]
        By purity, we have $E_{\infty}^{p,q} = E_2^{p,q}$. Let $F^\bullet$ be the resulting filtration of $H^2(Y_{\overline{k}}, \bbQ_\ell(1))$. 
        Since $Y^{(k)} = \emptyset$ for $k \geq 3$, we have $F^3 = 0$.
        The edge map $H^2(Y_{\overline{k}}, \bbQ_\ell(1)) \to E_\infty^{0,2} \subset H^2(Y^{(0)}, \bbQ_\ell(1))$ is the restriction to the components. Hence the subspace $F^1$ is given by those classes which vanish on each $Y_i$, and $r$ factors through $\gr^0 = F^0/F^1$. The quotient
        $\gr^0 = E_2^{0,2}$ is identified with tuples of classes $\xi_{Y_i} \in H^2(Y_i, \bbQ_\ell(1))$ which agree on the intersections $Y_{ij}$.
        Let $\xi \in \gr^0$ and write
        \begin{align*}
            \xi_{S_{e,e'}} &= a_1(e,e')\, h_1(e,e') + a_2(e,e')\, h_2(e,e'), \\
            \xi_{\widetilde{Z \times W}} &= s^* c_{Z,W} + \sum_{e \in Z,\ e' \in W} b_{Z,W}(e,e')\, X^{Z,W}_{e,e'},
        \end{align*}
        with $c_{Z,W} \in H^2(Z \times W, \bbQ_\ell(1))$. 
        The space $Y^{(1)}$ is the disjoint union of the exceptional lines $X^{Z,W}_{e,e'}$ and the strict transforms of $\{e\} \times W$ and $Z \times \{e'\}$.
        Since $\xi_{S_{e,e'}}$ and $\xi_{\widetilde{Z \times W}}$ agree on $X_{e,e'}^{Z,W}$, we have
        that $a_2(e,e') = - b_{Z,W}(e,e')$, when $(\partial e)_Z (\partial e')_W = 1$
        and $a_1(e,e') = - b_{Z,W}(e,e')$ otherwise, since $X^{Z,W}_{e,e'}$ has self-intersection $-1$ on $\widetilde{Z \times W}$. Succinctly, we have
        \[
            -b_{Z_2, W}(e,e') + b_{Z_1, W}(e,e') = (\partial e')_W (a_2(e,e') - a_1(e,e'))
        \]
        for any edge $e \colon Z_1 \to Z_2$ and any edge $e'$ meeting $W$.
        Moreover, $\xi_{\widetilde{Z_1 \times W}}$ and $\xi_{\widetilde{Z_2 \times W}}$ agree on $\widetilde{\{e\} \times W}$ for $e \in Z_1 \cap Z_2$ and $\xi_{\widetilde{Z \times W_1}}$ and $\xi_{\widetilde{Z \times W_2}}$ agree on $\widetilde{Z \times \{e'\}}$ for $e' \in W_1 \cap W_2$.  This shows that
        \begin{align*}
            \tr_{\widetilde{\{e\} \times W}}( \xi \rvert_{\widetilde{\{e\} \times W}}) &= \tr_{\{e\} \times W}(c_{Z_1,W} \rvert_{\{e\} \times W}) + \sum_{e' \in W} b_{Z_1,W}(e, e') \\
            &= \tr_{\{e\} \times W}(c_{Z_2,W} \rvert_{\{e\} \times W}) + \sum_{e' \in W} b_{Z_2,W}(e, e').
        \end{align*}
        Put $t = \sum_{Z,W} \tr_{\{q\} \times W}(c_{Z,W} \rvert_{\{q\} \times W})\, Z \otimes W \in C_0(\Gamma) \otimes C_0(\Gamma) \otimes \bbQ_\ell$, where $q \in Z$ is any point (the trace does not depend on $q$), and
        $a = \sum_{e,e'} (a_2(e,e') - a_1(e,e'))\, e \otimes e' \in C_1(\Gamma) \otimes C_1(\Gamma) \otimes \bbQ_\ell$.
        The displayed equality together with the relation between the $a_i$ and the $b_{Z,W}$ gives
        \begin{equation}\label{eqn:eta-compat-t}
            (d \otimes 1)\, t = (1 \otimes \partial)\, a.
        \end{equation}
        The same argument for the curves $\widetilde{Z \times \{e'\}}$ gives
        \begin{equation}\label{eqn:eta-compat-tprime}
            (1 \otimes d)\, t' = (\partial \otimes 1)\, a,
        \end{equation}
        where $t' = \sum_{Z,W} \tr_{Z \times \{q'\}}(c_{Z,W} \rvert_{Z \times \{q'\}})\, Z \otimes W$ for points $q' \in W$.
        Conversely, a tuple $(\xi_{Y_i})$ of the above shape with these $a_i$, $b_{Z,W}$, $t$, $t'$ satisfying~\eqref{eqn:eta-compat-t} and~\eqref{eqn:eta-compat-tprime} agrees on all double curves, and hence defines an element of $\gr^0$.

        To construct the lift $\tilde \eta(x)$, we take $\xi \in \gr^0$ with $a_1 = x, a_2 = -x, c_{Z,W} = 0$ and $b_{Z,W}(e,e') = (\partial e)_Z (\partial e')_W x_{e,e'}$. These satisfy the relation between the $a_i$ and the $b_{Z,W}$. Moreover $t = t' = 0$ and $a = -2x$, so \eqref{eqn:eta-compat-t} and \eqref{eqn:eta-compat-tprime} hold because $x$ is a cycle in each variable. Hence $\xi$ is an element of $\gr^0$, and we let $\tilde\eta(x)$ be any lift of it to $H^2(Y_{\overline{k}}, \bbQ_\ell(1))$. By construction, $r(\tilde\eta(x)) = \eta(x)$ and $\tilde\eta(x)$ has the stated restrictions to the $\widetilde{Z \times W}$.
        Two lifts differ by an element of $F^1$, which restricts to zero on every component. Since every curve lies in some component, $F^1$ pairs trivially with any curve, so the pairings $\langle B, \tilde \eta(x) \rangle$ are well-defined.

        Now let $\omega \in H^2(Y_{\overline{k}}, \bbQ_\ell(1))$. By the exact sequence~\eqref{eqn:H^2(Y_kbar)_ses}, the kernel of $r$ is $s^* H^2(\cC_{\overline{k}} \times \cC_{\overline{k}}, \bbQ_\ell(1))$. So for the second part of the lemma we need to show that $r(\omega)$ lies in the span of the classes $r(\tilde\eta(x))$ and $r(c_1(\mathcal{O}(\mathcal{V}))\rvert_{Y_{\overline{k}}})$ for the vertical divisors $\mathcal{V}$ in the statement. Let
        $\xi \in \gr^0$ be the image of $\omega$, with associated $a_1$, $a_2$, $a$, $t$, $t'$.

        The divisor $S_{e,e'}$ restricts to $-(h_1 + h_2)$ on $S_{e,e'}$, since its normal bundle is $\mathcal{O}(-1,-1)$, and to zero on the other quadrics. Adding its class to $\omega$ changes $a_1(e,e')$ and $a_2(e,e')$ by the same amount, so so may assume that $a_1 + a_2 = 0$. 
        
        We next show that we may assume $a \in \operatorname{im}(d)^{\otimes 2}$. The decomposition $C_1(\Gamma) = H_1(\Gamma) \oplus \operatorname{im}(d)$ is orthogonal for the inner product in which the edges are orthonormal. Write $a = a_{HH} + a_{HB} + a_{BH} + a_{BB}$ according to the decomposition
        \[
            C_1(\Gamma)^{\otimes 2} = H_1(\Gamma)^{\otimes 2} \oplus \bigl(H_1(\Gamma) \otimes \operatorname{im}(d)\bigr) \oplus \bigl(\operatorname{im}(d) \otimes H_1(\Gamma)\bigr) \oplus \operatorname{im}(d)^{\otimes 2}.
        \]
        By~\eqref{eqn:eta-compat-t}, $(1 \otimes \partial)\, a =
        (1 \otimes \partial)(a_{HB} + a_{BB})$ lies in
        $\operatorname{im}(d) \otimes C_0(\Gamma)$.
        Since $(1 \otimes \partial)(a_{HB}) \in H_1(\Gamma) \otimes C_0(\Gamma)$
        and $(1 \otimes \partial)(a_{BB}) \in \operatorname{im}(d) \otimes C_0(\Gamma)$,
        this forces $(1 \otimes \partial)(a_{HB}) = 0$, hence $a_{HB} = 0$. Similarly, \eqref{eqn:eta-compat-tprime} gives $a_{BH} = 0$. Since adding $\tilde\eta(x)$ changes $a$ by $-2x$, we may assume that $a \in \im(d)^{\otimes 2}$ by replacing $\omega$ with $\omega + \tilde\eta(\tfrac{1}{2}a_{HH})$. 
        
        Now, $a \in \im(d)^{\otimes 2}$. Consider the divisor $\widetilde{Z \times W}$, which meets $S_{e,e'}$ transversally in the line $X^{Z,W}_{e,e'}$ if $e \in Z$ and $e' \in W$, and is disjoint from $S_{e,e'}$ otherwise. It restricts to $h_1(e,e')$ or $h_2(e,e')$ according to whether $(\partial e)_Z (\partial e')_W$ is $1$ or $-1$. Hence, for $y = \sum_{Z,W} y_{Z,W}\, Z \otimes W \in C_0(\Gamma) \otimes C_0(\Gamma) \otimes \bbQ_\ell$, the class $\sum_{Z,W} y_{Z,W}\, c_1(\mathcal{O}(\widetilde{Z \times W}))\rvert_{Y_{\overline{k}}}$ has
        \[
            a = -\sum_{e,e'} \Bigl(\sum_{Z,W} (\partial e)_Z (\partial e')_W\, y_{Z,W}\Bigr)\, e \otimes e' = -(d \otimes d)(y).
        \]
        Thus, subtracting a suitable combination of the classes of the $\widetilde{Z \times W}$ from $\omega$ achieves $a = 0$. This implies $r(\omega) = 0$ since $\omega \rvert_{S_{e,e'}} = \xi_{S_{e,e'}} = 0$. Consequently, $\omega$ lies in the image of $s^*$ and the claim follows.
    \end{proof}
    
    \para For $u \in C_0(\Gamma)$ and $\gamma,\delta \in H_1(\Gamma)$, we define
    \[
        Q_u(\gamma,\delta) = \sum_{e \in Z \cap W} (u_Z + u_W) \tr_{E_e}(\eta(\gamma \otimes \delta) \rvert_{E_e}) =  \sum_{e \in Z \cap W} (u_Z + u_W) \gamma_e \delta_e,
    \]
    where the sums run over the edges $e$ of $\Gamma$ and $Z$, $W$ denote the endpoints of $e$. This means that $Q_u(\gamma, \delta) = \langle \sum_{e} (u_Z + u_W) E_e, \tilde\eta(\gamma \otimes \delta) \rangle$.
    The obstruction of an element $u \in C_0(\Gamma)$ is defined as the tuple 
    \[
        \text{ob}_{\mathfrak{p}}(u) := (Q_u, (u_Z)_{g(Z) \geq 1}) \in O_{\mathfrak{p}} := (H_1(\Gamma,\bbQ) \otimes H_1(\Gamma,\bbQ))^\vee \oplus \bigoplus_{g(Z) \geq 1} \bbQ,
    \]
    where $g(Z)$ is the genus of $Z$.
    For a section $P \colon \Spec \cO_F \to \mathcal{C}$ we let $Z_P$ be the unique component of the special fibre meeting $P$. Let $\overline{\mathcal{C}} = \sum_{Z} Z \in C_0(\Gamma)$. For $D = \sum_{P \in T} a_P P$, we define
    \[
        \text{ob}_{\mathfrak{p}}(D) := \text{ob}_{\mathfrak{p}}(u) \in O_{\mathfrak{p}} / \text{ob}_{\mathfrak{p}}(\overline{\mathcal{C}}) \bbQ,
    \]
    where $u \in C_0(\Gamma)$ is a solution to $L u + \sum_P a_P Z_P = 0$, which exists since $\sum_P a_P = 0$ and $\Gamma$ is connected. 

    \begin{theorem} \label{thm:integrality_criterion} The class $\alpha(D)$ is integral if and only if $\textnormal{ob}_{\mathfrak{p}}(D) = 0$ for all primes $\mathfrak{p}$ of $K$.
    \end{theorem}
    
    \begin{proof}
        The class $\alpha(D)$ is well defined up to the group generated by $\alpha_c$, where $c \in K^\times$.
        We have that $\partial_\mathfrak{p} (\alpha_c) = v_{\mathfrak{p}}(c) Z_0$, where $Z_0 = \widetilde{\Delta \cC_{\overline{k}}} - s^{-1}(\{P_0\} \times \cC_{\overline{k}}) - s^{-1}(\cC_{\overline{k}} \times \{P_0\})$ and $P_0 \in T$ is any point of the torsion packet. Let $\varpi$ be a uniformizer of $\cO_F$. Since $\varpi$ vanishes to order $2$ along each $E_e$, we have
        \[
            Z_0 = \sum_Z \bigl(\widetilde{\Delta Z} - \{P_0\} \times Z - Z \times \{P_0\}\bigr) + 2 \sum_e E_e.
        \]
        Note that $Z_0 \in \CH^1(Y) \otimes \bbQ$ is well-defined since $T$ is a torsion packet. Therefore, $\partial_{\mathfrak{p}}(\alpha(D))$ is well-defined up to $\bbQ Z_0$.
        Since the class group of $K$ is finite, $\alpha(D)$ is integral if and only if, for every $\mathfrak{p}$, the image of $\partial_{\mathfrak{p}}(\alpha(D))$ in $H^2(Y_{\overline{k}}, \bbQ_\ell(1))^\vee$ lies in the span of the image of $Z_0$. We show that this holds if and only if $\mathrm{ob}_{\mathfrak{p}}(D) = 0$.
        Restriction and corestriction allow us to replace the local field
        by a finite extension. We may therefore assume that all elements of $T$, components and branches of nodes are defined over $F$.

Choose a positive integer $N$ and a rational function $\varphi$
with $\operatorname{div}_C(\varphi)=ND$. This is possible because
$D$ is supported on a torsion packet. Write
\[
 \operatorname{div}_{\mathcal C}(\varphi)
   =N D-N\sum_Z u_Z Z,
\]
where $D$ also denotes the horizontal extension of $D$ to $\cC$.  
Intersecting this principal divisor with each component gives
\[
 0=\sum_P a_P (Z_P \cdot Z) -\sum_W u_W(W\cdot Z)
   =\sum_P a_P (Z_P \cdot Z) + (L u) \cdot Z.
\]
Thus the vertical orders of $\varphi$ give a
solution $u$ of $Lu+ \sum_P a_P Z_P=0$. 
Since $\Gamma$ is connected, any other solution differs by a multiple
of $\overline{\cC}$.

At a node $e$ joining $Z$ and $W$, choose coordinates $xy=\varpi$. Locally we have
\[
 \varphi=a x^{-Nu_Z}y^{-Nu_W},
\]
for a unit $a$. Let $E_e$ be $\widetilde{\Delta \cC} \cap S_{e,e}$ as above.
On $s^{-1}(\Delta \mathcal{C})$, we have
\[
 \operatorname{ord}_{E_e}(\varphi \circ \pi_1)=-N(u_Z+u_W)
\]
and on the strict transform of the diagonal of $Z$, the function $\varphi \circ \pi_1$ has order $-Nu_Z$. 
For $v \in C_0(\Gamma)$, put
\[
 z_v = -\sum_{e \in Z \cap W} (v_Z + v_W) E_e + \sum_{Z} v_Z \bigl(\{P_0\} \times Z + Z \times \{P_0\} - \widetilde{\Delta Z}\bigr) \in \CH^1(Y) \otimes \bbQ,
\]
so that $z_{\overline{\cC}} = -Z_0$. Modulo $Z_0 \bbQ$ and modulo combinations of differences $\{P\} \times Z - \{P'\} \times Z$ and $Z \times \{P\} - Z \times \{P'\}$ with $P, P' \in T$, we obtain
\[
\partial_{\mathfrak{p}}(\alpha(D)) \equiv z_u.
\]
The fibre differences push forward to zero in $H^2(\cC_{\overline{k}} \times \cC_{\overline{k}}, \bbQ_\ell(1))^\vee$ and they do not meet the exceptional locus of $s$, so they pair trivially with the classes $\tilde\eta(x)$ of Lemma~\ref{lem:eta}.
It remains to describe the image of $\alpha(D)$ in $H^2(Y_{\overline{k}}, \bbQ_\ell(1))^\vee$ under the map \eqref{eqn:scholl_map}. By Lemma~\ref{lem:eta}(2), an element of $H^2(Y_{\overline{k}}, \bbQ_\ell(1))^\vee$ is determined by its values on $s^* H^2(\cC_{\overline{k}} \times \cC_{\overline{k}}, \bbQ_\ell(1))$, on the classes $\tilde\eta(x)$, and on the restrictions of vertical divisors.

By the localisation sequence, $\partial_{\mathfrak{p}}(\alpha(D))$ and $Z_0$ map to zero in $\CH^2(\mathcal{X}) \otimes \bbQ$. For a vertical divisor $\mathcal{V}$ of $\mathcal{X}$ and a $1$-cycle $z$ on $Y$, the degree $\langle z, c_1(\mathcal{O}(\mathcal{V}))\rvert_Y \rangle$ is the degree of the intersection $\mathcal{V} \cdot z \in \CH_0(\mathcal{V})$. This only depends on the image of $z$ in $\CH^2(\mathcal{X}) \otimes \bbQ$. Hence $\partial_{\mathfrak{p}}(\alpha(D))$ and $Z_0$ pair trivially with all restrictions of vertical divisors.

The curves $E_e$ are contracted to points, so their images in $H^2(\cC_{\overline{k}} \times \cC_{\overline{k}}, \bbQ_\ell(1))^\vee$ vanish. The image of $\{P_0\} \times Z + Z \times \{P_0\} - \widetilde{\Delta Z}$ equals minus the $(1,1)$-K\"unneth component of the class of $\Delta Z$. Let $\psi_Z \in H^2(\cC_{\overline{k}} \times \cC_{\overline{k}}, \bbQ_\ell(1))^\vee$ be this component. Then $s_* z_v = -\sum_Z v_Z \psi_Z$. We have $\psi_Z = 0$ if and only if $g(Z) = 0$. Moreover, the $\psi_Z$ with $g(Z) \geq 1$ are linearly independent, since $H^1(\cC_{\overline{k}}, \bbQ_\ell) \to \bigoplus_Z H^1(Z, \bbQ_\ell)$ is surjective. This accounts for the second component of $\mathrm{ob}_{\mathfrak{p}}$.

Let $x \in H_1(\Gamma) \otimes H_1(\Gamma) \otimes \bbQ_\ell$. We have $\langle E_e, \tilde\eta(x) \rangle = x_{e,e}$, as computed above. The curve $\widetilde{\Delta Z} \subset \widetilde{Z \times Z}$ meets $X^{Z,Z}_{e,e'}$ only if $e = e'$, and then transversally in one point. So by the formula in Lemma~\ref{lem:eta}(1), $\langle \widetilde{\Delta Z}, \tilde\eta(x) \rangle = \sum_{e \in Z} x_{e,e}$. Hence,
\[
 \langle z_v, \tilde\eta(x) \rangle = -\sum_e (v_Z + v_W)\, x_{e,e} - \sum_Z v_Z \sum_{e \in Z} x_{e,e} = -2\, Q_v(x),
\]
where $Q_v$ is extended linearly to $H_1(\Gamma) \otimes H_1(\Gamma) \otimes \bbQ_\ell$.

These computations imply that the image of $\partial_{\mathfrak{p}}(\alpha(D))$ lies in the span of the image of $Z_0$ if and only if there is $a \in \bbQ$ with $u_Z = a$ for all $Z$ with $g(Z) \geq 1$ and $Q_u = a\, Q_{\overline{\cC}}$. That is, if and only if $\mathrm{ob}_{\mathfrak{p}}(u) \in \bbQ\, \mathrm{ob}_{\mathfrak{p}}(\overline{\cC})$, i.e.\ $\mathrm{ob}_{\mathfrak{p}}(D) = 0$.
\end{proof}

\begin{corollary}
    Assume that for all $\mathfrak{p}$ and all $P,Q$ in the support of $D$, we have $Z_P = Z_Q$. Then $\alpha(D)$ is integral.
\end{corollary}

\begin{proof}
    Since $\deg(D) = 0$, we have $\sum_P a_P Z_P = 0$ and we may take $u = 0$.
\end{proof}

\begin{corollary} \label{cor:integral_from_irreducible}
    If there exists a regular model of $C$ whose closed fibres are irreducible, then $\alpha(D)$ is integral.
\end{corollary}

\begin{example}[\href{https://www.lmfdb.org/Genus2Curve/Q/249/a/249/1}{249.a.249.1}]
Consider the conductor-$249$ curve
\[
 C \colon y^2+(x^3+1)y=-x^5+x^3+x^2+3x+2.
\]
The model $z^2 = x^6 + 2x^3 + 4x^2 + 4x + 1$ obtained by completing the square is regular over $\bbZ_p$ for both bad primes $p=3,83$. Its reduction is an irreducible nodal curve in each case. Since the Jacobian of $C$ has Mordell--Weil group $\bbZ/14\bbZ$, any pair of rational points $P,Q \in C(\bbQ)$ yields an integral class 
$\alpha(P - Q)$ by Corollary \ref{cor:integral_from_irreducible}. For example, we can take
$\alpha_1 = \alpha( (-1,0) - \infty_1) $ or $\alpha_2 = \alpha( (0,1) - \infty_1)$.
\end{example}

\begin{example}[\href{https://www.lmfdb.org/Genus2Curve/Q/249/a/6723/1}{249.a.6723.1}]
Consider the conductor-$249$ curve
\[
 C \colon y^2+(x^3+1)y=-x^5+x^3+x^2+3x+2
\]
with points at infinity $\infty_0$, $\infty_{-1}$ with $y/x^3\to 0, -1$, respectively. Put
\[
 P_-=(0,-2),\qquad P_+=(0,1),\qquad Q=(3,-14).
\]
We consider
\[
 D=4P_-+4P_+-6Q-\infty_0-\infty_{-1},
\]
which is supported on a torsion packet since the Mordell--Weil group of the Jacobian of $C$ is $\bbZ/28\bbZ$. Completing the square, with $z=2y+x^3+1$, gives
\[
 z^2=f(x):=x^6-4x^5+6x^3+4x^2+12x+9.
\]
Modulo $3$,
\[
 \overline f = x^2(x^4-x^3+1).
\]
The quartic is squarefree, since its derivative is $x^3$.
Thus the special fibre is irreducible with one split ordinary node
at $(x,z)=(0,0)$ and its normalization has genus $1$.
The two points at infinity are smooth.

To compute the strict semistable model, note that $f(3) = 0$ and write $f=(x-3)g$. Direct calculation gives
\[
 g(3)=36 \in 3^2\Z_3,\quad g'(3)=193\in\mathbb Z_3^\times.
\]
Hensel's lemma gives a root $r_3 \in \Z_3$ of $g$ with
$v_3(r_3-3)=2$, and we can write
\[
 f=(x-3)(x-r_3)h(x) \in \Z_3[x].
\]
In the completed local ring at the node, $h$ has a square root,
because $h(0)\equiv1\pmod3$. Changing variables to
\[
 w=\tfrac{z}{\sqrt{h(x)}},\qquad
 t=x-\tfrac{3+r_3}{2},\qquad
 u=t-w,\quad v=t+w,
\]
we obtain the equation:
\[
 uv=\left(\tfrac{3-r_3}{2}\right)^2.
\]
The right side has valuation $4$, so, after multiplying one
coordinate by a unit, the local equation is $uv=3^4$.
Its minimal resolution inserts three rational curves between
the two branches of the elliptic component. Hence the regular
strictly semistable fibre has the following dual graph.

\begin{center}
\begin{tikzpicture}[
  vertex/.style={circle,draw,inner sep=2pt},
  scale=1.1
]
 \node[vertex,label=above:{$v_0\ (g=1)$}] (v0) at (0,2) {};
 \node[vertex,label=above:{$v_1\ (g=0)$}] (v1) at (3,2) {};
 \node[vertex,label=below:{$v_2\ (g=0)$}] (v2) at (3,0) {};
 \node[vertex,label=below:{$v_3\ (g=0)$}] (v3) at (0,0) {};
 \draw (v0)--node[above]{}(v1)
           --node[right]{}(v2)
           --node[below]{}(v3)
           --node[left]{}(v0);
\end{tikzpicture}
\end{center}

On the resolution of $uv=3^4$, a section with
$(v_3(u),v_3(v))=(j,4-j)$ meets $v_j$.
At $P_\pm$ these valuations are $(1,3)$ and $(3,1)$:
indeed $v_3(t)=1$, $u+v=2t$, and $v_3(uv)=4$.
At $Q$, we have $w=0$, hence $u = v$, giving valuations $(2,2)$.
Consequently,
\[
 \{\!P_-,P_+\!\}\longmapsto\{v_1,v_3\},\qquad
 R\longmapsto v_2,\qquad
 \infty_0,\infty_{-1}\longmapsto v_0
\]
and we have
\[
 \sum_P a_P Z_P = -2v_0 + 4v_1 - 6v_2 + 4 v_3.
\]
For this square, $(Lu)_i=2u_i-u_{i-1}-u_{i+1}$,
with indices modulo $4$. Thus the Poisson equation
\[
 Lu= \sum_P a_P Z_P
\]
with $u_0 = 0$ has the solution $u=(0,1,-2,1)$. Let $\gamma$ traverse the square once. Then
\[
 Q_u(\gamma,\gamma)
 =\sum_{i=0}^3(u_i+u_{i+1})
 =2(1-2+1)=0.
\]
The elliptic component contributes $u_0=0$.
Hence $\text{ob}(u) = 0$ at $p = 3$.

The only other bad prime is $83$.
There the fibre is irreducible with its unique node at $x=48$.
Hence $\sum_P a_P Z_P = 0$ and $\text{ob}(u) = 0$ as well.
It follows that $\alpha(D)$ is integral from Theorem~\ref{thm:integrality_criterion}.
\end{example}

\begin{para}\label{para:Collino}
We finish by describing how our motivic cohomology classes are related to classes on
the Jacobian of a curve $C/K$ of genus 2. Let $P, Q \in C(K)$ such that 
$N P - N Q = \operatorname{div}(\varphi)$ for some rational function $\varphi$ on $C$. 
The choice of points $P, Q$ defines the Abel map\footnote{Note that this map factors through the {\em symmetric square} $S^2(C)$ of $C$. However, we once again point out the disparity between the categorical symmetric square and $\wedge^2$ on cohomological realizations: our motive $\wedge^2 h^1(C)$ does appear as a summand of $S^2(C)$.}
\begin{align*}
    \mathrm{Ab} \colon C^2 & \to A := \Jac(C) \\
    (R,S) & \mapsto [R + S - P - Q]
\end{align*}
Since the map is proper, it defines a pushforward map on motivic cohomology
$$\mathrm{Ab}_\ast \colon H^3_{\mathcal M}(C^2, \Q(2)) \to H^3_{\mathcal M}(A, \Q(2))$$
and we have a class $\mathrm{Ab}_\ast (\alpha_{\varphi}) \in H^3_{\mathcal M}(A, \Q(2))$. More explicitly, let
\begin{align*}
    C_1 & := \mathrm{Ab}(\Delta C) = \{[2R - P - Q] \ | \ R \in C\}, \\ 
    C_2 & := \mathrm{Ab}(\{P\} \times C) = \{ [S - Q] \ | \ S \in C\}, \\
    C_3 & := \mathrm{Ab}(C \times \{Q\}) = \{ [R - P] \ |\ R \in C\}.
\end{align*}
The function field of $C_i$ is isomorphic to the function field of $C$ and hence the function $\varphi$ defines a function $\varphi_i$ on $C_i$ and
$$\mathrm{Ab}_\ast(\alpha_{\varphi}) = (C_1, \varphi_1) - (C_2, \varphi_2) - (C_3, \varphi_3)$$
via ~\eqref{eqn:CH^2(X,1)_explicit}. When $N = 2$, summands of these classes were considered by Collino~\cite{Collino}. Indeed, we have
$$\div(\varphi_{i}) = \begin{cases} 
2[P - Q] - 2[0]  & \text{if }i = 2, \\
2[0] - 2[Q - P]  & \text{if }i = 3.
\end{cases}$$
Since $[P - Q] = [Q - P]$ as $N = 2$, we see that
$$\alpha_{P, Q}^{\mathrm{Col}} := (C_2, \varphi_2) + (C_3, \varphi) \in H^3_{\mathcal M}(A, \Q(2))$$
is already a well-defined motivic cohomology class.
In fact, we claim that
\begin{equation}\label{eqn:alpha_vs_Collino}
    \mathrm{Ab}_\ast(\alpha_{\varphi}) = \alpha_{P,Q}^{\mathrm{Col}}.
\end{equation}
To check this, we recall from~\eqref{eqn:CH^2(X,1)_explicit} that the relations in this description of motivic cohomology are given by the image of $K_2(K(A))$.
Since the map $S^2(C) \to A$ induced by $\mathrm{Ab}$ is birational, there are rational functions $f_1, f_2$ on $A$ satisfying
\begin{align*}
    f_1([R + S - P - Q]) & = \varphi(R) \cdot \varphi(S) \\
    f_2([R + S - P - Q]) & = (\varphi(R) - \varphi(S))^2
\end{align*}
on a dense open subset of $A$. Morevoer, $f_1,f_2$ are non-zero outside 
\[
\bigcup_i C_i \cup \{[R + \tau(R) - P - Q]\} = \bigcup_{i} C_i \cup \{[Q - P]\} = \bigcup_{i} C_i,
\]
where $\tau \colon C \to C$ is the unique involution such that $\varphi(R) = \varphi(S)$ if and only if $S \in \{R,\tau(R)\}$ and we used that $\div(\varphi - \varphi(R)) = R + \tau(R) - 2Q$.
Moreover, we have the valuations
$$
\begin{array}{c|c|c|c}
     Z & v_Z(f_1) & v_Z(f_2) & T_Z\{f_1, f_2\} \\ \hline
     C_1 & 0 & 1 & \varphi_1^{-2} \\ \hline
     C_2 & 2 & 0 & \varphi_2^4 \\ \hline
     C_3 & -2 & -4 & \varphi_3^4
\end{array}
$$
and hence
$$\partial \{f_1, f_2\} = -2(C_1, \varphi_1) + 4(C_2, \varphi_2) + 4(C_3, \varphi_3) - 2 \alpha_{\varphi} + 2 \alpha_{P,Q}^{\mathrm{Col}}.$$
Altogether, this shows that
$$\mathrm{Ab}_\ast(\alpha_{\varphi}) = \alpha_{P,Q}^{\mathrm{Col}}$$
as claimed in~\eqref{eqn:alpha_vs_Collino}. For other generalizations of Collino's construction to any $N$, see~\cite{NaranjoPirolaZucconi2004, SarkarSreekantan2020}.
\end{para}

\section{Regulators}\label{sec:regulator_computation}

\para Let $T \subset C(\overline{K})$ be a torsion packet and $D \in \bbQ \langle T \rangle_0^{G_K}$.  Let $\Omega$ be a 
    $(1,1)$-form on $C \times C$ such that $\int_Z \Omega = 0$ for any divisor $Z \subset C \times C$, i.e. the cohomology class of $\Omega$ lies in the complement of the Neron-Severi group. If $\Omega = \sum_{ij} b_{ij} \delta_{ij}$, then this is equivalent to $\sum_{ij} b_{ij} a_{ij} = 0$, where $a_{ij}$ is defined in \eqref{eqn:aij}. It follows from the formula in \S\ref{para:regulators_CH^2(X,1)} that if $\alpha \in H^3_{\mathcal{M}}(C^2, \bbQ(2))_{\text{dec}}$ is decomposable, then $\langle \reg \alpha , \Omega \rangle_{\PD} = 0$. Hence, while $\alpha(D)$ is only defined up to decomposable classes $\alpha_c$, for any $D \in \bbQ \langle T \rangle_0$, the regulator pairing
    $\langle \alpha(D), \Omega \rangle_{\PD}$ is well-defined.

\para
Our next aim is to give an explicit formula for the regulator of $\alpha(D)$ for $D \in \bbQ\langle T \rangle_0^{G_K}$. Assume that there is a point $Q \in T \cap C(K)$.
Choose an equation
$$C: y^2 = f(x)$$
for a polynomial $f(x)$ of degree $5$ or $6$, such that $x(Q) = \infty$.
For any $P \in T$, there exists an integer $N$ such that $NP - NQ = \div(\varphi)$ is a principal divisor. We write $\iota$ for the hyperelliptic involution, given by $(x, y) \mapsto (x, -y)$ in this model.

There is no general explicit formula for the function $\varphi$. Perhaps a first proxy for $\varphi$ is the function $x - x(P)$, but a computation of its divisor yields
$$\div(x - x(P)) = P + \iota(P) - Q - \iota(Q).$$
This immediately shows that there exists a constant $c \in K^\times$ such that
\begin{align}\label{eqn:varphi_and_x-x(P)}
    c \cdot (x - x(P))^N = \varphi(x,y) \cdot \varphi(x,-y).
\end{align}
Note that $c$ is uniquely determined by $\varphi$ and changing $\varphi$ to $c' \cdot \varphi$ changes $c$ to $c \cdot (c')^2$. 

\begin{definition}\label{def:Greens_function}
    For $D = \sum_P a_P P \in \bbQ\langle T \rangle_0$, we define the associated {\em Green's function} as $G_D(x) := \sum_{P \neq Q} a_P \log |x - x(P)|$.
\end{definition}

\begin{prop}\label{prop:regulator_alpha_P}
    Let $D = \sum_{P \in T} a_P P \in \bbQ \langle T \rangle_0^{G_K}$ and $\Omega = \sum b_{ij} \delta_{ij}$ with $\sum_{ij} b_{ij} a_{ij} = 0$. We have 
    $$\langle \reg\, \alpha(D), \Omega \rangle_{\PD} = \frac{1}{2 \pi i} \sum_{ij} \int_{\C} \frac{G_D(x)}{|f(x)|} b_{ij} d_{ij}(x) dx d\overline{x},$$
    where $G_D(x) = \sum_{P \neq Q} a_P \log |x - x(P)|$ and $a_{ij},d_{ij}$ are given by \eqref{eqn:aij} and \eqref{eqn:dij}.
\end{prop}
\begin{proof}
    First, note that we have
    $D = \sum_{P \neq Q} a_P (P - Q)$. Thus, by linearity it suffices to prove the claim
    for $D = P - Q$.
    We use the explicit description of $\alpha(P -Q) = \alpha_{\varphi_P}$ in~\eqref{eqn:alpha_{P,Q}} and the formula for the regulator from \S\ref{para:regulators_CH^2(X,1)}. We see that the contributions from the two terms involving horizontal and vertical divisors in $C^2$ vanish, and the regulator formula reads:
    \begin{align*}
        2\pi i \langle \reg \alpha(D), \Omega \rangle_{\PD} & = \frac{1}{N} \int_{C(\C)} \log|\varphi_P(x,y)| \cdot \Delta^\ast \Omega 
    \end{align*}
    Using equation~\eqref{eqn:varphi_and_x-x(P)}, we see that
    $$\log|\varphi_P(x, y)| + \log|\varphi_P(x, -y)| = N \log|x - x(P)| + \log|c|.$$
    Thus, by summing over the fibres $\{(x,y), (x,-y)\}$ of the map $x \colon C(\bbC) \to~\bbC$ we find
    \begin{align*}
        2\pi i  \langle \reg \alpha(D), \Omega \rangle_{\PD} & = \int_{\C} \log|x - x(P)| \cdot \Delta^\ast \Omega + \frac{1}{N} \int_{\C} \log |c| \Delta^* \Omega 
        \\
        & = \sum_{ij} \int_{\C} \log|x - x(P)| \cdot b_{ij} d_{ij}(x) \frac{dx}{y} \frac{d\overline{x}}{\overline{y}} & \text{\eqref{eqn:dij}} \\
        & = \sum_{ij} \int_{\C} \frac{\log|x - x(P)|}{|f(x)|} \cdot b_{ij}d_{ij}(x) dx d\overline{x},
    \end{align*}
    where in the final equality we have used $y \overline{y} = |y|^2 = |y^2| = |f(x)|$.
\end{proof}

This computation of the regulator, together with the prediction of Beilinson's conjecture explicated in Conjecture~\ref{conj:Beilinson_explicit}, gives the following explicit expectation.
 
\begin{theorem}\label{thm:3x3_matrix}
    Let $C$ be a genus 2 curve over $\Q$ whose Jacobian has Picard number $\varrho_{\bbQ} = 1$, with hyperelliptic equation $y^2 = f(x)$. Suppose there is a torsion packet $T \subset C(\overline{\bbQ})$ and $D_1, D_2 \in \bbQ \langle T \rangle_0^{G_{\bbQ}}$ such that $\alpha(D_1)$ and $\alpha(D_2)$ are integral. Then Beilinson's conjecture predicts that if the determinant of the matrix $R(D_1,D_2)$, defined as
    $$ \begin{pmatrix}
        \int\limits_{\C} \frac{G_{D_1}(z)}{|f(z)|} dx dy &  \int\limits_{\C} \frac{G_{D_2}(z)}{|f(z)|} dx dy & \int\limits_{\C} \frac{1}{|f(z)|} dx dy \\
        \int\limits_{\C} \frac{G_{D_1}(z)}{|f(z)|} 2\Re(z) dx dy &  \int\limits_{\C} \frac{G_{D_2}(z)}{|f(z)|} 2\Re(z) dx dy &  \int\limits_{\C} \frac{1}{|f(z)|} 2\Re(z) dx dy   \\
        \int\limits_{\C} \frac{G_{D_1}(z)}{|f(z)|} |z|^2 dx dy &  \int\limits_{\C} \frac{G_{D_2}(z)}{|f(z)|} |z|^2 dx dy & \int\limits_{\C} \frac{1}{|f(z)|} |z|^2 dx dy 
    \end{pmatrix}, $$
    where $G_{D_i}(z)$ are the Green's functions from Definition~\ref{def:Greens_function}, is non-zero, then it is a rational multiple of
    $$ \pi \cdot c^+(C) \cdot c^-(C) \cdot L^{''}(M_{\std}(C), 1),$$
\end{theorem}
\begin{proof}
    Note that $a_{11} > 0$, hence we can define $\Omega_0 = \delta_{11}$, $\Omega_1 = \delta_{12} - \frac{a_{12}}{a_{11}}\delta_{11}$ and $\Omega_2 = \delta_{22} - \frac{a_{22}}{a_{11}} \delta_{11}$.
    Then $\Omega_0, \Omega_1, \Omega_2$ is a basis of $H^{1,1}(\wedge^2 h^1(C))^{F_\infty = -1}$ such that $\Omega_1, \Omega_2$ are in the complement of the Neron-Severi group and such that the change of basis matrix $M$ to $\delta_{11}, \delta_{12}, \delta_{22}$ has determinant $1$. Let $\widetilde{\alpha}_1, \widetilde{\alpha}_2$ be integral motivic classes representing 
    $\alpha(D_1), \alpha(D_2)$.
    The determinant in Conjecture \ref{conj:Beilinson_explicit} is
    \begin{align*} 
    & \det \begin{pmatrix}
        \langle \reg \widetilde{\alpha}_1, \delta_{11} \rangle_{\PD} & \langle \reg \widetilde{\alpha}_2, \delta_{11} \rangle_{\PD}  & \frac{1}{2 \pi i} \int_{\Delta C} \delta_{11}  \\
        \langle \reg \widetilde{\alpha}_1, \delta_{12} \rangle_{\PD}  &  \langle \reg \widetilde{\alpha}_2, \delta_{12} \rangle_{\PD}  &  \frac{1}{2 \pi i} \int_{\Delta C} \delta_{12} \\
        \langle \reg \widetilde{\alpha}_1, \delta_{22} \rangle_{\PD}  &  \langle \reg \widetilde{\alpha}_2, \delta_{22} \rangle_{\PD} & \frac{1}{2 \pi i} \int_{\Delta C} \delta_{22}
    \end{pmatrix} \\
    = & \det \begin{pmatrix}
        \langle \reg \widetilde{\alpha}_1, \Omega_0 \rangle_{\PD} & \langle \reg \widetilde{\alpha}_2, \Omega_0 \rangle_{\PD}  & \frac{1}{2 \pi i} \int_{\Delta C} \Omega_0  \\
        \langle \reg \alpha(D_1), \Omega_1 \rangle_{\PD}  &  \langle \reg \alpha(D_2), \Omega_1 \rangle_{\PD}  &  0 \\
        \langle \reg \alpha(D_1), \Omega_2 \rangle_{\PD}  &  \langle \reg \alpha(D_2), \Omega_2 \rangle_{\PD} & 0
    \end{pmatrix} \\
    = & \det \begin{pmatrix}
        \frac{1}{2 \pi i} \int_{\C} \frac{G_{D_1}(x)}{|f(x)|} d_{11}(x) dx d\overline{x} & \frac{1}{2 \pi i} \int_{\C} \frac{G_{D_2}(x)}{|f(x)|} d_{11}(x) dx d\overline{x}  & a_{11} \\
        \langle \reg \alpha(D_1), \Omega_1 \rangle_{\PD}  &  \langle \reg \alpha(D_2), \Omega_1 \rangle_{\PD}  &  0 \\
        \langle \reg \alpha(D_1), \Omega_2 \rangle_{\PD}  &  \langle \reg \alpha(D_2), \Omega_2 \rangle_{\PD} & 0
    \end{pmatrix}.
    \end{align*}
    The claimed prediction follows from substituting Proposition \ref{prop:regulator_alpha_P} and elementary row operations.
\end{proof}

\begin{remark}
    It is pleasant that our final form of Beilinson's conjecture is not sensitive 
    to the specific representatives of $\alpha(D_1)$ and $\alpha(D_2)$.
    This is explained by the fact that $H^{1,1}(M_{\std}(C))^{F_\infty = -1}$ is spanned by $\Omega_1, \Omega_2$, where it makes sense to pair with $\alpha(D_1)$ and $\alpha(D_2)$. 
\end{remark}

\begin{remark}\label{rmk:rank_1_cases}
    There is also a variant of this result when $\varrho_{\bbQ} > 1$. As discussed in \S\ref{para:simple_or_not}, we expect $3 - \varrho_{\bbQ}$ motivic classes and $\varrho_\bbQ$ Tate classes. Therefore, the second column of the matrix should be replaced by the evaluation of the extra Tate class at $\delta_{ij}$ when $\varrho_{\bbQ} = 2$.
\end{remark}

\subsection{Regulator via cut system}

Let $C/\bbR$ be a smooth projective curve and $\varphi\colon C_\bbC \to\bbP^1_\bbC$ a non-constant function.
Given holomorphic one-forms $\omega_1,\omega_2$ on $C$, put
\[
 \Omega=\pi_1^*\omega_1\wedge\pi_2^*\overline{\omega_2}
              -\pi_1^*\overline{\omega_1}\wedge\pi_2^*\omega_2.
\]
We explain how to express the plane integral
\[
 \int_C\log|\varphi|
       (\omega_1\wedge\overline{\omega_2}-\overline{\omega_1}\wedge\omega_2)
\]
as a bilinear combination of line integrals. 
This is motivated by the fact that the na\"ive evaluation of this integral using plane quadrature did not turn out to be suitable for arbitrary precision computations. 
One-dimensional integrals are numerically much better behaved and lead to the high precision numerical computations below. In integrals over
$C$, we write $\Omega$ also for its restriction to the diagonal.

\para Let $V\subset\bbP^1(\bbC)$ be the set of critical values of $\varphi$, and let $\Gamma \subset \bbP^1$ be a piecewise smooth tree containing $V \cup \{0, \infty\}$. 
Choose a branch of $\log$ on the simply connected domain $\bbP^1\setminus\Gamma$ and put
$T=\varphi^{-1}(\Gamma)$. 
Since $\overline{\Omega}=-\Omega$ on the diagonal, $\Omega$ is $i$ times a real $2$-form there, and hence
\[
 \int_C\log|\varphi|\,\Omega
 = i\,\Im \int_{C\setminus T} \log \varphi\,\Omega.
\]
There is a disjoint union $C\setminus T=\bigsqcup_{n=1}^N S_n$,
where $N = \deg \varphi$ and $\varphi$ maps each sheet $S_n$ biholomorphically onto
$\bbP^1\setminus\Gamma$. 
Since $S_n$ is simply connected and $\log\varphi$ is holomorphic on it, the forms $\log\varphi\,\omega_1$ and $\log\varphi\,\omega_2$ have primitives $G_n^{(1)},G_n^{(2)}\colon S_n\to\bbC$, well-defined up to constants. 
Let $\partial S_n = \overline{S_n} \setminus S_n$, where $\overline{S_n}$ is the closure of the sheet $S_n$ in $C$. Since $\log \varphi \omega_k$ is integrable, the functions $G_n^{(k)}$ extend continuously to $\overline{S_n}$.
Since
\[
 d\bigl(G_n^{(1)}\,\overline{\omega_2}+G_n^{(2)}\,\overline{\omega_1}\bigr)
 =\log\varphi\,(\omega_1\wedge\overline{\omega_2}+\omega_2\wedge\overline{\omega_1})
 =\log\varphi\,(\omega_1\wedge\overline{\omega_2}-\overline{\omega_1}\wedge\omega_2),
\]
Stokes' theorem gives 
\[
 \int_{C\setminus T} \log \varphi\,\Omega 
 = \sum_{n=1}^N
       \int_{\partial S_n}\bigl(G_n^{(1)}\,\overline{\omega_2}+G_n^{(2)}\,\overline{\omega_1}\bigr).
\]

\para Write $\Gamma = \bigcup_{j = 1}^{s} \gamma_j$, where each $\gamma_j \cong [0,1]$ is an edge whose interior is disjoint from $V \cup \{0, \infty\}$. 
We orient every edge away from $0$, i.e.\ so that the simple path in $\Gamma$ from $0$ to the terminal point of $\gamma_j$ runs through $\gamma_j$. We say that the left side of $\gamma_j$ is positive.
Let $B \subset \{1, \dots, s\}$ be the unique subset such that $\bigcup_{j \in B} \gamma_j$ is a simple path from $0$ to $\infty$. 

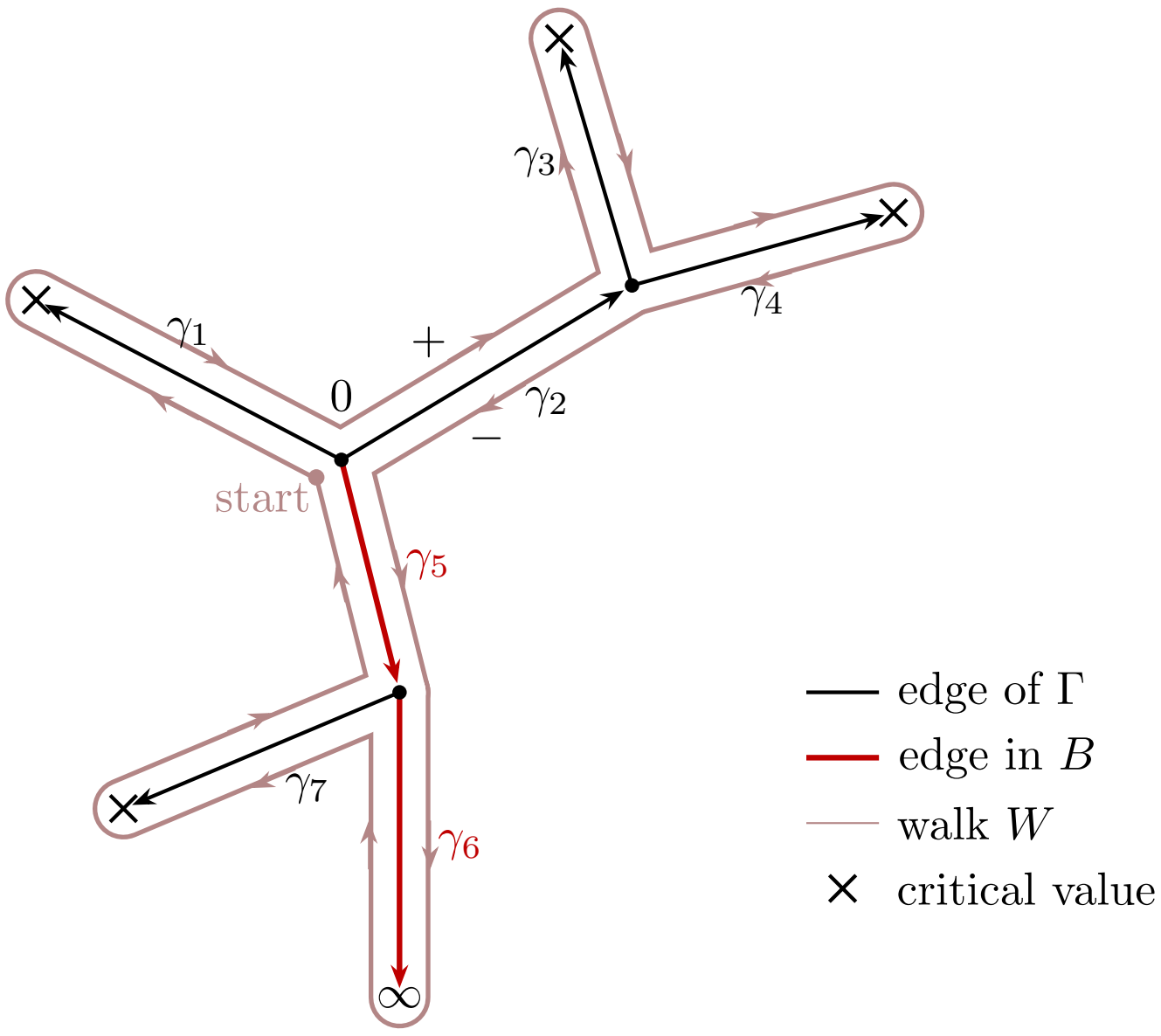
\begin{figure}[ht]
\centering
\begin{tikzpicture}[scale=1.1,
  every node/.style={font=\small},
  vtx/.style={circle, fill, inner sep=1.1pt},
  edge/.style={thick, -{Stealth[length=5pt]}, shorten >=2pt},
  bedge/.style={edge, very thick, red!75!black},
  walk/.style={pink!70!black},
  ]
  % vertices
  \coordinate (O) at (0,0);
  \coordinate (A) at (-2.1,1.1);
  \coordinate (C) at (2.0,1.2);
  \coordinate (D) at (1.5,2.9);
  \coordinate (E) at (3.8,1.7);
  \coordinate (F) at (0.4,-1.6);
  \coordinate (G) at (-1.5,-2.4);
  \coordinate (Inf) at (0.4,-3.7);
  % the walk W: outline of the tree at distance about 4pt
  \foreach \p/\q in {O/A,O/C,C/D,C/E,O/F,F/G,F/Inf}
    \draw[walk, line width=13.3pt, line cap=round, line join=round] (\p) -- (\q);
  \foreach \p/\q in {O/A,O/C,C/D,C/E,O/F,F/G,F/Inf}
    \draw[white, line width=11.3pt, line cap=round, line join=round] (\p) -- (\q);
  % direction of the walk: forwards on the left (+) side, backwards on the right (-) side
  \foreach \p/\q in {O/A,O/C,C/D,C/E,O/F,F/G,F/Inf} {
    \draw[walk, -{Stealth[length=5pt]}]
      ($(\p)!0.42!(\q)!6pt!90:(\q)$) -- ($(\p)!0.58!(\q)!6pt!90:(\q)$);
    \draw[walk, -{Stealth[length=5pt]}]
      ($(\p)!0.58!(\q)!6pt!-90:(\q)$) -- ($(\p)!0.42!(\q)!6pt!-90:(\q)$);
  }
  % starting point of W in the chosen sector at 0
  \fill[walk] ($(O)+(215:6pt)$) circle (1.6pt);
  \node[walk, anchor=north east, inner sep=1pt] at ($(O)+(215:6pt)$) {start};
  % the tree, edges oriented away from 0 and numbered in walk order
  \draw[edge]  (O) -- node[pos=0.5, above=3pt] {$\gamma_1$} (A);
  \draw[edge]  (O) -- node[pos=0.55, below right=1pt] {$\gamma_2$} (C);
  \draw[edge]  (C) -- node[pos=0.5, left=4pt] {$\gamma_3$} (D);
  \draw[edge]  (C) -- node[pos=0.5, below=4pt] {$\gamma_4$} (E);
  \draw[bedge] (O) -- node[pos=0.45, right=4pt] {$\gamma_5$} (F);
  \draw[bedge] (F) -- node[pos=0.5, right=4pt] {$\gamma_6$} (Inf);
  \draw[edge]  (F) -- node[pos=0.5, below right=1pt] {$\gamma_7$} (G);
  % sides of gamma
  \node at ($(O)!0.4!(C)!11pt!90:(C)$) {$+$};
  \node at ($(O)!0.4!(C)!11pt!-90:(C)$) {$-$};
  % vertices
  \node[vtx, label={[label distance=5pt]above:$0$}] at (O) {};
  \node[vtx] at (C) {};
  \node[vtx] at (F) {};
  \foreach \v in {A,D,E,G}
    \draw[thick] ($(\v)+(-2.6pt,-2.6pt)$) -- ($(\v)+(2.6pt,2.6pt)$)
                 ($(\v)+(-2.6pt,2.6pt)$) -- ($(\v)+(2.6pt,-2.6pt)$);
  \node at (Inf) {$\infty$};
  % legend
  \begin{scope}[shift={(3.2,-1.6)}]
    \draw[thick] (0,0) -- (0.5,0) node[right] {edge of $\Gamma$};
    \draw[very thick, red!75!black] (0,-0.45) -- (0.5,-0.45) node[right, black] {edge in $B$};
    \draw[walk] (0,-0.9) -- (0.5,-0.9) node[right, black] {walk $W$};
    \draw[thick] (0.25,-1.35) ++(-2.6pt,-2.6pt) -- ++(5.2pt,5.2pt) ++(-5.2pt,0) -- ++(5.2pt,-5.2pt);
    \node[right] at (0.5,-1.35) {critical value};
  \end{scope}
\end{tikzpicture}
\caption{A tree $\Gamma$ with edges oriented away from $0$ with the encircling walk $W$. The edges in $B$ form the path from $0$ to $\infty$ across which $\log$ jumps by $2\pi i$.}
\label{fig:tree}
\end{figure}

Encircling $\Gamma$ in clock-wise direction defines a closed walk $W$ (see Figure~\ref{fig:tree}), which we start and end at a vertex of $\Gamma$. 
The walk $W$ runs along every edge $\gamma_j$ exactly twice: first along its positive side in the direction of $\gamma_j$, and later along its negative side in the opposite direction. 
We record $W$ as a word $w_1w_2\cdots w_{2s}$, where $w_r=(j_r,\varepsilon_r)$ with $\varepsilon_r\in\{+,-\}$ means that the $r$-th step of $W$ runs along the $\varepsilon_r$ side of $\gamma_{j_r}$. 
Each pair $(j,\pm)$ occurs exactly once in this word, and we denote its position by $r^\pm(j)$.

Via $\varphi|_{S_n}$, the walk $W$ lifts to a closed walk $W_n$ along $\partial S_n$ which starts and ends at a point $P_n$. 
We normalise $G_n^{(1)},G_n^{(2)}$ so that their limits at $P_n$ are zero.
Write
\[
 \partial S_n=\sum_{j=1}^s(e_{n,j}^+-e_{n,j}^-),
\]
where $e_{n,j}^+$ (resp.\ $e_{n,j}^-$) is the lift of $\gamma_j$ to $\partial S_n$ along the positive (resp.\ negative) side of $\gamma_j$, oriented like $\gamma_j$.
Let
$\tau_j$ be the sheet permutation specified by
$e_{n,j}^-=e_{\tau_j(n),j}^+$. 
On $e_{n,j}^\pm$, let $\log^\pm (\varphi)$ denote the limit, approaching from sheet $S_n$, of $\log \varphi$.
Define
\[
 I_{n,j}^{(k)}=\int_{e_{n,j}^+}\omega_k,
 \qquad L_{n,j}^{(k)}=\int_{e_{n,j}^+}\log^+(\varphi)\,\omega_k.
\]
With these conventions, we have 
\[
\log^-(\varphi) = 
    \log^+(\varphi) + 2 \pi i \delta_{j,B}
\]
on the edge $e_{n,j}^- = e_{\tau_j(n),j}^+$, where $\delta_{j,B} = 1$ if $\gamma_j \in B$ and $0$ otherwise. Thus,
\[
 \int_{e_{n,j}^-}\omega_k=I_{\tau_j(n),j}^{(k)},\qquad
 \int_{e_{n,j}^-}\log^-(\varphi)\,\omega_k
 =L_{\tau_j(n),j}^{(k)}+2\pi i \delta_{j,B} I_{\tau_j(n),j}^{(k)}.
\]
Hence, the integral of $\log (\varphi) \omega_k$ along the $r$th step of the walk $W_n$ is given by
\[
 \lambda_{n,r}^{(k)}=\begin{cases}
   L_{n,j_r}^{(k)} & \varepsilon_r=+,\\
   -L_{\tau_{j_r}(n),j_r}^{(k)}-2\pi i\delta_{j_r,B}\,I_{\tau_{j_r}(n),j_r}^{(k)} & \varepsilon_r=-.
 \end{cases}
\]
We define
\[
 A_{n,j}^{(k)}=\sum_{r<r^+(j)}\lambda_{n,r}^{(k)},\qquad
 B_{n,j}^{(k)}=\sum_{r\le r^-(j)}\lambda_{n,r}^{(k)}.
\]

\begin{lemma} \label{lem:bilinear_formula}
The plane integral can be expressed as the following bilinear combination of line integrals:
\begin{align*}
\int_C\log|\varphi|\,\Omega
&= i \Im\sum_{n=1}^N\sum_{j=1}^{s}
       \bigl(A_{n,j}^{(1)}\overline{I_{n,j}^{(2)}}
             +A_{n,j}^{(2)}\overline{I_{n,j}^{(1)}}\bigr)\\
&\quad- i \Im\sum_{n=1}^N\sum_{j=1}^{s}
       \bigl(B_{n,j}^{(1)}\overline{I_{\tau_j(n),j}^{(2)}}
             +B_{n,j}^{(2)}\overline{I_{\tau_j(n),j}^{(1)}}\bigr)\\
&\quad- 2 \pi i \sum_{n=1}^N\sum_{\gamma_j\in B}
       \Re\bigl(I_{n,j}^{(1)}\overline{I_{n,j}^{(2)}}\bigr).
\end{align*}
\end{lemma}

\begin{proof}
By construction, $G_n^{(k)}$ has initial value $A_{n,j}^{(k)}$ on $e_{n,j}^+$ and $B_{n,j}^{(k)}$ on $e_{n,j}^-$.
Let $F_{n,j}^{(k)}$ be the primitive of $\omega_k$ along $e_{n,j}^-$ that vanishes at the initial point of $e_{n,j}^-$. Along $e_{n,j}^- = e_{\tau_j(n), j}^+$, we have
\[
 G_{\tau_j(n)}^{(k)}-G_n^{(k)} = A_{\tau_j(n),j}^{(k)}-B_{n,j}^{(k)}-2\pi i\delta_{j,B}F^{(k)}_{n,j}.
\]
Thus, we have
\begin{align*}
 &  \int_{e_{\tau_j(n), j}^+} \bigl(G_{\tau_j(n)}^{(1)}\,\overline{\omega_2}+G_{\tau_j(n)}^{(2)}\,\overline{\omega_1}\bigr) - \int_{e_{n,j}^-}\bigl(G_n^{(1)}\,\overline{\omega_2}+G_n^{(2)}\,\overline{\omega_1}\bigr) \\
 &= \bigl(A_{\tau_j(n),j}^{(1)}-B_{n,j}^{(1)}\bigr)\overline{I_{\tau_j(n),j}^{(2)}}
   +\bigl(A_{\tau_j(n),j}^{(2)}-B_{n,j}^{(2)}\bigr)\overline{I_{\tau_j(n),j}^{(1)}}
   \\
   & \quad -2\pi i\delta_{j,B}\int_{e_{n,j}^-} \bigl(F_{n,j}^{(1)}\,\overline{\omega_2}+F_{n,j}^{(2)}\,\overline{\omega_1}\bigr).
\end{align*}
On $e_{n,j}^-$, we have $\Re\bigl(F_{n,j}^{(1)}\overline{\omega_2}+F_{n,j}^{(2)}\overline{\omega_1}\bigr)=d\Re\bigl(F_{n,j}^{(1)}\overline{F_{n,j}^{(2)}}\bigr)$, and $F_{n,j}^{(k)}$ runs from $0$ to $I_{\tau_j(n),j}^{(k)}$, so
\[
\Re\int_{e_{n,j}^-}\bigl(F_{n,j}^{(1)}\,\overline{\omega_2}+F_{n,j}^{(2)}\,\overline{\omega_1}\bigr)
 =\Re\bigl(I_{\tau_j(n),j}^{(1)}\overline{I_{\tau_j(n),j}^{(2)}}\bigr).
\]
Since each $\tau_j$ is a bijection, we have
$\sum_{n = 1}^N \partial S_n = \sum_{n = 1}^N \sum_{j = 1}^s (e_{\tau_j(n),j}^+ - e_{n,j}^-)$.
We obtain the claimed formula by summing over $n$ and $j$ and using Stokes' theorem.
\end{proof}

\begin{remark}
    If $\alpha_\varphi \in H^3_{\mathcal{M}}(C^2, \bbQ(2))$ is the motivic cohomology class associated with a function $\varphi$ with divisor $NP - NQ$, then the bilinear formula can be applied directly to the regulator formula from \S\ref{para:regulators_CH^2(X,1)}. However, we can also apply it to the simplified formula from Proposition \ref{prop:regulator_alpha_P} with the function $\varphi = x - x(P)$. The latter is much better suited for numerical integration since we only need to consider two sheets.
\end{remark}

\begin{example}[\href{https://www.lmfdb.org/Genus2Curve/Q/3125/a/3125/1}{3125.a.3125.1}] \label{ex:Asai}
Consider the curve $y^2 - y = x^5$ with divisors
\[
 D_0=(0,0)-\infty,\qquad
 D_1=(1,\phi)+(1,\bar\phi)-2\infty,
\]
where $\phi = (1 + \sqrt{5})/2$ and $\overline{\phi} = (1 - \sqrt{5})/2$.
We have $\div(y) = 5D_0$ and $\div(y-\phi - \sqrt{5}x(x-1)) = 5 ((1,\phi) - \infty)$, hence $D_0$ and $D_1$ are supported on the same torsion packet.

The model $y^2 - y = x^5$ has good reduction away from $5$. We claim that there exists a finite extension $F/\bbQ_5$ and a model of $C_F$ with irreducible special fibre $Y^2 = -X^5 - X$. Then $\alpha(D_0), \alpha(D_1)$ are integral by Theorem \ref{thm:integrality_criterion}.
Choose $a,t$ with $4a^5=-1$ and $t^8=5$, and set
$F=\mathbb Q_5(a,t)$. The substitutions
\[
 x=a(1+t^2X),\qquad 2y-1=t^5Y
\]
give the integral model
\[
 Y^2=-X^5-t^6X^4-2t^4X^3-2t^2X^2-X.
\]
Its reduction is $Y^2=-X^5-X$ as desired.

In the coordinates $z^2 = 4 x^5 + 1$ with $z = 2y - 1$, we compute the regulator matrix from theorem \ref{thm:3x3_matrix} using lemma \ref{lem:bilinear_formula} and the tree displayed in figure \ref{fig:3125tree}. The quantities $c^+$ and $c^-$ are normalised as in \S\ref{para:cplusmin_normalization} below.
This results in
\begin{align*}
 R(D_0, D_1) &\simeq
 \begin{pmatrix}
 -1.4115517407 &  0.4174368835 & 6.5591190439\\
  0            & -3.2766936048 & 0\\
  1.1829571459 &  3.1889319668 & 5.4968985694
 \end{pmatrix} \\
  \det R(D_0,D_1) &\simeq50.8487585622.
\end{align*}
The two displayed zeros are exact, which can be proven using the invariance under
$x\mapsto\zeta_5x$ of $\log|x|$ and $dx \wedge d\overline{x}$. 
For the $L$-value and $c^+, c^-$, we have
\begin{align*}
 L''(M_{\mathrm{std}}(C),1) &\simeq 1.12229558364980693643, \\
 c^+(C) &\simeq4.48946017762852981573, \\
 c^-(C) &\simeq4.01549525578226930470.
\end{align*}
resulting in the numerical observation
\begin{equation} \label{eqn:Asai_evidence}
\pi c^+(C)c^-(C)L''(M_{\mathrm{std}}(C),1)
 \simeq\frac54 \det R(D_0, D_1)
\end{equation}
which we have verified up to 100 digits using the implementation discussed below.

\begin{figure}[ht]
\begin{center}
 \begin{tikzpicture}[x=2.2cm,y=2.2cm,font=\scriptsize,
   line cap=round,line join=round]
  % Palette and marker conventions of docs/_extra/explorer/explorer.js.
  \definecolor{treePaper}{HTML}{FFFFFF}
  \definecolor{treeInk}{HTML}{000000}
  \definecolor{treeBorder}{HTML}{D9DFD5}
  \definecolor{treeBranch}{HTML}{253D3C}
  \definecolor{treeInactive}{HTML}{88958F}
  \definecolor{treeZero}{HTML}{BD5034}
  \definecolor{treeOne}{HTML}{267F91}
  \tikzset{every node/.style={text=treeInk},
    edge label/.style={above,inner sep=1.5pt,fill=treePaper}}
 % \path[fill=treePaper,draw=treeBorder,rounded corners=3pt]
  %  (-1.18,-1.15) rectangle (1.95,1.12);
  \foreach \x in {-.5,0,.5,1,1.5}{
    \draw[treeBorder!65,line width=.2pt] (\x,-.84)--(\x,.84);
    \node[below] at (\x,-.84) {$\x$};
  }
  \foreach \y in {-.5,0,.5}{
    \draw[treeBorder!65,line width=.2pt] (-.94,\y)--(1.75,\y);
    \node[left] at (-.94,\y) {$\y$};
  }
  \node at (.4,-1.1) {$\operatorname{Re}(x)$};
  \node[rotate=90] at (-1.2,0) {$\operatorname{Im}(x)$};
  % The five exact branch values are 4^{-1/5} exp(i theta).
  \pgfmathsetmacro{\branchradius}{pow(4,-.2)}
  \foreach \name/\angle in {b0/180,b1/252,b2/108,b3/324,b4/36}
    \coordinate (\name) at (\angle:\branchradius);
  \coordinate (zero) at (0,0);
  \coordinate (one) at (1,0);
  % Edge numbers agree with the certified integration tree.
  \draw[treeInactive,line width=.7pt] (b0)--node[edge label]{1}(zero);
  \draw[treeInactive,line width=.7pt] (b1)--node[edge label]{2}(zero);
  \draw[treeInactive,line width=.7pt] (b2)--node[edge label]{3}(zero);
  \draw[treeZero,line width=1.1pt] (b3)--node[edge label]{4}(one);
  \draw[treeInactive,line width=.7pt] (b4)--node[edge label]{5}(one);
  \draw[treeZero,line width=1.1pt] (zero)--node[edge label]{6}(b3);
  \draw[treeZero,line width=1.1pt,dashed] (one)--node[edge label]{7}(1.65,0);
  \node[above right] at (1.65,0) {$\infty$};
  \foreach \name in {b0,b1,b2,b3,b4}
    \fill[treeBranch] (\name) circle[radius=1.5pt];
  % Open diamonds distinguish logarithmic centres from branch points.
  \draw[treeZero,fill=treePaper,line width=1.1pt]
    (0,-.05)--(.05,0)--(0,.05)--(-.05,0)--cycle;
  \draw[treeOne,fill=treePaper,line width=.9pt]
    (1,-.045)--(1.045,0)--(1,.045)--(.955,0)--cycle;
 % \node[above,text=treeZero] at (0,.055) {$0$};
  %\node[below,text=treeOne] at (1,-.055) {$1$};
  \fill[treeBranch] (-.83,.99) circle[radius=1.5pt];
  \node[right] at (-.77,.99) {Weierstrass points};
  \draw[treeZero,line width=1.1pt] (.63,.99)--(.85,.99);
  \node[right] at (.88,.99) {$\log x$ cut};
 \end{tikzpicture}
\end{center}
\caption{The tree $\Gamma$ used in lemma \ref{lem:bilinear_formula}.}
\label{fig:3125tree}
\end{figure}
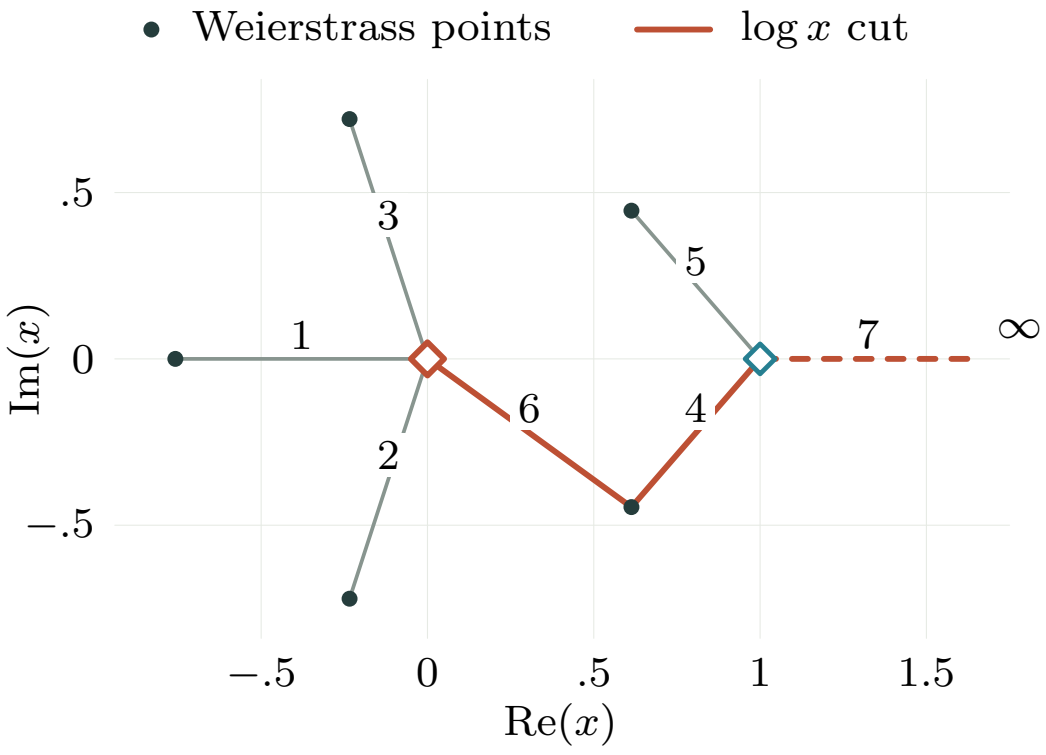

    In this example, the motive $h^1(C)$ is simple, but $M_{\std}(C)$ is not simple. 
    For any finite field $\mathbb{F}_q$ such that $5 \mid q$, we have
    that the number of solutions of $y^2 - y = x^5$ (including the point at infinity) is equal to 
    \[
        \sum_{y \in \bbF_q} \sum_{i = 0}^4 \chi^i((-y)^2 - y) =  q + 1 + \sum_{y \in \bbF_q} \sum_{i = 1}^4 \chi^i(y) \chi^i(-1 - y) = q + 1 - \sum_{i = 1}^4 j_{i,i,5-2i}(q),
    \]
    where $\chi \colon \bbF_q^\times \to \bbC^\times$ is a character of order $5$ and $j_{i,i,5-2i}(q)$ is the Jacobi sum, which defines a Hecke character of $\bbQ(\zeta_5)$ as shown in \cite{weil_heckechar}.
    It follows that $H^1_{\mathrm{et}}(C_{\bbQ}, \overline{\bbQ}_\ell) \cong \Ind_{\Q(\zeta_5)}^\bbQ j_{1,1,3}$. Let $F = \bbQ(\sqrt{5})$ and $\chi_F$ its non-trivial quadratic character. Then we have
    \[
        \wedge^2 H^1_{\mathrm{et}}(C_{\bbQ}, \overline{\bbQ}_\ell) \cong \chi_{\text{cyc}}^{-1} \oplus \chi_F \chi_{\text{cyc}}^{-1} \oplus \mathrm{Asai}^{-} ( \Ind_{\bbQ}^F j_{1,1,3} ).
    \]
    In fact, $\Jac(C)_F$ is of $\GL_2$-type and there is a parallel weight 2 Hilbert modular form $f$ for $F$, with motive $M_f$, such that $M_f \cong \Ind_{\Q}^F j_{1,1,3}$. In particular, $\Jac(C)$ has CM by $\Q(\zeta_5)$ and the Hilbert modular form $f$ is the theta series associated with the Hecke character $j_{1,1,3}$.
    We have that $\mathrm{Asai}^{-} ( \Ind_{\bbQ}^F j_{1,1,3} ) \cong M(f, \Asai^-)$ is the $\Asai^-$ motive associated with $f$~\cite{ghate1996critical}. At the level of $L$-functions:
    $$L(\wedge^2 H^1(C), s) = \zeta_F(s-1) \cdot L(f, \mathrm{Asai}, \chi_F, s).$$
    Finally, in this particular case, since $f = \theta_{j_{1,1,3}}$, we can check that the $\Asai^+$ and $\Asai^-$ $L$-functions are both equal to a Jacobi sum $L$-function:
    $$L(f, \mathrm{Asai}, \chi_F, s) = L(f, \Asai, s) = L(j_{(1,1,1,2)}, s).$$

    In terms of motivic cohomology, we then have that:
    $$H^3_{\mathcal M}(\wedge^2 H^1(C), \Q(2))_\Z \iso \O_F^\times \otimes \Q \oplus H^3_{\mathcal M}(M(f, \mathrm{Asai}^-), \Q(2))_\Z.$$
    The first summand is known to be 1-dimensional, while the second summand should conjecturally also be 1-dimensional. In other words, this is rank ``$1+1$'' case of Beilinson's conjecture. We next explain how the numerical coincidence~\ref{eqn:Asai_evidence} breaks up accordingly as well.

    The class number formula gives an explicit relation between $\O_F^\times$ and $L'(\chi_F, 0)$. We have the fundamental unit $\phi$, and
    $$L'(\chi_F, 0) = \log(\phi).$$
    
    Write for $j = 0, 1$:
    \begin{align*}
        R_j & := \int\limits_{\C} \frac{\log |z| \cdot |z|^{2j}}{|4z^5 + 1|} dxdy, \\
        \Omega_j & := \int\limits_{\C} \frac{|z|^{2j}}{|4z^5 + 1|} dx dy. \\
        A & := 2 \int_\C \frac{\log|z-1| \cdot \Re(z)}{|4z^5 + 1|} \, dxdy
    \end{align*}
    so that the matrix and its determinant are:
    $$R(D_0,D_1) = \begin{pmatrix}
        R_0 & \ast & \Omega_0 \\
        0 & A & 0 \\
        R_1 & \ast & \Omega_1
    \end{pmatrix}, \qquad \det R(D_0,D_1) = A \cdot (R_0 \Omega_1 - R_1 \Omega_0).$$

    We claim that:
    \begin{align}
        \frac{R_0}{\Omega_0} & = - \frac{2}{\sqrt{5}} \log(\phi) \label{eqn:R_0/Omega_0}\\
        \frac{R_1}{\Omega_1} & = \frac{2}{\sqrt{5}} \log(\phi).\label{eqn:R_1/Omega_1}
    \end{align}
    Indeed, recall that
    $$B(a) := \int_{\C} |z|^{2a-2} |1-z|^{-1} \, dx dy = \pi \frac{\Gamma(a) \Gamma(\tfrac 12 - a)}{\Gamma(1-a) \Gamma(\tfrac 12 + a)}$$
    and
    $$\frac{R_j}{\Omega_j} = \frac{1}{5} \left( \frac{1}{2} \frac{B'(a)}{B(a)} - \log 4 \right)\bigg|_{a = \tfrac{j+1}{5}}.$$
    The identities follow from
    \begin{align*}
        \frac{B'(a)}{B(a)}\bigg|_{a = \frac{1}{5}} & = \log 16 - 4 \sqrt{5} \log \phi, \\
        \frac{B'(a)}{B(a)}\bigg|_{a = \frac{2}{5}} & = \log 16 + 4 \sqrt{5} \log \phi.
    \end{align*}
    By computing the period matrix of $C$ in terms of values of the $\Gamma$ function, one can show that $c^+(C) c^-(C) = 2 \Omega_0 \Omega_1$. Hence, equations~\eqref{eqn:R_0/Omega_0} and~\eqref{eqn:R_1/Omega_1} give
    \begin{equation}\label{eqn:D_and_A}
        \det R(D_0, D_1) = -\frac{2}{\sqrt{5}}  A  \log(\phi)  c^+(C) c^-(C).
    \end{equation}
    The remaining part of the regulator $A$ must be responsible for the Asai $L$-function. Indeed, we numerically also found that: 
    \begin{equation}\label{eqn:Asai_evidence_1x1}
        L'(j_{(1,1,1,2)}, 1) \approx -\frac{1}{4\sqrt{5} \pi} A,
    \end{equation}
    with 100 digits of accuracy. Together with~\eqref{eqn:D_and_A}, this gives 
    $$\frac{\det R(D_0,D_1)}{ \pi   c^+(C)   c^-(C)} \approx  \frac{8}{5}   L'(j_{(1,1,1,2)}, 1) L'(\chi_F, 0)$$
    which was the initial prediction~\eqref{eqn:Asai_evidence}, noting that
    $$L''(M_{\std}(C), 1) = 2 L'(j_{(1,1,1,2)}, 1)   L'(\chi_F, 0).$$

    Overall, we see that our two classes $\alpha(D_0)$ and $\alpha(D_1)$ simultaneously see this Asai $L$-function motivic cohomology class and the unit $\phi$.
\end{example}

\begin{remark}
    Beilinson's conjecture for $L(f, \mathrm{Asai}, s)$ was studied by Ramakrishnan~\cite{ramakrishnan87} using motivic cohomology classes in the Hilbert modular surface~$S$ coming from Hirzebruch--Zagier divisors and Siegel units. However, he only constructs a motivic class in $S$, and it seems difficult to relate this class to one on $C^2$. 

    One issue is that we do not currently know how to construct the Chow motive $M(f, \Asai^-)$ out of $S$.\footnote{The point is that we only know how to construct a Grothendieck motive and not a Chow motive. The Hecke idempotent that cuts out $M(f, \Asai^-)$ in the category of Grothendieck motives is not known to lift to an idempotent in the category of Chow motives.} Even if we knew abstractly that the motives of $S$ and $C^2$ are related, because the motivic cohomology groups are not known to be 1-dimensional, this does not automatically allow us to relate the two classes. To prove the prediction~\eqref{eqn:Asai_evidence_1x1}, we would need to find an explicit correspondence between $C^2$ and $S$, apply it to our class, and relate it to the class constructed by Ramakrishnan.
\end{remark}

\begin{remark}
    In fact, we stumbled upon this example by considering Beilinson's conjecture for Fermat hypersurfaces. We realized that the motive associated with $j_{(1,1,1,2)}$, which appears within the cohomology of $X_0^5 + X_1^5 + X_2^5 + X_3^5 = 0$, also appears within the cohomology of the square of $X_0^5 + X_1^5 + X_2^5 = 0$. We then realized we could write down a class on the square of this genus 2 curve instead of directly on the above surface. 
\end{remark}

\section{Numerical implementation and examples}

\para All the code relevant to this paper is published in our SageMath package \texttt{hyperell-regulator}, available at
\url{https://github.com/LAC1213/hyperell-regulator}. It implements 
numerical
tests of Beilinson's conjecture for the rank-five standard motive of
genus-two curves over $\mathbb Q$. It computes periods, regulator
integrals, standard $L$-values, and reduction data, and automates the
search for suitable rational points and functions. Both Claude and
ChatGPT assisted in its development.

\para For a hyperelliptic curve $C \colon y^2 = f(x)$ and $\omega_1 = x^k dx/y, \omega_2 = x^l dx/y$, a na\"ive implementation
of the plane integral 
\[
\frac1{2\pi i}\int_C\log|x - a|\,\Omega = \frac{1}{2\pi i} \int_{\bbC} \log |x - a| \frac{x^k \overline{x}^l + \overline{x}^k x^l}{|f(x)|} dx \wedge d\overline{x},
\]
directly evaluates the integral over the complex $x$-plane using adaptive
two-dimensional quadrature. To improve convergence, we subtract explicit singular terms at the roots of $f(x)$. 
This comparatively slow implementation provides an independent check, to about 10 digits, 
of the computation by line integrals described below.

\para We rely on the package \texttt{cluster-pictures}, available at \url{https://github.com/alexjbest/cluster-pictures}, which implements the algorithms 
described in \cite{hyperll_userguide}.
This allows us to analyse special
fibres at odd primes and determine whether marked points specialise
to smooth points on the same irreducible component. These tests supply
the reduction conditions used in our integrality criterion \ref{thm:integrality_criterion}. 
Liu's algorithm, through SageMath and PARI, supplies complementary
reduction data, particularly in residue characteristic two. 

\para \label{para:cplusmin_normalization} Using the algorithm of \cite{poonen_compute}, we compute the torsion packet of $C$ containing 
the Weierstrass points. 
Together with the computation of a semistable model of $C$, we can compute a basis of the subspace of $\bbQ \langle T \rangle_0^{G_K}$ of divisors $D$ such that $D = \iota(D)$ and $\alpha(D)$ is integral. The invariance condition is motivated by proposition \ref{prop:P+P-_decomposable}. When the dimension of this space is at least two, we have two classes $\alpha(D_1), \alpha(D_2)$ and we compute the regulator matrix of theorem \ref{thm:3x3_matrix} using
the bilinear formula from lemma \ref{lem:bilinear_formula} and compute each line integral using tanh-sinh quadrature. The tree $\Gamma$ used in $\ref{lem:bilinear_formula}$ is a Euclidean minimal spanning tree connecting the Weierstrass points and the $x$-coordinates of the support of $D_1$ and $D_2$. We use the same tree to compute the periods of $\omega_k=x^{k-1}dx/y$, $k=1,2$ by computing a symplectic basis of homology using lifts of edges in $\Gamma$, similarly to the method described in \cite{molin_neurohr}.
This yields a period matrix $H$ and the quantities denoted by $c^+$ and $c^-$ are the signed maximal minors
of $\operatorname{Re}H$ and $\operatorname{Im}H$, respectively. All computations are done using Sage's ball-arithmetic so that error terms are rigorously verified.

\para
The $L$-value computation works as follows. 
At good primes, Frobenius matrices are computed using the algorithm described in \cite{harvey_sutherland1, harvey_sutherland2}, whose core is implemented in the C library \texttt{rforest}. We implement the rest of the algorithm
in C++. At bad primes, the calculation
combines PARI's local factors with the monodromy and Frobenius action
on the dual graph obtained from cluster pictures. Unsupported reduction
types require supplied local factors. We then evaluate the resulting
$L$-function using Dokchitser's algorithm, implemented in ball-arithmetic in \url{https://github.com/edgarcosta/lfunctions}.
The algorithm assumes that the expected functional equation for the $L$-function holds and checks it numerically.

\subsection{Numerical experiment for curves of conductor $<1000$}

The package implements a search over genus 2 curves with $\varrho_\bbQ = 1$ stored in the LMFDB \cite{lmfdb}.
For each such curve, it computes the torsion packet $T$ containing the Weierstrass points and a basis of the subspace of $\bbQ \langle T \rangle_0^{G_K}$ of divisors $D$ such that $D = \iota(D)$ and $\alpha(D)$ is integral.  When $T$ contains enough rational points to find a rational basis of dimension two we do not compute the full packet.
In any case, if the basis has dimension at least two, we have a candidate for numerical
verification. For such a candidate we then compute both the regulator matrix and the second derivative of the $L$-function at $s = 1$ up to 100 digits with ball-arithmetic and use the method \texttt{lindep} from \texttt{PARI/GP}, which implements the LLL algorithm, to find a rational relation
    \begin{equation}\label{eqn:Beilinson}
        \pi \cdot c^+(C) \cdot c^-(C) \cdot L^{''}(M_{\std}(C), 1) = q \cdot \det R(D_1,D_2),
    \end{equation}
where $q \in \Q^\times$ is a rational factor of small height.
The results of this search are displayed in Tables \ref{tab:torsion-integrality} and \ref{tab:data} in the appendix. 
There are 87 curves of genus 2 with conductor $< 1000$ and for the 41/87 curves with integral divisor rank $\geq 2$ we found a non-zero determinant $R(D_1, D_2)$ and a rational relationship with the $L$-value certified up to 100 digits. Note that in those cases, we can also conclude that $\dim H^3_{\cM}(M_{\std}(C),\bbQ(2))_\bbZ \geq 2$ as expected according to Conjecture \ref{conj:Beilinson_rank}. Information about the ranks of the integral divisors is displayed in Table \ref{tab:integral-divisor-ranks}. 

Finally, we note that the three smallest curves, where the torsion packet containing the Weierstrass points does not produce enough integral motivic cohomology classes have LMFDB labels \texttt{277.a.277.2}, \text{295.a.295.2} and \texttt{353.a.353.1}.
On the first two of these one can still produce two independent integral classes by using an isogeny to a the Jacobians of the curves with labels \texttt{277.a.277.2} and \text{295.a.295.2}. Thus, \texttt{353.a.353.1} is 
the smallest case where it remains to show that $\dim H^3_{\cM}(M_{\std}(C),\bbQ(2))_\bbZ \geq 2$. The Weierstrass torsion packet can only show $\dim H^3_{\cM}(M_{\std}(C),\bbQ(2))_\bbZ \geq 1$ in this case.

\begin{table}[ht]
\centering
\begin{tabular}{lcr}
\hline
Computation & Rank information & Curves \\
\hline
Full packet, exact & $r=0$ & 15 \\
                   & $r=1$ & 28 \\
                   & $r=2$ &  4$^{\dagger}$ \\
                   & $r=4$ &  1$^{\dagger}$ \\
\hline
Rational packet only & $r\geq 2$ & 35$^{\dagger}$ \\
                     & $r\geq 3$ &  1$^{\dagger}$ \\
\hline
Full packet, unknown semistable model & $0\leq r\leq 2$ & 1 \\
                        & $1\leq r\leq 2$ & 2 \\
\hline
Total & & 87 \\
\hline
\end{tabular}
\caption{
Here $r$ denotes the dimension of the subspace of $\bbQ \langle T \rangle^{G_{\bbQ}}_0$ of divisors such that $D = \iota(D)$ and $\alpha(D)$ is integral. ``Rational packet only" means that we already found $r \geq 2$ with just the rational points in the packet and the full packet was not computed. ``Unknown semistable model" means that we did not compute a regular semistable model and therefore could not decide the integrality. All the cases which are contained in the tables below are marked with $\dagger$.
}
\label{tab:integral-divisor-ranks}
\end{table}

\para 
We display some of the raw data we computed in Table~\ref{tab:data}. For readability, the displayed real values are rounded to 5 significant digits, while the underlying data retains 100 digits. The period columns give the real numbers $c^+$ and $c^-$, as defined in \S\ref{para:cplusmin_normalization}. The constants of rationality and relative error resulting from this were given in Table~\ref{tab:torsion-integrality}. The complete data alongside some visualizations can be found at \url{https://github.com/LAC1213/hyperell-regulator}.

\section{Modular curves}\label{sec:modular_curves}

The goal of this section is to prove Theorem~\ref{thm:modular_intro} from the introduction. We start by summarizing the rough mechanism by which the results are obtained. Then we discuss a series of examples which correspond to the five cases of the theorem.

\begin{para}\label{para:modular_curve_general}
Suppose that $C := X_0(N)/W$ is a genus 2 curve; see~\cite{Hasegawa} for a table of examples. Then the space of rational modular forms of level $\Gamma_0(N)$, invariant under $W$, is 2-dimensional. As in loc.\ cit.\ we have basis 
$$F_1 = \sum_{n=1}^{\infty} a_n q^n,\ F_2 = \sum_{n=2}^\infty b_n q^n$$
with $a_n, b_n \in \Z$. $a_1 a_2 \neq 0$ such that the coordinates
\begin{align*}
        x  := \frac{F_1}{F_2}, \qquad y  := \frac{q}{F_2} \frac{dx}{dq}
\end{align*}
satisfy an explicit equation of the form
$$y^2 = f(x)$$
for $f(x)$ of degree $6$.

Suppose that there is a torsion point $P \in C(\Q)$, and consider the associated motivic cohomology class $\alpha_P$, defined using a function $\varphi$, from Section~\ref{sec:classes_torsion_points}. Note that
$$\langle \reg(\alpha_P), \delta_{ij} \rangle_{\mathrm{PD}} =  \frac1{2\pi i}\int_{C(\C)}\log|\varphi|\,d_{ij}(x)\frac{dx}{y}\wedge\frac{d\overline x}{\overline y},$$
where
    \begin{align*}
        d_{ij}(x) & = 
        \begin{cases}
            2 & (i,j) = (1,1) \\
            2x \cdot \overline{x} & (i,j) = (2,2) \\
            2(x + \overline{x}) & (i,j) = (1,2)
        \end{cases} \label{eqn:dij}
    \end{align*}
We observe that
\begin{align*}
    \frac{dx}{y} = \frac{dx}{ \frac{q}{F_2} \frac{dx}{dq} } = F_2 \frac{dq}{q} = 2 \pi i F_2(z) dz
\end{align*}
and hence
\begin{align*}
    \frac{dx}{y} \wedge \frac{d\overline{x}}{\overline{y}} & = (2 \pi)^2 F_2 \overline{F_2} dz \wedge d\overline{z}.
\end{align*}
In particular
$$d_{i,j}(x) \frac{dx}{y} \wedge \frac{d\overline{x}}{\overline{y}} = \begin{cases}
    4 (2 \pi)^2 F_2 \overline{F_2} dz \wedge d\overline{z} & (i,i) = (1,1), \\
    4 (2 \pi)^2 F_1 \overline{F_1} dz \wedge d\overline{z} & (i,i) = (2,2), \\
    4 (2 \pi)^2 (F_1 \overline{F_2} + \overline{F_1} F_2) dz \wedge d\overline{z} & (i,i) = (1,2).
\end{cases} $$
Finally, suppose $f_1$, $f_2$ is a basis of newforms for $S_2(N)^{W}$, with rational Fourier coefficients, and write
\begin{align*}
    F_1 & = a_1 f_1 + a_2 f_2, \\
    F_2 & = b_1 f_1 + b_2 f_2 
\end{align*}
for some $a_1, a_2, b_1, b_2 \in \Q$. Then clearly there is a $\delta := \sum \lambda_{ij} \delta_{ij}$ such that
$$\langle \reg(\alpha), \delta \rangle_{\PD} = \langle \reg(\alpha), \omega_{f_1} \wedge \overline{\omega_{f_2}} \rangle_{\PD},$$
where $\omega_{f_j} = (2\pi i) f_j(z) dz$ and the latter is considered on the modular curve.
\end{para}

\begin{para}
On the other hand, an explicit form of Beilinson's theorem for $\Gamma_0(p)$ takes the following form.\footnote{See, for example, \url{http://virtualmath1.stanford.edu/~conrad/BSDseminar/Notes/L19.pdf}} Let $f_1, f_2 \in S_2(p)$ be distinct newforms and $\alpha$ be the class in motivic cohomology constructed from $\varphi = \frac{\Delta(pz)}{\Delta(z)}$. Then we can compute the regulator of $\alpha$ using Kronecker's first limit formula together with a standard unfolding to the Rankin--Selberg $L$-value
\begin{equation}\label{eqn:Rankin_Selberg_Gamma_0(p)}
     \frac{1}{2\pi i} \int\limits_{X_0(p)} \log \left| \frac{\Delta(pz)}{\Delta(z)} \right| \omega_{f_1} \wedge \overline{\omega_{f_2}} = 12(1-a_p(f_1)a_p(f_2)) L'(f_1 \times f_2, 1) .
\end{equation}
This and variations of this result for composite levels allow us to prove cases of our conjecture. We present two such examples in full detail below, which prove Theorem~\ref{thm:modular_intro}. One could presumably obtain more examples from Hasegawa's table~\cite{Hasegawa}, although not every entry will be suitable for an example (c.f.\ Example~\ref{ex:X_0(33)-non-example}). 
\end{para}

\begin{example}[$X_0(37)$]\label{ex:X0(37)}
    In this example, we use the explicit model for the modular curve $X_0(37)$
    \begin{equation}\label{eqn:X_0(37)}
        C : y^2 = x^6 + 8x^5 - 20x^4 + 28x^3 - 24x^2 + 12x - 4
    \end{equation}
    from~\cite{Hasegawa}. The difference of the point $P = (1, -1)$ and the point at infinity $\infty_{-1} = (1:-1:0)$ is 3-torsion; explicitly
    $$\varphi := 1/2(x^3 + 4x^2 - 18x + 12 - y)$$
    satisfies
    $$\div(\varphi) = 3P - 3\infty_{-1}.$$
    Note that
    $$\varphi \cdot \iota(\varphi) = -37(x-1)^3$$
    in this case. This function can be found by rewriting equation~\eqref{eqn:X_0(37)} as
    $$y^2 - (x^3 + 4x^2 - 18x + 12)^2 = 148(x-1)^3,$$
    and factoring the left hand side into linear terms. 

    We now want to relate $\varphi$ to a modular unit. Let $f_1,f_2$ be the two rational newforms in $S_2(37)$:
    \begin{align*}
        f_1(z)
        &=q+q^3-2q^4-q^7-2q^9+\cdots
        &\text{\href{https://www.lmfdb.org/ModularForm/GL2/Q/holomorphic/37/2/a/b/}{37.2.a.b}},\\
        f_2(z)
        &=q-2q^2-3q^3+2q^4-2q^5+6q^6-q^7+\cdots
        &\text{\href{https://www.lmfdb.org/ModularForm/GL2/Q/holomorphic/37/2/a/a/}{37.2.a.a}}.
    \end{align*}
    We then define
    \begin{align*}
        F_1(z)&:=f_1(z)
        =q+q^3-2q^4-q^7-2q^9+\cdots,\\
        F_2(z)&:=\frac{f_1-f_2}{2}
        =q^2+2q^3-2q^4+q^5-3q^6-4q^9+\cdots.
    \end{align*}
    Comparing $q$-expansions, we find that
    \begin{align*}
        x&=\frac{F_1}{F_2}
        =q^{-1}-2+7q-21q^2+61q^3-177q^4+517q^5-1508q^6+\cdots,\\
        y&=\frac{q}{F_2}\frac{dx}{dq}
        =-q^{-3}+2q^{-2}+q^{-1}-39+258q-1297q^2+5737q^3+\cdots
    \end{align*}
    satisfy equation~\eqref{eqn:X_0(37)}. 
    
    We identify $\frac{\Delta(z)}{\Delta(37z)}$ with a power of $\varphi$ by comparing the divisors and figuring out the constant using the $q$-expansion. Explicitly, the $q$-expansion of $\varphi$
    \[
        \varphi = q^{-3}-2q^{-2}-q^{-1}+2+q+2q^2-2q^3+\cdots,
    \]
    and it follows that
    \begin{equation}\label{eqn:varphi_and_Delta_for_37}
        \varphi^{12}=\frac{\Delta(z)}{\Delta(37z)}.
    \end{equation}
    Now, we apply the method outlined in~\ref{para:modular_curve_general}. Recall that $\frac{dx}{y}=F_2\frac{dq}{q}$ and $x\frac{dx}{y}=F_1\frac{dq}{q}$, and we therefore set
    \[
        \omega_1=x\frac{dx}{y}=2\pi i f_1(z)\,dz,
        \quad
        \omega_2=(x-2)\frac{dx}{y}=2\pi i f_2(z)\,dz.
    \]
    for the distinct normalized newforms $f_1$ and $f_2$. Note that $\int_{X_0(37)}\omega_1\wedge\overline{\omega_2}$ is the Petersson inner product $\langle f_1, f_2 \rangle$ which is 0, because $f_1$ and $f_2$ are distinct newforms. Furthermore, the hyperelliptic involution fixes
    $\omega_1\wedge\overline{\omega_2}$, and hence
    \[
        \int_{X_0(37)}
        \log|\iota(\varphi)|\,\omega_1\wedge\overline{\omega_2}
        =
        \int_{X_0(37)}
        \log|\varphi|\,\omega_1\wedge\overline{\omega_2}.
    \]
    Using \(\varphi \cdot \iota(\varphi) = -37(x-1)^3\), we see that
    \[
        \int_{X_0(37)}
        \log|\varphi|\,\omega_1\wedge\overline{\omega_2}
        =
        \frac{3}{2}
        \int_{X_0(37)}
        \log|x-1|\,\omega_1\wedge\overline{\omega_2}.
    \]
    We then calculate that
    \begin{align*}
        \frac{3}{2} \int_{X_0(37)} \log|x-1|\,\omega_1\wedge\overline{\omega_2} & =  \int_{X_0(37)}
        \log|\varphi|\,\omega_1\wedge\overline{\omega_2} \\
        & = -\frac{1}{12} \int_{X_0(37)}
        \log\left|\frac{\Delta(37z)}{\Delta(z)}\right|\,\omega_1\wedge\overline{\omega_2}, & \text{\eqref{eqn:varphi_and_Delta_for_37}} \\
        & = -2 (2\pi i) L'(f_1 \times f_2, 1). & \text{\eqref{eqn:Rankin_Selberg_Gamma_0(p)}}
    \end{align*}
    Rearranging, this gives
    $$L'(f_1 \times f_2, 1) = -\frac{3}{8 \pi i} \int_{X_0(37)} \log|x-1|\,\omega_1\wedge\overline{\omega_2}.$$
    More explicitly, we can rewrite it as
    \begin{equation} \label{eqn:x037}
    L'(f_1 \times f_2, 1) = -\frac{3}{4 \pi i} \int_{\C} \frac{\log|x-1| (|x|^2 - 2x)}{|x^6 + 8x^5 - 20x^4 + 28x^3 - 24x^2 + 12x - 4|} dx d\overline{x}.
    \end{equation}
    Although the motivic cohomology class $\alpha \in H^3_{\mathcal{M}}(X_0(37)^2, \bbQ(2))$ fails the integrality criterion from \S\ref{sec:integrality}, its projection to the motive $M_{f_1} \otimes M_{f_2}$ is integral, as explained in \cite{scholl2000integral}.
    Therefore, equation \eqref{eqn:x037} confirms our prediction based on Beilinson's conjecture.
\end{example}

\begin{example}[$X_0(26)$]\label{ex:X0(26)}
    In this example, we use the explicit model for the modular curve $X_0(26)$
    $$C : y^2 = x^6 - 8x^5 + 8x^4 - 18x^3 + 8x^2 -8x + 1$$
    from~\cite{Hasegawa}. In this case, we consider directly the function $x$ whose divisor is
    $$\div(x) = (0:1:1) + (0:-1:1) - (1:1:0) - (1:-1:0).$$
    In fact, the differences $(0:\pm 1:1) - (1:\pm 1: 0)$ are $7$-torsion, and we can consider a class $\alpha$ associated with either of them. As explained in Proposition~\ref{prop:regulator_alpha_P}, the resulting regulator of $\alpha$ will agree with an integral of $\log|x|$. To prove the relationship to an $L$-value, we will relate $x$ to a modular unit on $X_0(26)$. 
    
    Let $f_1, f_2$ be the two rational newforms in $S_2(26)$:
    \begin{align*}
        f_1(z) & = q + q^2 - 3q^3 + q^4 - q^5 - 3q^6 + \cdots & \text{\href{https://www.lmfdb.org/ModularForm/GL2/Q/holomorphic/26/2/a/b/}{26.2.a.b} } \\
        f_2(z) & = q - q^2 + q^3 + q^4 - 3q^5 - q^6 + \cdots & \text{\href{https://www.lmfdb.org/ModularForm/GL2/Q/holomorphic/26/2/a/a/}{26.2.a.a} } 
    \end{align*}
    We then define
    \begin{align*}
        F_1(z) & := \frac{f_1 + f_2}{2} = q - q^3 + q^4 - 2q^5 - 2q^6 + \cdots \\
        F_2(z) & := \frac{f_1 - f_2}{2} = q^2 - 2q^3 + q^5 - q^6 \cdots
    \end{align*}
    and we can check using $q$-expansions that
    \begin{align*}
        x & = \frac{F_1}{F_2} = q^{-1} + 2 + 3q + 6q^2 + 9q^3 + 14q^4 + \cdots \\
        y & = \frac{q}{F_2} \frac{dx}{dq} =  -q^{-3}- 2q^{-2} - q^{-1} + 11 + 50q + 156q^2 + \cdots
    \end{align*}
    satisfy the equation above. 
    
    In this case, we see that
    \begin{equation}\label{eqn:modular_unit_X_0(26)}
        x^{12} = \frac{\Delta(2z) \Delta(13z)}{\Delta(z) \Delta(26z)},
    \end{equation}
    once again by comparing divisors and $q$-expansions.
    Note that 
    $dx/y = F_2 \frac{dq}{q} = 2 \pi i F_2 dz$
    and $x dx/y = F_1 \frac{dq}{q} = 2 \pi i F_1 dz$, and we therefore set
    $$\omega_1 = (x+1)\frac{dx}{y}, \quad \omega_2 = (x-1) dx/y.$$
    Although~\eqref{eqn:Rankin_Selberg_Gamma_0(p)} does not apply directly ($26$ is not prime), we can again apply Kronecker's first limit formula together with an unfolding to the Rankin--Selberg $L$-value to prove
    \[
        L'(f_1 \times f_2, 1) = -\frac{1}{8\pi i} \int_{X_0(26)} \log |x| \, \omega_1 \wedge \overline{\omega_2}.
    \]
    More explicitly, we can rewrite this as
    \begin{align}
        L'(f_1 \times f_2, 1) = -\frac{1}{4\pi i} \int_{\complex} \frac{\log |x| (|x|^2 - 1) dx \wedge d \overline{x} }{|x^6 - 8x^5 + 8x^4 - 18x^3 + 8x^2 -8x + 1|}. \label{eqn:x026}
    \end{align}
    Once again, the motivic cohomology class $\alpha \in H^3_{\mathcal{M}}(X_0(26)^2, \bbQ(2))$ fails the integrality criterion from \S\ref{sec:integrality}, but its projection to the motive $M_{f_1} \otimes M_{f_2}$ is integral by~\cite{scholl2000integral}. Therefore, equation \eqref{eqn:x026} confirms our prediction based on Beilinson's conjecture.
    
    Note that the other integrals in the $3 \times 3$ determinant are zero:
    $$\frac{1}{2 \pi i} \int_{X_0(26)} \log |x|\, \omega_i \wedge \overline{\omega_i} = 0,$$
    because of the extra symmetry $(x, y) \mapsto (1/x, y/x^3)$.
\end{example}

\begin{example}[$X_0(33)/\langle w_3\rangle$]\label{ex:X_0(33)-non-example}
    For completeness, we present an example which is not suitable for a proof. The curve $X_0(33)$ has genus $3$, and we consider the genus $2$ curve $C$ obtained as its quotient by the Atkin--Lehner involution $w_3$:
    \[
        C=X_0(33)/\langle w_3\rangle.
    \]
    Hasegawa~\cite{Hasegawa} gives the following explicit model for $C$:
    \[
        C:y^2=(x-1)(x^2-4x-8)(x^3+x^2+3x-1).
    \]

    With our method, an obvious attempt is to try the class associated with the Weierstrass point $(1, 0)$, whose image in the Jacobian is torsion. However, one can check that the class associated with this point is not integral. Therefore, we do not expect a relationship between this class and an $L$-value (and indeed do not see it numerically). 

    On the other hand, analogously to~\eqref{eqn:modular_unit_X_0(26)}, the natural modular unit on $X_0(33)$ is
    \[
        u(z) := \frac{\Delta(11z)\Delta(33z)}
             {\Delta(z)\Delta(3z)}.
    \]
    Of course, its divisor on $X_0(33)$ is supported at the cusps, and we can check that:
    $$\operatorname{div}(u) = 40(\infty + \tfrac{1}{11} - 0 - \tfrac{1}{3}).$$
    Under the quotient map $X_0(33) \twoheadrightarrow X_0(33)/\langle w_3 \rangle$, $\infty$ and $\frac{1}{11}$ map to $\infty_{-1}$, while $0$ and $\frac{1}{3}$ map to $\infty_{+1}$. Descending the function $u$ via the quotient map thus gives a function $\overline{u}$ on $C$ such that
    \[
        \operatorname{div}(\overline{u}) =
        40\bigl(\infty_{-1}-\infty_{+1}\bigr).
    \]
    However, the associated class $\alpha(\infty_{-1} - \infty_{+1})$ is trivial by Proposition~\ref{prop:P+P-_decomposable}; in particular, its regulator is trivial.

    On the other hand, the LMFDB lists another genus two curve $C'$, \href{https://www.lmfdb.org/Genus2Curve/Q/363/a/11979/1}{363.a.11979.1}, whose Jacobian is isogenous to the Jacobian of our curve $C$; explicitly:
    \begin{align*}
    C': y^2&=4 x^5 + x^4 + 8 x^3 + 18 x^2 + 8 x + 1.
    \end{align*}
    On this curve, there is a class associated with the point $P = (0, 1)$, and the associated regulator integral becomes
    \begin{align*}
    I:= \langle \reg(\alpha), \delta_{11} \rangle_{\PD} & = 
    \frac{1}{2 \pi i}  \int_{\C}\frac{\log|z|}{|4 z^5 + z^4 + 8 z^3 + 18 z^2 + 8 z + 1|} 2dzd\overline{z}.
    \end{align*}
    The latter integral can be computed using the method discussed in the next section:
    $$I \approx 1.6461670556341490146$$
    (with 100+ digits of accuracy; we display the first 20 digits). In this case, we have
    $h^1(C')=M(f_1)\oplus M(f_2)$, where $f_1,f_2$ are modular forms
    with LMFDB labels $11.2.a.a$ and $33.2.a.a$, respectively, and
    we compute that
    \begin{align*}
    L'(f_1\otimes f_2,1)&\approx 0.41154176390853725365
    \end{align*}
    (again, rounded to 20 significant digits from the 100+ computed
    digits). Using the full computed values, we find
    \begin{gather*}
    \left|4\, \frac{L'(f_1\otimes f_2,1)}{I}-1\right|
    \approx 7.74\times10^{-120},
    \end{gather*}
    which is compatible with Beilinson's conjecture.

    Nonetheless, we have not been able to prove this numerical coincidence using modular units. For example, it seems hard to relate the curve $C'$ to the curve $C$ directly.
\end{example}

\para Our next goal is to prove the final two assertions in Theorem~\ref{thm:modular_intro}, i.e.\ verify the prediction of Theorem~\ref{thm:3x3_matrix} for the genus 2 modular curves $X_1(N)$. We study the case $N = 13$ in detail, but only discuss $N = 16$ and $N = 18$ briefly as the proofs are almost identical. In this case, we need to use a variation of the method discussed in~\ref{para:modular_curve_general}, adapted to $X_1(N)$. For example, we use more general Siegel units instead of the $\Delta$-quotients above.

\begin{example}[$X_1(13)$]\label{ex:X_1(13)}
    In this example, we study the rank two example $X_1(13)$ with the explicit model (\href{https://www.lmfdb.org/Genus2Curve/Q/169/a/169/1}{169.a.169.1}):
    \begin{align*}
    C : y^2 & = x^6 + 4x^5 + 6x^4 + 2x^3 + x^2 + 2x + 1
    \end{align*}
    with points at infinity $\infty_{\pm 1}$. It has the rational points $P^\pm = (0, \pm 1)$ and $Q^{\pm} = (-1, \pm 1)$, which lead to motivic cohomology classes $\alpha(P^+ - \infty_{1}), \alpha(Q^+ - \infty_{1})$ and we are interested in their associated regulator matrix from Theorem~\ref{thm:3x3_matrix}.
    
    To make the isomorphism explicit, consider the level-$13$ Siegel units for $a \in (\Z/13\Z)^\times/\{\pm 1\}$:
    $$g_a(\tau) := g_{a/13, 0}(13 \tau) = - q^{\frac{13}{2} B_2(a/13)} \prod\limits_{\substack{ n\geq 1 \\ n \equiv \pm a\ (13)}} (1 - q^n).$$
    A model for the modular curve $X_1(13)$ is then given by 
    \begin{align*}
            u & = \frac{g_4g_6}{g_2 g_3}, \\
            v & = \frac{g_2 g_5 g_6}{g_1 g_3 g_4}, \\
            v - \frac{1}{v} & = u + 1 - \frac{1}{u} - \frac{1}{u+1}
    \end{align*}
    which can be checked using $q$-expansions:
    \begin{align*}
        u & = q^{-1} + q  + q^2 + q^4 - q^6 + O(q^8) , \\
        v & = q^{-1} + 1 + q^2 + 2q^3 - q^5 - q^7 + O(q^8).
    \end{align*}
    To put this in Weierstrass form, we then take
    \begin{equation}
        \begin{gathered}
            x = u \\
            y = u(u+1)(v + \tfrac{1}{v}),
        \end{gathered}
    \end{equation}
    which satisfies the equation for $C$ above.

    Under this isomorphism, the rational cusps on $X_1(13)$ correspond with points of $C$ as follows:
    \begin{center}
        \begin{tabular}{c|c|c|c|c|c|c}
         Cusp of $X_1(13)$ & $\frac{1}{13}$ & $\frac{2}{13}$ & $\frac{3}{13}$ & $\frac{4}{13}$ & $\frac{5}{13}$ & $\frac{6}{13}$ \\[0.1cm] \hline & & & & & &  \\[-0.3cm]
         Point of $C$ & $\infty_{1}$ & $P^+$ & $P^-$ & $Q^+$ & $\infty_{-1}$ & $Q^-$
    \end{tabular}
    \end{center}
    and the other 6 cusps are defined over $\Q(\zeta_{13})^+$.
    
    Since we are interested in the motivic cohomology classes $\alpha(P^+ - \infty_1)$ and $\alpha(Q^+ - \infty_1)$, it is crucial to express them in terms of Siegel units:
    \begin{align}
        x & = \frac{g_4g_6}{g_2 g_3},  \label{eqn:X_1(13)_x} \\
        x+1 & = \frac{g_4 g_6}{g_1 g_5}, \label{eqn:X_1(13)_x+1}
    \end{align}
    where the second identity was checked by comparing divisors and leading terms of the $q$-expansion.

    Let $f$ be the modular form of weight $2$ and level $\Gamma_1(13)$ with $q$-expansion
    $$q + (\zeta_3 - 1) q^2 + (-2\zeta_3 - 2) q^3 - \zeta_3 q^4 + (2\zeta_3 + 1) q^5 + \cdots$$
    (\href{https://www.lmfdb.org/ModularForm/GL2/Q/holomorphic/13/2/e/a/}{13.2.e.a}), and let $f^\varrho(z) = \overline{f(-\overline z)}$ denote its complex conjugate. Then $f, f^\varrho$ form a basis of $S_2(\Gamma_1(13))$. Using the $q$-expansions, we obtain the following relationships of differential forms:
    \begin{align*}
        \omega_f & = (\zeta_3^2 - x) \frac{dx}{y}, \\
        \omega_{f^\varrho} & = (\overline{\zeta_3}^2 - x) \frac{dx}{y},
    \end{align*}
    i.e.
    $$\begin{pmatrix}
        \omega_f \\ \omega_{f^\varrho}
    \end{pmatrix} = \begin{pmatrix}
        \zeta_3^2 & -1 \\
        \overline{\zeta_3}^2 & -1 
    \end{pmatrix} \begin{pmatrix}
        \omega_1 \\
        \omega_2
    \end{pmatrix}.$$
    This results in the change of basis matrix for Deligne cohomology:
    \begin{equation}\label{eqn:X_1(13)_Deligne_basis}
    \begin{pmatrix}
        \omega_f \wedge \overline{\omega_{f^\varrho}}  \\
        \omega_{f^\varrho} \wedge \overline{\omega_{f}} \\
        \omega_f \wedge \overline{\omega_{f}} +     \omega_{f^\varrho} \wedge \overline{\omega_{f^\varrho}}
    \end{pmatrix} = 
    \begin{pmatrix}
      \zeta_3             & 1 & -\overline{\zeta_3} \\
      \overline{\zeta_3}  & 1 & -\zeta_3 \\
      2                   & 2 & 1
    \end{pmatrix}
    \begin{pmatrix}
        \delta_{1,1} \\
        \delta_{2,2} \\
        \delta_{1,2}
    \end{pmatrix}. 
    \end{equation}

    Next, let $\chi \colon (\Z/13\Z)^\times/\{\pm 1\} \to \Q(\zeta_3)^\times$ be the unique character determined by $\chi(2) = \zeta_3^2$; this is the square of the Nebetypus character of $f$. Consider the associated modular unit
    $$g_\chi := \prod_{a=1}^6 g_a^{\overline{\chi}(a)} = (g_1g_5) \cdot (g_2 g_3)^{\zeta_3} \cdot (g_4g_6)^{\overline{\zeta_3}}$$
    which lies in the $\chi$-isotypic component of $\O(Y_1(13))^\times \otimes_\Z \Q(\zeta_3)$. Define $g_{\overline \chi}$ defined analogously. Then the formulas~\eqref{eqn:X_1(13)_x} and~\eqref{eqn:X_1(13)_x+1} for $x$ and $x+1$ immediately give
    \begin{equation}\label{eqn:log|g_chi|}
        \begin{gathered}
        \log|g_\chi|  = -\zeta_3\log|x|-\log|x+1|, \\
        \log|g_{\overline \chi}| = -\overline{\zeta_3}\log|x|-\log|x+1|.
        \end{gathered}
    \end{equation}

    The regulator matrix $R := R(P^+ - \infty_1, Q^+ - \infty_1)$ in Theorem~\ref{thm:3x3_matrix} is obtained by integrating $\log|x|$, $\log|x+1|$, and $1$ against the basis $\delta_{i,j}$. Using both the change of basis in~\eqref{eqn:X_1(13)_Deligne_basis} and in~\eqref{eqn:log|g_chi|} lets us diagonalize this matrix:
    $$
      \begin{pmatrix}
        \zeta_3 & -\overline{\zeta_3} & 1\\
        \overline{\zeta_3} & -\zeta_3 & 1\\
        2 & 1 & 2
      \end{pmatrix}
      R
      \begin{pmatrix}
        -\zeta_3 & -\overline{\zeta_3} & 0\\
        -1 & -1 & 0\\
        0 & 0 & 1
      \end{pmatrix}
      =
      \begin{pmatrix}
        I_\chi & 0 & 0 \\
        0 & \overline{I_\chi} & 0 \\
        0 & 0 & 4\pi^2\langle f,f\rangle
      \end{pmatrix}
    $$
    with
    $$
      I_\chi=\frac{i}{4}\int_{Y_1(13)}
        \log|g_\chi|\,\omega_f\wedge\overline{\omega_{f^\varrho}}.
    $$
    The final matrix is diagonal because the integrands off the diagonal have non-trivial character.

    Taking determinants gives
    $$
      \det R=-\frac{4\pi^2}{9}\,
         \langle f,f\rangle\,|I_\chi|^2,
    $$
    and it remains to evaluate $I_\chi$. Combining Kronecker's second limit formula:
    $$
      \log|g_\chi| = -\frac{13}{4\pi}\sum_{a=1}^{12}\bar{\chi}(a)e^{2\pi ia/13} \cdot \lim_{s \to 1} \sum_{(m,n)\in\mathbb Z^2\setminus\{(0,0)\}}
        \frac{\chi(n)(\operatorname{Im}\tau)^s}{|13m\tau+n|^{2s}}.
    $$
    with Shimura's formula~\cite{Shimura1976} for Rankin--Selberg $L$-function, as seen in~\cite[Proposition 2.1]{BertoliniDarmonRotger2015}, gives
    $$I_\chi=-\frac{39}{8\pi}
        \left(\sum_{a=1}^{12}\bar{\chi}(a)e^{2\pi ia/13}\right)
        L(f\times f,2).$$
    Using that the Gauss sum has absolute value $\sqrt{13}$, we obtain the identity
    \begin{align}
    \det R  & = -\frac{13^3}{16}\,\langle f,f\rangle |L(f\times f,2)|^2. \label{eqn:X_1(13)_detR_initial}
    \end{align}
    
    It remains to relate this to the prediction of Theorem~\ref{thm:3x3_matrix}. First, a simple computation with Galois representations yields
    \begin{align}
        L(f \times f, s) & = L(\Sym^2 f, s) L(\chi_f, s-1), \label{eqn:X_1(13)_L(fxf)} \\
        L(M_{\std}(C), s) & = L(\chi_f, s-1) L(\overline{\chi_f}, s-1) L(\Sym^2 f \otimes \overline{\chi_f}, s). \label{eqn:X_1(13)_L(M_std)}
    \end{align}
    Next, applying Schmidt's theorem~\cite{Schmidt1988} in the form of \cite[Theorem~2.2.3]{LoefflerZerbes2019} gives
    \begin{align}
        \left|L(\Sym^2 f,2)\right|^2
        &\sim_{\Q^\times}
          \pi^6 \langle f,f\rangle^2, \label{eqn:X_1(13)_|Sym^2|} \\
        L(\Sym^2 f \otimes \overline{\chi_f},1)
        &\sim_{\Q^\times}
      \pi \langle f,f\rangle. \label{eqn:X_1(13)_Sym^2_twist}
    \end{align}
    For the first identity, note that Schmidt's theorem puts $\frac{G(\overline{\chi_f})^2 L(\Sym^2 f, 2)}{\pi^2 \langle f, f \rangle}$ in $\Q(\zeta_3)$, upon taking its absolute value square we get a rational number. We also use $|G(\overline{\chi_f})|^2 = 13$ to get rid of the Gauss sum.

    Finally, a simple calculation using~\eqref{eqn:X_1(13)_Deligne_basis} above gives
    \begin{equation}\label{eqn:X_1(13)_c^+c^-}
        c^+(C) \cdot c^-(C) \sim_{\Q^\times} \pi^4 \langle f, f \rangle^2.
    \end{equation}

    Altogether, we obtain
    \begin{align*}
        \det R & = -\frac{13^3}{16} \, \langle f,f\rangle \, |L(f\times f,2)|^2 & \text{\eqref{eqn:X_1(13)_detR_initial}} \\
          & \sim_{\Q^\times} \langle f,f\rangle \, |L(\Sym^2 f, 2)|^2 \, |L(\chi_f, 1)|^2 & \text{\eqref{eqn:X_1(13)_L(fxf)}} \\
          & \sim_{\Q^\times} \pi^{6} \, \langle f,f\rangle^3 \, |L(\chi_f, 1)|^2 & \eqref{eqn:X_1(13)_|Sym^2|} \\
          & \sim_{\Q^\times} \pi^5\, L(\Sym^2 f \otimes \overline{\chi_f}, 1)\, \langle f, f \rangle^{2}_{\Gamma_1(13)} \, |L(\chi_f, 1)|^2 & \eqref{eqn:X_1(13)_Sym^2_twist} \\
          & \sim_{\Q^\times} \pi \, L(\Sym^2 f \otimes \overline{\chi_f} ) \, c^+(C) \, c^-(C) |L(\chi_f, 1)|^2 & \eqref{eqn:X_1(13)_c^+c^-} \\
          & \sim_{\Q^\times} \pi\, L(\Sym^2 f \otimes \overline{\chi_f} )\, c^+(C)\, c^-(C)\, L'(\chi_f, 0)\, L'(\overline{\chi_f}, 0) \\
          & = \pi\, L''(M_{\std}(C), 1)\, c^+(C)\, c^-(C). & \eqref{eqn:X_1(13)_L(M_std)}
    \end{align*}
    This completes the proof of Theorem~\ref{thm:modular_intro} for $N  = 13$.
\end{example}

\begin{example}[$X_1(16)$]
    In this example, we briefly explain how to adapt Example~\ref{ex:X_1(13)} to the case $X_1(16)$. We use the explicit model
    \begin{align*}
        C : y^2 & = (x^3-x^2-x-1)^2-4x^2.
    \end{align*}
    It has the rational points $P=(0,-1)$ and $Q=(1,0)$, which lead to motivic cohomology classes $\alpha(P-\infty_1)$ and $\alpha(Q-\infty_1)$. In terms of the level-$16$ Siegel units $g_a(\tau):=g_{a/16,0}(16\tau)$, we have
    \begin{align*}
        x   & = \frac{g_2}{g_6}, \\
        x-1 & = -\frac{g_1g_7g_8}{g_3g_4g_5}.
    \end{align*}
    Let $f$ be the modular form of weight $2$ and level $\Gamma_1(16)$
    (\href{https://www.lmfdb.org/ModularForm/GL2/Q/holomorphic/16/2/e/a/}{16.2.e.a}).
    For the regulator matrix $R:=R(P-\infty_1,Q-\infty_1)$, we use the same arugment as above to obtain the identity
    \begin{align*}
        \det R & = 128\,\langle f,f\rangle\,|L(f\times f,2)|^2.
    \end{align*}
    The final computation relating this to $L''(M_{\std}(C), 1)$ can be applied verbatim to get the fourth result of Theorem~\ref{thm:modular_intro}.
\end{example}

\begin{example}[$X_1(18)$]
    In this example, we briefly explain how to adapt Example~\ref{ex:X_1(13)} to the case $X_1(18)$. We use the explicit model
    \begin{align*}
        C : y^2 & = x^6-4x^5+10x^4-10x^3+5x^2-2x+1.
    \end{align*}
    It has the rational points $P=(0,-1)$ and $Q=(1,1)$, which lead to motivic cohomology classes $\alpha(P-\infty_{-1})$ and $\alpha(Q-\infty_{-1})$. In terms of the level-$18$ Siegel units $g_a(\tau):=g_{a/18,0}(18\tau)$, we have
    \begin{align*}
        x   & = \frac{g_2g_7}{g_1g_4}, \\
        x-1 & = \frac{g_7g_8}{g_4g_5}.
    \end{align*}
    Let $f$ be the modular form of weight $2$ and level $\Gamma_1(18)$ (\href{https://www.lmfdb.org/ModularForm/GL2/Q/holomorphic/18/2/c/a/}{18.2.c.a}).
    For the regulator matrix $R:=R(P-\infty_{-1},Q-\infty_{-1})$, we obtain the identity
    \begin{align*}
        \det R & = \frac{729}{4}\,\langle f,f\rangle \,|L(f\times f,2)|^2.
    \end{align*}
    The final computation relating this to $L''(M_{\std}(C), 1)$ can be applied verbatim to get the final result of Theorem~\ref{thm:modular_intro}.
\end{example}

\bibliographystyle{plain}
\bibliography{bibliography}

\begin{thebibliography}{10}

\bibitem{baker_poonen}
Matthew Baker and Bjorn Poonen.
\newblock Torsion packets on curves.
\newblock {\em Compos. Math.}, 127(1):109--116, 2001.

\bibitem{beilinson1985higher}
Alexander~A Beilinson.
\newblock Higher regulators and values of l-functions.
\newblock {\em Journal of Soviet Mathematics}, 30(2):2036--2070, 1985.

\bibitem{BertoliniDarmonRotger2015}
Massimo Bertolini, Henri Darmon, and Victor Rotger.
\newblock {Beilinson-Flach} elements and {Euler} systems {I}: Syntomic
  regulators and {$p$}-adic {Rankin} {$L$}-series.
\newblock {\em Journal of Algebraic Geometry}, 24(2):355--378, 2015.

\bibitem{hyperll_userguide}
Alex~J. Best, L.~Alexander Betts, Matthew Bisatt, Raymond van Bommel, Vladimir
  Dokchitser, Omri Faraggi, Sabrina Kunzweiler, C{\'e}line Maistret, Adam
  Morgan, Simone Muselli, and Sarah Nowell.
\newblock A user's guide to the local arithmetic of hyperelliptic curves.
\newblock {\em Bull. Lond. Math. Soc.}, 54(3):825--867, 2022.

\bibitem{Bloch2000}
S.~Bloch.
\newblock {\em Higher Regulators, Algebraic {K}-Theory, and Zeta Functions of
  Elliptic Curves}, volume~11 of {\em CRM Monograph Series}.
\newblock American Mathematical Society, Providence, RI, 2000.
\newblock Originally circulated as a manuscript (``Irvine notes''), 1978.

\bibitem{bloch86}
Spencer Bloch.
\newblock Algebraic cycles and higher {K}-theory.
\newblock {\em Adv. Math.}, 61:267--304, 1986.

\bibitem{bloch86_conference}
Spencer Bloch.
\newblock Algebraic cycles and the {Beilinson} conjectures.
\newblock Algebraic geometry, {Proc}. {Lefschetz} {Centen}. {Conf}., {Mexico}
  {City}/{Mex}. 1984, part {I}, {Contemp}. {Math}. 58, 65-79 (1986)., 1986.

\bibitem{Bloch1994Moving}
Spencer Bloch.
\newblock The moving lemma for higher {Chow} groups.
\newblock {\em Journal of Algebraic Geometry}, 3(3):537--568, 1994.

\bibitem{Borel}
Armand Borel.
\newblock Stable real cohomology of arithmetic groups.
\newblock {\em Ann. Sci. \'Ecole Norm. Sup. (4)}, 7:235--272, 1974.

\bibitem{Borel2}
Armand Borel.
\newblock Cohomologie de {${\rm SL}\sb{n}$} et valeurs de fonctions zeta aux
  points entiers.
\newblock {\em Ann. Scuola Norm. Sup. Pisa Cl. Sci. (4)}, 4(4):613--636, 1977.

\bibitem{BCGP21}
George Boxer, Frank Calegari, Toby Gee, and Vincent Pilloni.
\newblock Abelian surfaces over totally real fields are potentially modular.
\newblock {\em Publications Math\'ematiques de l'IH\'ES}, 134:153--501, 2021.

\bibitem{brumer2014paramodular}
Armand Brumer and Kenneth Kramer.
\newblock Paramodular abelian varieties of odd conductor.
\newblock {\em Transactions of the American Mathematical Society},
  366(5):2463--2516, 2014.

\bibitem{BrumerEtAl2019}
Armand Brumer, Ariel Pacetti, Cris Poor, Gonzalo Tornar{\'i}a, John Voight, and
  David~S. Yuen.
\newblock On the paramodularity of typical abelian surfaces.
\newblock {\em Algebra \& Number Theory}, 13(5):1145--1195, 2019.

\bibitem{Collino}
Alberto Collino.
\newblock Griffiths’ infinitesimal invariant and higher {K}-theory on
  hyperelliptic {J}acobians.
\newblock {\em Journal of Algebraic Geometry}, 6:393--415, 1997.

\bibitem{Deligne}
P.~Deligne.
\newblock Valeurs de fonctions {$L$}\ et p\'eriodes d'int\'egrales.
\newblock In {\em Automorphic forms, representations and {$L$}-functions
  ({P}roc. {S}ympos. {P}ure {M}ath., {O}regon {S}tate {U}niv., {C}orvallis,
  {O}re., 1977), {P}art 2}, volume XXXIII of {\em Proc. Sympos. Pure Math.},
  pages 313--346. Amer. Math. Soc., Providence, RI, 1979.
\newblock With an appendix by N. Koblitz and A. Ogus.

\bibitem{Deninger-Scholl}
Christopher Deninger and Anthony~J Scholl.
\newblock The beilinson conjectures.
\newblock {\em London Math. Soc. Lecture Notes}, 153:173--209, 1991.

\bibitem{DokchitserDeJeuZagier2006}
Tim Dokchitser, Rob de~Jeu, and Don Zagier.
\newblock Numerical verification of {Beilinson}'s conjecture for {$K_2$} of
  hyperelliptic curves.
\newblock {\em Compositio Mathematica}, 142(2):339--373, 2006.

\bibitem{esnault_viehweg}
H\'{e}l\`ene Esnault and Eckart Viehweg.
\newblock Deligne-{B}e\u{\i}linson cohomology.
\newblock In {\em Be\u{\i}linson's conjectures on special values of
  {$L$}-functions}, volume~4 of {\em Perspect. Math.}, pages 43--91. Academic
  Press, Boston, MA, 1988.

\bibitem{ghate1996critical}
Eknath Ghate.
\newblock {\em Critical values of the {A}sai {$L$}-function in the imaginary
  quadratic case}.
\newblock University of California, Los Angeles, 1996.

\bibitem{GrossiLoefflerZerbes2024Asai}
Giada Grossi, David Loeffler, and Sarah~Livia Zerbes.
\newblock {Asai--Flach} classes, $p$-adic {$L$}-functions and the {Bloch--Kato}
  conjecture for {GO}(4), 2024.
\newblock Preprint, revised 2025.

\bibitem{harvey_sutherland1}
David Harvey and Andrew~V. Sutherland.
\newblock Computing {Hasse}-{Witt} matrices of hyperelliptic curves in average
  polynomial time.
\newblock {\em LMS J. Comput. Math.}, 17A:257--273, 2014.

\bibitem{harvey_sutherland2}
David Harvey and Andrew~V. Sutherland.
\newblock Computing {Hasse}-{Witt} matrices of hyperelliptic curves in average
  polynomial time. {II}.
\newblock In {\em Frobenius distributions: Lang-Trotter and Sato-Tate
  conjectures. Winter school and workshop on Frobenius distributions on curves,
  CIRM, Marseille, France, February 17--21, 2014 and February 24--28, 2016},
  pages 127--147. Providence, RI: American Mathematical Society (AMS), 2016.

\bibitem{Hasegawa}
Yuji Hasegawa.
\newblock Table of quotient curves of modular curves {$X_0(N)$} with genus
  {$2$}.
\newblock {\em Proc. Japan Acad. Ser. A Math. Sci.}, 71(10):235--239, 1995.

\bibitem{horawa2025motivic}
Aleksander Horawa and Kartik Prasanna.
\newblock Motivic action for siegel modular forms.
\newblock {\em Journal of the European Mathematical Society}, 2025.

\bibitem{jannsen1988withdrawn}
Uwe Jannsen.
\newblock Deligne homology, {H}odge-{${\mathcal{D}}$}-conjecture, and motives.
\newblock In {\em Be\u{\i}linson's conjectures on special values of
  {$L$}-functions}, volume~4 of {\em Perspect. Math.}, pages 305--372. Academic
  Press, Boston, MA, 1988.

\bibitem{Kato2004}
Kazuya Kato.
\newblock $p$-adic {Hodge} theory and values of zeta functions of modular
  forms.
\newblock {\em Ast{\'e}risque}, 295:117--290, 2004.

\bibitem{KLM}
Matt Kerr, James~D. Lewis, and Stefan M\"{u}ller-Stach.
\newblock The {A}bel-{J}acobi map for higher {C}how groups.
\newblock {\em Compos. Math.}, 142(2):374--396, 2006.

\bibitem{Kim03}
Henry~H. Kim.
\newblock Functoriality for the exterior square of {$\mathrm{GL}_4$} and the
  symmetric fourth of {$\mathrm{GL}_2$}.
\newblock {\em Journal of the American Mathematical Society}, 16(1):139--183,
  2003.
\newblock With Appendix 1 by Dinakar Ramakrishnan and Appendix 2 by Henry H.
  Kim and Peter Sarnak.

\bibitem{KingsLoefflerZerbes2017}
Guido Kings, David Loeffler, and Sarah~Livia Zerbes.
\newblock {Rankin--Eisenstein} classes and explicit reciprocity laws.
\newblock {\em Cambridge Journal of Mathematics}, 5(1):1--122, 2017.

\bibitem{LLZ2014}
Antonio Lei, David Loeffler, and Sarah~Livia Zerbes.
\newblock Euler systems for {Rankin--Selberg} convolutions of modular forms.
\newblock {\em Annals of Mathematics}, 180(2):653--771, 2014.

\bibitem{Levine1994HigherChow}
Marc Levine.
\newblock {Bloch}'s higher {Chow} groups revisited.
\newblock In {\em {$K$}-theory -- Strasbourg, 1992}, number 226 in
  Ast\'erisque, pages 235--320. Soci\'et\'e Math\'ematique de France, 1994.

\bibitem{lmfdb}
The {LMFDB Collaboration}.
\newblock The {L}-functions and modular forms database.
\newblock \url{https://www.lmfdb.org}, 2026.
\newblock [Online; accessed 29 October 2026].

\bibitem{LoefflerSkinnerZerbes2022}
David Loeffler, Christopher Skinner, and Sarah~Livia Zerbes.
\newblock Euler systems for {GSp}(4).
\newblock {\em Journal of the European Mathematical Society}, 24(2):669--733,
  2022.

\bibitem{LoefflerZerbes2016}
David Loeffler and Sarah~Livia Zerbes.
\newblock {Rankin--Eisenstein} classes in {Coleman} families.
\newblock {\em Research in the Mathematical Sciences}, 3, 2016.
\newblock Article 29, 53 pp.

\bibitem{LoefflerZerbes2019}
David Loeffler and Sarah~Livia Zerbes.
\newblock Iwasawa theory for the symmetric square of a modular form.
\newblock {\em Journal f{\"u}r die reine und angewandte Mathematik},
  752:179--210, 2019.

\bibitem{LoefflerZerbes2021AbelianSurfaces}
David Loeffler and Sarah~Livia Zerbes.
\newblock On the {Birch--Swinnerton-Dyer} conjecture for modular abelian
  surfaces, 2021.
\newblock Preprint, revised 2023.

\bibitem{molin_neurohr}
Pascal Molin and Christian Neurohr.
\newblock Computing period matrices and the {Abel}-{Jacobi} map of
  superelliptic curves.
\newblock {\em Math. Comput.}, 88(316):847--888, 2019.

\bibitem{NaranjoPirolaZucconi2004}
J.~C. Naranjo, G.~P. Pirola, and F.~Zucconi.
\newblock Polygonal cycles in higher {Chow} groups of {Jacobians}.
\newblock {\em Annali di Matematica Pura ed Applicata}, 183(3):387--399, 2004.

\bibitem{nekovar_survey}
Jan Nekov\'{a}\v{r}.
\newblock Be\u{\i}linson's conjectures.
\newblock In {\em Motives ({S}eattle, {WA}, 1991)}, volume~55 of {\em Proc.
  Sympos. Pure Math.}, pages 537--570. Amer. Math. Soc., Providence, RI, 1994.

\bibitem{poonen_compute}
Bjorn Poonen.
\newblock Computing torsion points on curves.
\newblock {\em Exp. Math.}, 10(3):449--465, 2001.

\bibitem{Prasanna_Venkatesh}
Kartik Prasanna and Akshay Venkatesh.
\newblock Automorphic cohomology, motivic cohomology, and the adjoint
  {$L$}-function.
\newblock {\em Ast\'{e}risque}, 428:viii+132, 2021.

\bibitem{ramakrishnan87}
Dinakar Ramakrishnan.
\newblock Regulators, algebraic cycles, and values of {$L$}-functions.
\newblock In {\em Algebraic {$K$}-theory and algebraic number theory
  ({H}onolulu, {HI}, 1987)}, volume~83 of {\em Contemp. Math.}, pages 183--310.
  Amer. Math. Soc., Providence, RI, 1989.

\bibitem{SarkarSreekantan2020}
Subham Sarkar and Ramesh Sreekantan.
\newblock The fundamental group and extensions of motives of {Jacobians} of
  curves.
\newblock {\em Proceedings - Mathematical Sciences}, 130(1):Paper No. 18, 2020.

\bibitem{Schmidt1988}
Claus-G{\"u}nther Schmidt.
\newblock {$p$}-adic measures attached to automorphic representations of
  {$\mathrm{GL}(3)$}.
\newblock {\em Inventiones Mathematicae}, 92(3):597--631, 1988.

\bibitem{scholl2000integral}
Anthony~J Scholl.
\newblock Integral elements in k-theory and products of modular curves.
\newblock In {\em The arithmetic and geometry of algebraic cycles}, pages
  467--489. Springer, 2000.

\bibitem{Shimura1976}
Goro Shimura.
\newblock The special values of the zeta functions associated with cusp forms.
\newblock {\em Communications on Pure and Applied Mathematics}, 29(6):783--804,
  1976.

\bibitem{Tate1994}
John Tate.
\newblock Conjectures on algebraic cycles in $\ell$-adic cohomology.
\newblock In {\em Motives (Seattle, WA, 1991)}, volume~55 of {\em Proceedings
  of Symposia in Pure Mathematics}, pages 71--83. American Mathematical
  Society, Providence, RI, 1994.

\bibitem{Voisin2014}
Claire Voisin.
\newblock {\em Chow Rings, Decomposition of the Diagonal, and the Topology of
  Families}, volume 187 of {\em Annals of Mathematics Studies}.
\newblock Princeton University Press, 2014.

\bibitem{weil_heckechar}
Andr{\'e} Weil.
\newblock Jacobi sums as ``{Gr{\"o}{{\ss}}encharaktere}''.
\newblock {\em Trans. Am. Math. Soc.}, 73:487--495, 1952.

\end{thebibliography}

\providecommand{\appendixname}{Appendix}
\appendix

\section{Numerical Tables}\label{appendix}

\setlength{\LTleft}{0pt plus 1fill minus 1fill}
\setlength{\LTright}{0pt plus 1fill minus 1fill}

\begin{longtable}{@{}p{.4\linewidth}>{\centering\arraybackslash}p{.2\linewidth}>{\raggedleft\arraybackslash}p{.16\linewidth}>{\raggedleft\arraybackslash}p{\dimexpr.24\linewidth-6\tabcolsep\relax}@{}}
\caption{Selected torsion-packet divisors and standard-motive conductors. More divisors and plots of the trees used in Lemma \ref{lem:bilinear_formula} are available at \url{https://lac1213.github.io/hyperell-regulator/explorer/}. By the order $N$, we mean $\mathop{\mathrm{lcm}}_P\operatorname{ord}(P-Q)$ for $P,Q$ in the torsion packet.
The endomorphism column is the LMFDB rational endomorphism algebra label.
The column $N_{\mathrm{std}}$ gives the conductor of $M_{\mathrm{std}}(C)$.}\label{tab:torsion-integrality}\\
\toprule Curve & $\mathrm{End}_{\mathbb Q}^0(A)$ & Order $N$ & $N_{\mathrm{std}}$ \\
\midrule\endfirsthead
\toprule Curve & $\mathrm{End}_{\mathbb Q}^0(A)$ & Order $N$ & $N_{\mathrm{std}}$ \\
\midrule\endhead
\bottomrule\endfoot
\href{https://lac1213.github.io/hyperell-regulator/explorer/#169.a.169.1}{\texttt{169.a.169.1}} & \texttt{CM} & $19$ & $28561$ \\*
\multicolumn{4}{@{}l@{}}{$D_{1}=\left(-1,0\right)+\left(-1,1\right)-\infty_{Y=-1}-\infty_{Y=0}$} \\*
\multicolumn{4}{@{}l@{}}{$D_{2}=\left(0,-1\right)+\left(0,0\right)-\infty_{Y=-1}-\infty_{Y=0}$} \\
\entryseparator
\href{https://lac1213.github.io/hyperell-regulator/explorer/#249.a.249.1}{\texttt{249.a.249.1}} & \texttt{Q} & $14$ & $62001$ \\*
\multicolumn{4}{@{}l@{}}{$D_{1}=2\,\left(-1,0\right)-\infty_{Y=-1}-\infty_{Y=0}$} \\*
\multicolumn{4}{@{}l@{}}{$D_{2}=\left(0,-1\right)+\left(0,0\right)-\infty_{Y=-1}-\infty_{Y=0}$} \\
\entryseparator
\href{https://lac1213.github.io/hyperell-regulator/explorer/#249.a.6723.1}{\texttt{249.a.6723.1}} & \texttt{Q} & $28$ & $62001$ \\*
\multicolumn{4}{@{}l@{}}{$D_{1}=2\,\left(-1,0\right)-\infty_{Y=-1}-\infty_{Y=0}$} \\*
\multicolumn{4}{@{}l@{}}{$D_{2}=4\,\left(0,-2\right)+4\,\left(0,1\right)-\infty_{Y=-1}-\infty_{Y=0}-6\,\left(3,-14\right)$} \\
\entryseparator
\href{https://lac1213.github.io/hyperell-regulator/explorer/#256.a.512.1}{\texttt{256.a.512.1}} & \texttt{CM} & $10$ & $65536$ \\*
\multicolumn{4}{@{}l@{}}{$D_{1}=\left(0,-1\right)+\left(0,0\right)-\left(1,-1\right)-\left(1,0\right)$} \\*
\multicolumn{4}{@{}l@{}}{$D_{2}=\left(\frac{1}{2},-\frac{1}{2}\right)-\infty_{Y=0}$} \\
\entryseparator
\href{https://lac1213.github.io/hyperell-regulator/explorer/#277.a.277.1}{\texttt{277.a.277.1}} & \texttt{Q} & $15$ & $76729$ \\*
\multicolumn{4}{@{}l@{}}{$D_{1}=2\,\left(-1,0\right)-\infty_{Y=-1}-\infty_{Y=0}$} \\*
\multicolumn{4}{@{}l@{}}{$D_{2}=\left(0,-1\right)+\left(0,0\right)-\infty_{Y=-1}-\infty_{Y=0}$} \\
\entryseparator
\href{https://lac1213.github.io/hyperell-regulator/explorer/#295.a.295.1}{\texttt{295.a.295.1}} & \texttt{Q} & $14$ & $87025$ \\*
\multicolumn{4}{@{}l@{}}{$D_{1}=\left(0,-1\right)+\left(0,0\right)-2\,\left(1,-1\right)$} \\*
\multicolumn{4}{@{}l@{}}{$D_{2}=\infty_{Y=-1}-2\,\left(1,-1\right)+\infty_{Y=0}$} \\
\entryseparator
\href{https://lac1213.github.io/hyperell-regulator/explorer/#324.a.648.1}{\texttt{324.a.648.1}} & \texttt{CM} & $21$ & $26244$ \\*
\multicolumn{4}{@{}l@{}}{$D_{1}=\left(-1,0\right)+\left(-1,1\right)-\infty_{Y=-1}-\infty_{Y=0}$} \\*
\multicolumn{4}{@{}l@{}}{$D_{2}=\left(0,-1\right)+\left(0,0\right)-\infty_{Y=-1}-\infty_{Y=0}$} \\
\entryseparator
\href{https://lac1213.github.io/hyperell-regulator/explorer/#349.a.349.1}{\texttt{349.a.349.1}} & \texttt{Q} & $13$ & $121801$ \\*
\multicolumn{4}{@{}l@{}}{$D_{1}=2\,\left(-1,0\right)-\infty_{Y=-1}-\infty_{Y=0}$} \\*
\multicolumn{4}{@{}l@{}}{$D_{2}=\left(0,-1\right)+\left(0,0\right)-\infty_{Y=-1}-\infty_{Y=0}$} \\
\entryseparator
\href{https://lac1213.github.io/hyperell-regulator/explorer/#388.a.776.1}{\texttt{388.a.776.1}} & \texttt{Q} & $21$ & $37636$ \\*
\multicolumn{4}{@{}l@{}}{$D_{1}=\left(-1,0\right)+\left(-1,1\right)-\infty_{Y=-1}-\infty_{Y=0}$} \\*
\multicolumn{4}{@{}l@{}}{$D_{2}=\left(0,-1\right)+\left(0,0\right)-\infty_{Y=-1}-\infty_{Y=0}$} \\
\entryseparator
\href{https://lac1213.github.io/hyperell-regulator/explorer/#389.a.389.1}{\texttt{389.a.389.1}} & \texttt{Q} & $10$ & $151321$ \\*
\multicolumn{4}{@{}l@{}}{$D_{1}=\left(-2,5\right)-\left(2,-5\right)$} \\*
\multicolumn{4}{@{}l@{}}{$D_{2}=\infty_{Y=-1}+\infty_{Y=0}-2\,\left(2,-5\right)$} \\
\entryseparator
\href{https://lac1213.github.io/hyperell-regulator/explorer/#389.a.389.2}{\texttt{389.a.389.2}} & \texttt{Q} & $10$ & $151321$ \\*
\multicolumn{4}{@{}l@{}}{$D_{1}=\left(-1,0\right)-\infty_{Y=0}$} \\*
\multicolumn{4}{@{}l@{}}{$D_{2}=\left(0,-1\right)+\left(0,0\right)-2\,\infty_{Y=0}$} \\
\entryseparator
\href{https://lac1213.github.io/hyperell-regulator/explorer/#394.a.3152.1}{\texttt{394.a.3152.1}} & \texttt{Q} & $20$ & $155236$ \\*
\multicolumn{4}{@{}l@{}}{$D_{1}=2\,\left(-1,-1\right)+2\,\left(-1,1\right)-3\,\left(1,-1\right)-\infty_{Y=0}$} \\*
\multicolumn{4}{@{}l@{}}{$D_{2}=\left(0,-1\right)+\left(0,0\right)-2\,\infty_{Y=0}$} \\
\entryseparator
\href{https://lac1213.github.io/hyperell-regulator/explorer/#464.a.29696.1}{\texttt{464.a.29696.1}} & \texttt{Q} & $8$ & $215296$ \\*
\multicolumn{4}{@{}l@{}}{$D_{1}=\left(-\frac{1}{2},-\frac{1}{4}\right)-\left(\frac{1}{2},-\frac{3}{4}\right)$} \\*
\multicolumn{4}{@{}l@{}}{$D_{2}=\left(0,-1\right)+\left(0,0\right)-6\,\left(\frac{1}{2},-\frac{3}{4}\right)+4\,\infty_{Y=0}$} \\
\entryseparator
\href{https://lac1213.github.io/hyperell-regulator/explorer/#464.a.464.1}{\texttt{464.a.464.1}} & \texttt{Q} & $8$ & $215296$ \\*
\multicolumn{4}{@{}l@{}}{$D_{1}=-2\,\left(-1,0\right)+5\,\left(\frac{i-1}{2},\frac{-i - 1}{4}\right)+5\,\left(\frac{-i - 1}{2}, \frac{i - 1}{4} \right)-4\,\infty_{i} -4\,\infty_{-i}$} \\*
\multicolumn{4}{@{}l@{}}{$D_{2}=-2\,\left(-1,0\right)+\left(0,0\right)+\left(0,-1\right)$} \\
\entryseparator
\href{https://lac1213.github.io/hyperell-regulator/explorer/#472.a.944.1}{\texttt{472.a.944.1}} & \texttt{Q} & $8$ & $222784$ \\*
\multicolumn{4}{@{}l@{}}{$D_{1}=\left(-1,-1\right)-\left(1,-1\right)$} \\*
\multicolumn{4}{@{}l@{}}{$D_{2}=\left(0,-1\right)+\left(0,0\right)-2\,\infty_{Y=0}$} \\
\entryseparator
\href{https://lac1213.github.io/hyperell-regulator/explorer/#523.a.523.1}{\texttt{523.a.523.1}} & \texttt{Q} & $10$ & $273529$ \\*
\multicolumn{4}{@{}l@{}}{$D_{1}=\left(0,-1\right)+\left(0,0\right)-2\,\infty_{Y=0}$} \\*
\multicolumn{4}{@{}l@{}}{$D_{2}=\left(1,-1\right)-\infty_{Y=0}$} \\
\entryseparator
\href{https://lac1213.github.io/hyperell-regulator/explorer/#574.a.293888.1}{\texttt{574.a.293888.1}} & \texttt{Q} & $10$ & $329476$ \\*
\multicolumn{4}{@{}l@{}}{$D_{1}=7\,\left(0,-1\right)+7\,\left(0,1\right)-8\,\infty_{Y=0}-3\,\left(2,-7\right)-3\,\left(2,1\right)$} \\*
\multicolumn{4}{@{}l@{}}{$D_{2}=\left(1,-1\right)-\infty_{Y=0}$} \\
\entryseparator
\href{https://lac1213.github.io/hyperell-regulator/explorer/#576.a.576.1}{\texttt{576.a.576.1}} & \texttt{CM} & $10$ & $36864$ \\*
\multicolumn{4}{@{}l@{}}{$D_{3}=\infty_{Y=0}+\infty_{Y=-1}-\left(0,0\right)-\left(0,-1\right)$} \\*
\multicolumn{4}{@{}l@{}}{$D_{4}=\left(1, \sqrt{2} - 2\right)+\left(1, -\sqrt{2} - 2\right)-\left(-1,\sqrt{2}\right)-\left(-1,-\sqrt{2}\right)$} \\
\entryseparator
\href{https://lac1213.github.io/hyperell-regulator/explorer/#603.a.603.1}{\texttt{603.a.603.1}} & \texttt{Q} & $10$ & $40401$ \\*
\multicolumn{4}{@{}l@{}}{$D_{1}=\left(-\frac{1}{4},-\frac{17}{32}\right)-\infty_{Y=0}$} \\*
\multicolumn{4}{@{}l@{}}{$D_{2}=\left(0,-1\right)+\left(0,0\right)-2\,\infty_{Y=0}$} \\
\entryseparator
\href{https://lac1213.github.io/hyperell-regulator/explorer/#603.a.603.2}{\texttt{603.a.603.2}} & \texttt{Q} & $10$ & $40401$ \\*
\multicolumn{4}{@{}l@{}}{$D_{1}=\left(-1,-1\right)-\infty_{Y=0}$} \\*
\multicolumn{4}{@{}l@{}}{$D_{2}=\left(0,-1\right)+\left(0,0\right)-2\,\infty_{Y=0}$} \\
\entryseparator
\href{https://lac1213.github.io/hyperell-regulator/explorer/#604.a.9664.2}{\texttt{604.a.9664.2}} & \texttt{Q} & $27$ & $91204$ \\*
\multicolumn{4}{@{}l@{}}{$D_{1}=6\,\left(-1,0\right)-4\,\left(1,-2\right)+\infty_{Y=-1}+\infty_{Y=0}-4\,\left(1,0\right)$} \\*
\multicolumn{4}{@{}l@{}}{$D_{2}=\left(0,-1\right)+\left(0,0\right)-\infty_{Y=-1}-\infty_{Y=0}$} \\
\entryseparator
\href{https://lac1213.github.io/hyperell-regulator/explorer/#688.a.2752.1}{\texttt{688.a.2752.1}} & \texttt{Q} & $20$ & $29584$ \\*
\multicolumn{4}{@{}l@{}}{$D_{1}=\left(0,-1\right)+\left(0,0\right)-2\,\infty_{Y=0}$} \\*
\multicolumn{4}{@{}l@{}}{$D_{3}=\left(1,-1\right)-2\,\infty_{Y=0}+\left(1,0\right)$} \\
\entryseparator
\href{https://lac1213.github.io/hyperell-regulator/explorer/#688.a.704512.1}{\texttt{688.a.704512.1}} & \texttt{Q} & $10$ & $29584$ \\*
\multicolumn{4}{@{}l@{}}{$D_{1}=-(i,0)-(-i,0)+2\,\infty_{Y=0}$} \\*
\multicolumn{4}{@{}l@{}}{$D_{2}=-(i,0)-(-i,0)+\left(0,1\right)+\left(0,-1\right)$} \\
\entryseparator
\href{https://lac1213.github.io/hyperell-regulator/explorer/#688.a.704512.2}{\texttt{688.a.704512.2}} & \texttt{Q} & $10$ & $29584$ \\*
\multicolumn{4}{@{}l@{}}{$D_{1}=\left(-\frac{1}{2},0\right)-\infty_{Y=0}$} \\*
\multicolumn{4}{@{}l@{}}{$D_{2}=\left(0,-1\right)+\left(0,1\right)-2\,\infty_{Y=0}$} \\
\entryseparator
\href{https://lac1213.github.io/hyperell-regulator/explorer/#691.a.691.1}{\texttt{691.a.691.1}} & \texttt{Q} & $8$ & $477481$ \\*
\multicolumn{4}{@{}l@{}}{$D_{1}=\left(0,-1\right)+\left(0,0\right)-2\,\infty_{Y=0}$} \\*
\multicolumn{4}{@{}l@{}}{$D_{2}=\left(1,-1\right)-\infty_{Y=0}$} \\
\entryseparator
\href{https://lac1213.github.io/hyperell-regulator/explorer/#704.a.45056.1}{\texttt{704.a.45056.1}} & \texttt{Q} & $6$ & $495616$ \\*
\multicolumn{4}{@{}l@{}}{$D_{1}=\left(-\frac{1}{2},-\frac{1}{2}\right)-\left(\frac{1}{2},-\frac{1}{2}\right)$} \\*
\multicolumn{4}{@{}l@{}}{$D_{2}=\left(0,-1\right)+\left(0,0\right)+4\,\left(\frac{1}{2},-\frac{1}{2}\right)-6\,\infty_{Y=0}$} \\
\entryseparator
\href{https://lac1213.github.io/hyperell-regulator/explorer/#709.a.709.1}{\texttt{709.a.709.1}} & \texttt{Q} & $8$ & $502681$ \\*
\multicolumn{4}{@{}l@{}}{$D_{1}=\left(0,0\right)-\infty_{Y=0}$} \\*
\multicolumn{4}{@{}l@{}}{$D_{2}=\left(1,-1\right)-2\,\infty_{Y=0}+\left(1,0\right)$} \\
\entryseparator
\href{https://lac1213.github.io/hyperell-regulator/explorer/#763.a.763.1}{\texttt{763.a.763.1}} & \texttt{Q} & $10$ & $582169$ \\*
\multicolumn{4}{@{}l@{}}{$D_{1}=\left(0,0\right)-\left(1,-1\right)$} \\*
\multicolumn{4}{@{}l@{}}{$D_{2}=\infty_{Y=-1}-2\,\left(1,-1\right)+\infty_{Y=0}$} \\
\entryseparator
\href{https://lac1213.github.io/hyperell-regulator/explorer/#768.a.1536.1}{\texttt{768.a.1536.1}} & \texttt{Q} & $6$ & $589824$ \\*
\multicolumn{4}{@{}l@{}}{$D_{1}=-4\,\left(-\frac{1}{2},-\frac{1}{2}\right)+\left(\frac{\sqrt{2}}{2}, -\frac{1}{2}\right)+\left(-\frac{\sqrt{2}}{2}, -\frac{1}{2}\right)+\left(0,0\right)+\left(0,-1\right)$} \\*
\multicolumn{4}{@{}l@{}}{$D_{2}=-\left(-\frac{1}{2},-\frac{1}{2}\right)+\infty_{Y=0}$} \\
\entryseparator
\href{https://lac1213.github.io/hyperell-regulator/explorer/#768.a.4608.1}{\texttt{768.a.4608.1}} & \texttt{Q} & $6$ & $589824$ \\*
\multicolumn{4}{@{}l@{}}{$D_{1}=2\,\left(1,-2\right)+2\,(i,0)+2\,(-i,0)-2\,\left(\sqrt{2} - 1,-2\right) -2\,\left(-\sqrt{2} -1, -2\right)-\infty_{Y=0}-\infty_{Y=-1}$} \\*
\multicolumn{4}{@{}l@{}}{$D_{2}=6\,\left(-1,0\right)-2\,(i,0)-2\,(-i,0)-\infty_{Y=0}-\infty_{Y=-1}$} \\
\entryseparator
\href{https://lac1213.github.io/hyperell-regulator/explorer/#784.c.614656.1}{\texttt{784.c.614656.1}} & \texttt{CM} & $2$ & $9604$ \\*
\multicolumn{4}{@{}l@{}}{$D_{1}=\left(-1,0\right)-\infty_{Y=0}$} \\*
\multicolumn{4}{@{}l@{}}{$D_{2}=\left(0,0\right)-\infty_{Y=0}$} \\
\entryseparator
\href{https://lac1213.github.io/hyperell-regulator/explorer/#816.a.39168.1}{\texttt{816.a.39168.1}} & \texttt{Q} & $6$ & $166464$ \\*
\multicolumn{4}{@{}l@{}}{$D_{1}=2\,\left(-\frac{1}{3},-\frac{5}{9}\right)+\left(0,-1\right)+\left(0,0\right)-2\,\left(1,-1\right)-2\,\infty_{Y=0}$} \\*
\multicolumn{4}{@{}l@{}}{$D_{2}=\left(-1,-1\right)-\left(1,-1\right)$} \\
\entryseparator
\href{https://lac1213.github.io/hyperell-regulator/explorer/#856.a.1712.1}{\texttt{856.a.1712.1}} & \texttt{Q} & $6$ & $183184$ \\*
\multicolumn{4}{@{}l@{}}{$D_{1}=\left(-1,1\right)-\left(1,-1\right)$} \\*
\multicolumn{4}{@{}l@{}}{$D_{2}=2\,\left(0,0\right)-\infty_{Y=-1}-\infty_{Y=0}$} \\
\entryseparator
\href{https://lac1213.github.io/hyperell-regulator/explorer/#862.a.6896.1}{\texttt{862.a.6896.1}} & \texttt{Q} & $8$ & $743044$ \\*
\multicolumn{4}{@{}l@{}}{$D_{1}=\left(-1,0\right)-\left(0,0\right)$} \\*
\multicolumn{4}{@{}l@{}}{$D_{2}=2\,\left(-\frac{1}{2},0\right)+2\,\left(-\frac{1}{2},\frac{1}{4}\right)-\left(0,0\right)-3\,\infty_{Y=0}$} \\
\entryseparator
\href{https://lac1213.github.io/hyperell-regulator/explorer/#909.a.8181.1}{\texttt{909.a.8181.1}} & \texttt{Q} & $8$ & $91809$ \\*
\multicolumn{4}{@{}l@{}}{$D_{1}=\left(0,0\right)-\left(1,-1\right)-\left(1,0\right)+\left(\frac{4}{3},-\frac{2}{3}\right)$} \\*
\multicolumn{4}{@{}l@{}}{$D_{2}=\infty_{Y=0}-\left(\frac{4}{3},-\frac{2}{3}\right)$} \\
\entryseparator
\href{https://lac1213.github.io/hyperell-regulator/explorer/#909.a.909.1}{\texttt{909.a.909.1}} & \texttt{Q} & $8$ & $91809$ \\*
\multicolumn{4}{@{}l@{}}{$D_{1}=\left(0,0\right)-\left(1,-1\right)$} \\*
\multicolumn{4}{@{}l@{}}{$D_{2}=\infty_{Y=-1}-2\,\left(1,-1\right)+\infty_{Y=0}$} \\
\entryseparator
\href{https://lac1213.github.io/hyperell-regulator/explorer/#925.a.23125.1}{\texttt{925.a.23125.1}} & \texttt{Q} & $8$ & $34225$ \\*
\multicolumn{4}{@{}l@{}}{$D_{1}=\left(0,0\right)-\left(1,-1\right)-\left(1,0\right)+\left(\frac{4}{5},-\frac{2}{5}\right)$} \\*
\multicolumn{4}{@{}l@{}}{$D_{2}=\infty_{Y=0}-\left(\frac{4}{5},-\frac{2}{5}\right)$} \\
\entryseparator
\href{https://lac1213.github.io/hyperell-regulator/explorer/#925.a.925.1}{\texttt{925.a.925.1}} & \texttt{Q} & $8$ & $34225$ \\*
\multicolumn{4}{@{}l@{}}{$D_{1}=\left(0,-1\right)+\left(0,0\right)-2\,\infty_{Y=0}$} \\*
\multicolumn{4}{@{}l@{}}{$D_{2}=\left(1,-1\right)-\infty_{Y=0}$} \\
\entryseparator
\href{https://lac1213.github.io/hyperell-regulator/explorer/#976.a.999424.1}{\texttt{976.a.999424.1}} & \texttt{Q} & $29$ & $238144$ \\*
\multicolumn{4}{@{}l@{}}{$D_{1}=66\,\left(-1,0\right)-49\,\left(1,-2\right)+16\,\infty_{Y=-1}-49\,\left(1,0\right)+16\,\infty_{Y=1}$} \\*
\multicolumn{4}{@{}l@{}}{$D_{2}=33\,\left(0,-1\right)+33\,\left(0,0\right)-13\,\left(1,-2\right)-20\,\infty_{Y=-1}-13\,\left(1,0\right)-20\,\infty_{Y=1}$} \\
\entryseparator
\href{https://lac1213.github.io/hyperell-regulator/explorer/#997.a.997.1}{\texttt{997.a.997.1}} & \texttt{Q} & $2$ & $994009$ \\*
\multicolumn{4}{@{}l@{}}{$D_{1}=\left(0,0\right)-\left(4,-2\right)$} \\*
\multicolumn{4}{@{}l@{}}{$D_{2}=\infty_{Y=0}-\left(4,-2\right)$} \\
\entryseparator
\href{https://lac1213.github.io/hyperell-regulator/explorer/#997.a.997.2}{\texttt{997.a.997.2}} & \texttt{Q} & $8$ & $994009$ \\*
\multicolumn{4}{@{}l@{}}{$D_{1}=\left(-1,0\right)-\infty_{Y=0}$} \\*
\multicolumn{4}{@{}l@{}}{$D_{2}=\left(0,-1\right)+\left(0,0\right)-2\,\infty_{Y=0}$} \\
\end{longtable}

\begin{longtable}{@{}lrrrrrr@{}}
\caption{Numerical data displayed to a few digits, but computed to 100 digits. Full data is available at \url{https://github.com/LAC1213/hyperell-regulator}. The relative error is defined as $|\pi c^+ c^- L''(M_{\std}(C),1) / q \det R - 1|$.}\label{tab:data}\\
\toprule Curve & $\det R$ & $c^+(C)$ & $c^-(C)$ & $L^{\prime\prime}(M_{\mathrm{std}}(C),1)$ & $q$ & Relative error \\ \midrule\endfirsthead
\toprule Curve & $\det R$ & $c^+(C)$ & $c^-(C)$ & $L^{\prime\prime}(M_{\mathrm{std}}(C),1)$ & $q$ & Relative error \\ \midrule\endhead
\bottomrule\endfoot
\href{https://lac1213.github.io/hyperell-regulator/explorer/#169.a.169.1}{\texttt{169.a.169.1}} & $-145.91$ & $-8.1668$ & $-3.9523$ & $3.4173$ & $-\frac{19}{8}$ & $2.9519\times 10^{-122}$ \\
\href{https://lac1213.github.io/hyperell-regulator/explorer/#249.a.249.1}{\texttt{249.a.249.1}} & $-133.95$ & $-6.4459$ & $-4.5685$ & $5.0676$ & $-\frac{7}{2}$ & $2.5312\times 10^{-122}$ \\
\href{https://lac1213.github.io/hyperell-regulator/explorer/#249.a.6723.1}{\texttt{249.a.6723.1}} & $-66.975$ & $6.4459$ & $1.1421$ & $5.0676$ & $-\frac{7}{4}$ & $1.5200\times 10^{-122}$ \\
\href{https://lac1213.github.io/hyperell-regulator/explorer/#256.a.512.1}{\texttt{256.a.512.1}} & $-96.995$ & $6.7105$ & $-3.7013$ & $6.2154$ & $5$ & $1.0623\times 10^{-121}$ \\
\href{https://lac1213.github.io/hyperell-regulator/explorer/#277.a.277.1}{\texttt{277.a.277.1}} & $-143.45$ & $8.0514$ & $3.2482$ & $6.5473$ & $-\frac{15}{4}$ & $1.6873\times 10^{-122}$ \\
\href{https://lac1213.github.io/hyperell-regulator/explorer/#295.a.295.1}{\texttt{295.a.295.1}} & $144.59$ & $7.3142$ & $-3.7261$ & $5.9105$ & $-\frac{7}{2}$ & $4.3275\times 10^{-123}$ \\
\href{https://lac1213.github.io/hyperell-regulator/explorer/#324.a.648.1}{\texttt{324.a.648.1}} & $-99.202$ & $6.3804$ & $-3.9219$ & $2.2083$ & $\frac{7}{4}$ & $3.2519\times 10^{-122}$ \\
\href{https://lac1213.github.io/hyperell-regulator/explorer/#349.a.349.1}{\texttt{349.a.349.1}} & $-137.35$ & $-6.9971$ & $3.9596$ & $5.1284$ & $\frac{13}{4}$ & $2.2154\times 10^{-122}$ \\
\href{https://lac1213.github.io/hyperell-regulator/explorer/#388.a.776.1}{\texttt{388.a.776.1}} & $-105.57$ & $7.2839$ & $6.1701$ & $2.6170$ & $-\frac{7}{2}$ & $7.9373\times 10^{-123}$ \\
\href{https://lac1213.github.io/hyperell-regulator/explorer/#389.a.389.1}{\texttt{389.a.389.1}} & $7.8310$ & $4.9497$ & $2.6980$ & $7.4665$ & $40$ & $1.5405\times 10^{-123}$ \\
\href{https://lac1213.github.io/hyperell-regulator/explorer/#389.a.389.2}{\texttt{389.a.389.2}} & $-62.648$ & $4.9497$ & $-5.3959$ & $7.4665$ & $10$ & $1.8307\times 10^{-122}$ \\
\href{https://lac1213.github.io/hyperell-regulator/explorer/#394.a.3152.1}{\texttt{394.a.3152.1}} & $-190.99$ & $-5.0196$ & $-7.0656$ & $8.5705$ & $-5$ & $1.4474\times 10^{-123}$ \\
\href{https://lac1213.github.io/hyperell-regulator/explorer/#464.a.29696.1}{\texttt{464.a.29696.1}} & $32.084$ & $-3.6054$ & $-1.6650$ & $13.610$ & $8$ & $3.2405\times 10^{-119}$ \\
\href{https://lac1213.github.io/hyperell-regulator/explorer/#464.a.464.1}{\texttt{464.a.464.1}} & $-256.68$ & $-3.6054$ & $3.3301$ & $13.610$ & $2$ & $3.2650\times 10^{-119}$ \\
\href{https://lac1213.github.io/hyperell-regulator/explorer/#472.a.944.1}{\texttt{472.a.944.1}} & $-105.34$ & $-7.2783$ & $-5.1093$ & $14.427$ & $-16$ & $2.7217\times 10^{-118}$ \\
\href{https://lac1213.github.io/hyperell-regulator/explorer/#523.a.523.1}{\texttt{523.a.523.1}} & $-73.491$ & $-6.2050$ & $-3.4138$ & $11.044$ & $-10$ & $2.1246\times 10^{-109}$ \\
\href{https://lac1213.github.io/hyperell-regulator/explorer/#574.a.293888.1}{\texttt{574.a.293888.1}} & $-90.300$ & $-5.7732$ & $2.0194$ & $14.793$ & $6$ & $7.0300\times 10^{-108}$ \\
\href{https://lac1213.github.io/hyperell-regulator/explorer/#576.a.576.1}{\texttt{576.a.576.1}} & $80.944$ & $-5.5991$ & $-4.2266$ & $3.4023$ & $\frac{25}{8}$ & $1.4547\times 10^{-122}$ \\
\href{https://lac1213.github.io/hyperell-regulator/explorer/#603.a.603.1}{\texttt{603.a.603.1}} & $-9.4223$ & $6.7275$ & $-1.6702$ & $2.6693$ & $10$ & $2.5819\times 10^{-121}$ \\
\href{https://lac1213.github.io/hyperell-regulator/explorer/#603.a.603.2}{\texttt{603.a.603.2}} & $-75.378$ & $-6.7275$ & $-6.6807$ & $2.6693$ & $-5$ & $2.6720\times 10^{-122}$ \\
\href{https://lac1213.github.io/hyperell-regulator/explorer/#604.a.9664.2}{\texttt{604.a.9664.2}} & $-308.33$ & $5.9087$ & $-4.5347$ & $5.4943$ & $\frac{3}{2}$ & $9.2045\times 10^{-124}$ \\
\href{https://lac1213.github.io/hyperell-regulator/explorer/#688.a.2752.1}{\texttt{688.a.2752.1}} & $-69.071$ & $-6.4268$ & $2.5757$ & $1.8974$ & $\frac{10}{7}$ & $1.0271\times 10^{-121}$ \\
\href{https://lac1213.github.io/hyperell-regulator/explorer/#688.a.704512.1}{\texttt{688.a.704512.1}} & $-0.61671$ & $-1.6067$ & $-2.5757$ & $1.8974$ & $-40$ & $3.5038\times 10^{-121}$ \\
\href{https://lac1213.github.io/hyperell-regulator/explorer/#688.a.704512.2}{\texttt{688.a.704512.2}} & $-4.9337$ & $-3.2134$ & $2.5757$ & $1.8974$ & $10$ & $9.7166\times 10^{-122}$ \\
\href{https://lac1213.github.io/hyperell-regulator/explorer/#691.a.691.1}{\texttt{691.a.691.1}} & $-70.611$ & $-9.4063$ & $4.2578$ & $8.9793$ & $16$ & $5.8261\times 10^{-114}$ \\
\href{https://lac1213.github.io/hyperell-regulator/explorer/#704.a.45056.1}{\texttt{704.a.45056.1}} & $-71.768$ & $2.9940$ & $-2.4318$ & $18.826$ & $6$ & $6.3982\times 10^{-107}$ \\
\href{https://lac1213.github.io/hyperell-regulator/explorer/#709.a.709.1}{\texttt{709.a.709.1}} & $-62.941$ & $-9.1806$ & $3.7697$ & $9.2625$ & $16$ & $2.9726\times 10^{-106}$ \\
\href{https://lac1213.github.io/hyperell-regulator/explorer/#763.a.763.1}{\texttt{763.a.763.1}} & $69.719$ & $7.6214$ & $5.0506$ & $11.531$ & $20$ & $1.0000\times 10^{-105}$ \\
\href{https://lac1213.github.io/hyperell-regulator/explorer/#768.a.1536.1}{\texttt{768.a.1536.1}} & $-60.129$ & $-6.2867$ & $-5.0821$ & $28.755$ & $-48$ & $8.5516\times 10^{-106}$ \\
\href{https://lac1213.github.io/hyperell-regulator/explorer/#768.a.4608.1}{\texttt{768.a.4608.1}} & $240.52$ & $3.1433$ & $2.5411$ & $28.755$ & $3$ & $8.5516\times 10^{-106}$ \\
\href{https://lac1213.github.io/hyperell-regulator/explorer/#784.c.614656.1}{\texttt{784.c.614656.1}} & $-7.0799$ & $-1.4329$ & $4.7544$ & $0.50409$ & $\frac{32}{21}$ & $4.8030\times 10^{-123}$ \\
\href{https://lac1213.github.io/hyperell-regulator/explorer/#816.a.39168.1}{\texttt{816.a.39168.1}} & $49.397$ & $-5.5417$ & $-2.6194$ & $12.998$ & $12$ & $1.4969\times 10^{-119}$ \\
\href{https://lac1213.github.io/hyperell-regulator/explorer/#856.a.1712.1}{\texttt{856.a.1712.1}} & $-92.199$ & $-5.6635$ & $-3.3435$ & $9.2991$ & $-6$ & $3.7753\times 10^{-120}$ \\
\href{https://lac1213.github.io/hyperell-regulator/explorer/#862.a.6896.1}{\texttt{862.a.6896.1}} & $-98.721$ & $-5.9817$ & $3.9266$ & $21.406$ & $16$ & $3.9993\times 10^{-109}$ \\
\href{https://lac1213.github.io/hyperell-regulator/explorer/#909.a.8181.1}{\texttt{909.a.8181.1}} & $-4.0428$ & $-5.4514$ & $-2.0258$ & $3.7288$ & $-32$ & $8.0543\times 10^{-122}$ \\
\href{https://lac1213.github.io/hyperell-regulator/explorer/#909.a.909.1}{\texttt{909.a.909.1}} & $64.685$ & $-5.4514$ & $-8.1033$ & $3.7288$ & $8$ & $5.5439\times 10^{-123}$ \\
\href{https://lac1213.github.io/hyperell-regulator/explorer/#925.a.23125.1}{\texttt{925.a.23125.1}} & $3.9531$ & $-5.2197$ & $1.8856$ & $2.0456$ & $-16$ & $6.7462\times 10^{-121}$ \\
\href{https://lac1213.github.io/hyperell-regulator/explorer/#925.a.925.1}{\texttt{925.a.925.1}} & $-63.250$ & $-5.2197$ & $-3.7711$ & $2.0456$ & $-2$ & $5.2250\times 10^{-122}$ \\
\href{https://lac1213.github.io/hyperell-regulator/explorer/#976.a.999424.1}{\texttt{976.a.999424.1}} & $-21282$ & $-3.2251$ & $1.6805$ & $18.938$ & $\frac{1}{66}$ & $5.8980\times 10^{-120}$ \\
\href{https://lac1213.github.io/hyperell-regulator/explorer/#997.a.997.1}{\texttt{997.a.997.1}} & $7.9189$ & $-5.3974$ & $2.0862$ & $14.327$ & $-64$ & $9.4393\times 10^{-108}$ \\
\href{https://lac1213.github.io/hyperell-regulator/explorer/#997.a.997.2}{\texttt{997.a.997.2}} & $-63.352$ & $5.3974$ & $4.1724$ & $14.327$ & $-16$ & $6.7818\times 10^{-111}$ \\
\end{longtable}

\end{document}